\documentclass[11pt,a4paper]{article}
\usepackage[width=156mm,top=21mm,bottom=21mm,headheight=15pt,headsep=5mm]{geometry}
\usepackage{amsmath,amssymb,amsthm,booktabs,graphicx,pict2e,xcolor}
\usepackage[T1]{fontenc}
\usepackage[utf8]{inputenc}
\usepackage[english]{babel}
\IfFileExists{tempora.sty}{\usepackage{tempora}}{}
\def\JacobiRedraw{}
\newif\ifJacobiMarks
\JacobiMarksfalse 
\colorlet{JacobiSegment}{red}
\ifdefined\JacobiRedraw
\def\JacobiReplot{}
\usepackage{pgfplots}
\pgfplotsset{compat=1.17,every axis/.append style={width=74mm,height=56mm,mark size=1.7pt,tick style={black},
  label style={font=\small},tick label style={font=\footnotesize},legend style={draw=none,fill=none,font=\small,cells={anchor=west}}},
  every axis plot/.append style={black,line width=.5pt}}
\else
\ifdefined\XeTeXversion
  \newcommand{\JacobiLines}[1]{}
\else
  \newcommand{\JacobiLines}[1]{\pdfliteral{#1}}
\fi
\ExplSyntaxOn
\NewDocumentEnvironment{tikzpicture}{+b}
  {\tl_if_in:nnTF {#1}{\node}{\JacobiInverse}{\JacobiShift}}{}
\NewDocumentCommand{\JacobiPlotPDF}{m}
  {\str_if_eq:nnTF {#1}{plot-inverse.pdf}{\JacobiInverse}{\JacobiShift}}
\ExplSyntaxOff
\newcommand{\JacobiShift}{%
\setlength{\unitlength}{1bp}%
\begin{picture}(435.7503,124.8802)%
\ifJacobiMarks\put(-4,0){\color{blue}\rule{1.2pt}{124.8802bp}}\fi%
\put(0,0){\JacobiLines{q 0 g 0 G
q 0.19925 w [] 0 d
43.8472 26.7819 m 43.8472 31.0338 l 85.0795 26.7819 m 85.0795 31.0338 l 126.3118 26.7819 m 126.3118 31.0338 l 167.5441 26.7819 m 167.5441 31.0338 l
208.7765 26.7819 m 208.7765 31.0338 l 43.8472 123.6818 m 43.8472 119.4299 l 85.0795 123.6818 m 85.0795 119.4299 l 126.3118 123.6818 m 126.3118 119.4299 l
167.5441 123.6818 m 167.5441 119.4299 l 208.7765 123.6818 m 208.7765 119.4299 l
S Q
q 0.19925 w [] 0 d
43.8472 30.737 m 48.0991 30.737 l 43.8472 50.5125 m 48.0991 50.5125 l 43.8472 70.2879 m 48.0991 70.2879 l 43.8472 90.0634 m 48.0991 90.0634 l
43.8472 109.8389 m 48.0991 109.8389 l 208.7765 30.737 m 204.5245 30.737 l 208.7765 50.5125 m 204.5245 50.5125 l 208.7765 70.2879 m 204.5245 70.2879 l
208.7765 90.0634 m 204.5245 90.0634 l 208.7765 109.8389 m 204.5245 109.8389 l
S Q
q 0.3985 w [] 0 d
43.8472 26.7819 m 43.8472 123.6818 l 208.7765 123.6818 l 208.7765 26.7819 l 43.8472 26.7819 l h
S Q
q
43.8472 26.7819 m 208.7765 26.7819 l 208.7765 123.6818 l 43.8472 123.6818 l h
W n
q 0.3985 w [] 0 d
43.8472 70.2879 m 208.7765 70.2879 l
S Q
q 0.49814 w [] 0 d
43.8472 70.2879 m 44.5481 68.6268 l 45.2903 66.2933 l 48.0116 55.6936 l 49.1249 52.0945 l 49.7434 50.7893 l 50.2794 50.196 l 50.568 50.1565 l
50.8154 50.2751 l 51.3102 51.0266 l 51.805 52.4109 l 52.2998 54.5862 l 53.2481 60.9935 l 54.114 68.9432 l 56.0932 89.4702 l 57.124 97.855 l
57.66 100.94 l 58.196 102.9571 l 58.732 103.9458 l 59.0206 104.0645 l 59.3093 103.9458 l 59.8453 103.0362 l 60.4225 101.1773 l 61.0823 98.3692 l
61.742 94.6118 l 63.0614 85.9106 l 66.1126 63.327 l 67.597 54.1511 l 68.2567 51.0266 l 68.9164 48.97 l 69.205 48.3371 l 69.4936 47.9812 l
69.7823 47.8625 l 70.0297 47.9812 l 70.5245 48.8909 l 71.0193 50.7102 l 71.5141 53.3997 l 72.0501 56.9988 l 72.9159 65.265 l 75.0188 87.7695 l
76.1321 97.064 l 76.7505 100.3862 l 77.3278 102.5616 l 77.6164 103.2339 l 77.9463 103.7085 l 78.2349 103.8667 l 78.5648 103.7876 l 78.9359 103.4712 l
79.307 102.7989 l 80.1728 100.5444 l 81.0387 97.3804 l 83.7188 86.5039 l 84.5847 83.6957 l 85.3681 81.8764 l 86.1515 80.8876 l 86.5638 80.6503 l
86.9349 80.6107 l 87.6771 80.9667 l 89.3676 82.3905 l 89.8212 82.5883 l 90.1923 82.5488 l 90.6458 82.3114 l 91.0582 81.7577 l 91.924 79.7802 l
92.8724 76.3392 l 93.9032 71.2767 l 97.3667 50.1565 l 98.6449 43.4328 l 99.2634 40.8225 l 99.8406 39.0427 l 100.3767 38.1725 l 100.6241 38.0143 l
100.8715 38.0934 l 101.2013 38.4099 l 101.4899 39.1218 l 102.0672 41.4553 l 102.6444 45.1731 l 103.2217 50.2356 l 104.2525 61.9823 l 106.4378 92.832 l
107.5511 104.5786 l 108.0871 108.4942 l 108.6231 111.1441 l 109.1592 112.7262 l 109.4478 113.0821 l 109.7364 113.1217 l 109.9838 112.9635 l 110.2724 112.5284 l
110.8085 111.065 l 111.4269 108.5733 l 112.1279 105.1324 l 113.4061 96.9849 l 116.4573 75.3109 l 117.9004 66.9261 l 118.4777 64.0784 l 119.0549 62.0613 l
119.5909 60.7166 l 120.1682 60.0442 l 120.5393 60.0047 l 120.9104 60.2815 l 121.3227 60.9539 l 121.6938 61.9823 l 122.5184 64.9486 l 124.209 72.7005 l
124.9511 75.7064 l 125.817 78.0795 l 126.1881 78.7518 l 126.6417 79.1869 l 127.0128 79.266 l 127.4663 79.1078 l 127.9199 78.6332 l 128.3734 77.8422 l
129.2393 75.9042 l 131.2597 70.4857 l 132.2493 68.5477 l 132.744 67.994 l 133.1976 67.8358 l 133.6099 67.994 l 134.0635 68.5081 l 134.8469 70.4857 l
135.6303 73.7289 l 138.1455 88.4023 l 139.0938 92.9507 l 139.6298 94.5722 l 140.1246 95.4424 l 140.4133 95.6006 l 140.6607 95.6006 l 141.1967 95.0073 l
141.7327 93.7021 l 142.2687 91.7246 l 143.5469 85.1591 l 144.7839 77.0512 l 147.7114 56.1287 l 149.072 47.7043 l 149.6905 44.6985 l 150.309 42.5231 l
150.845 41.3762 l 151.0924 41.1389 l 151.3398 41.1389 l 151.6285 41.3762 l 151.9583 41.9694 l 152.5356 44.1052 l 153.0716 47.5461 l 153.6488 52.3713 l
154.6384 63.6038 l 156.865 93.4253 l 157.9782 105.0533 l 158.5142 108.8897 l 159.0915 111.5396 l 159.6275 113.0426 l 159.9161 113.3985 l 160.246 113.4776 l
160.6996 113.0426 l 161.1943 112.0142 l 161.7304 110.3531 l 162.3076 107.98 l 163.4209 102.2056 l 166.5545 84.3286 l 167.5029 79.8197 l 168.3688 76.6161 l
169.2347 74.4804 l 169.647 73.808 l 170.0593 73.3729 l 170.4716 73.1752 l 170.9252 73.1356 l 172.5745 73.6893 l 173.3167 73.6893 l 173.729 73.452 l
174.1413 73.0565 l 174.9247 71.6722 l 175.7494 69.3783 l 176.6152 66.056 l 179.5427 52.49 l 180.5735 48.2581 l 181.1096 46.5574 l 181.6044 45.4104 l
182.0579 44.738 l 182.4702 44.5798 l 182.7588 44.738 l 183.0887 45.1731 l 183.6247 46.7551 l 184.202 49.3655 l 184.738 53.0437 l 185.81 63.1292 l
187.8304 87.0971 l 188.6963 96.0752 l 189.6447 103.1548 l 190.1394 105.4092 l 190.593 106.754 l 190.8816 107.1495 l 191.1702 107.2681 l 191.5001 107.0704 l
191.7887 106.5957 l 192.4485 104.7764 l 193.1494 101.731 l 194.675 92.5552 l 197.8499 69.1805 l 199.1693 60.4397 l 199.8703 56.6429 l 200.53 53.9138 l
201.1073 52.134 l 201.3959 51.5803 l 201.6845 51.3035 l 201.9731 51.2639 l 202.2205 51.3826 l 202.7153 52.3318 l 203.2101 54.1116 l 203.7461 56.7615 l
204.6945 63.8016 l 206.5499 80.769 l 207.3746 87.4135 l 208.2817 92.9111 l 208.7352 94.77 l 209.1888 96.0752 l
S Q
q 0.3985 w [2.98883 1.99255] 0 d
150.6005 26.7819 m 150.6005 41.7824 l
S Q
Q
q 0.49814 w [] 0 d
152.2942 41.7824 m 152.2942 42.7178 151.5359 43.476 150.6005 43.476 c 149.6651 43.476 148.9069 42.7178 148.9069 41.7824 c 148.9069 40.847 149.6651 40.0887 150.6005 40.0887 c 151.5359 40.0887 152.2942 40.847 152.2942 41.7824 c h 150.6005 41.7824 m
B Q
q 0.19925 w [] 0 d
287.1152 26.7819 m 287.1152 31.0338 l 320.102 26.7819 m 320.102 31.0338 l 353.0888 26.7819 m 353.0888 31.0338 l 386.0755 26.7819 m 386.0755 31.0338 l
419.0623 26.7819 m 419.0623 31.0338 l 287.1152 123.6866 m 287.1152 119.4346 l 320.102 123.6866 m 320.102 119.4346 l 353.0888 123.6866 m 353.0888 119.4346 l
386.0755 123.6866 m 386.0755 119.4346 l 419.0623 123.6866 m 419.0623 119.4346 l
S Q
q 0.19925 w [] 0 d
270.6218 30.2428 m 274.8736 30.2428 l 270.6218 47.5472 m 274.8736 47.5472 l 270.6218 64.8516 m 274.8736 64.8516 l 270.6218 82.156 m 274.8736 82.156 l
270.6218 99.4604 m 274.8736 99.4604 l 270.6218 116.7648 m 274.8736 116.7648 l 435.5557 30.2428 m 431.3039 30.2428 l 435.5557 47.5472 m 431.3039 47.5472 l
435.5557 64.8516 m 431.3039 64.8516 l 435.5557 82.156 m 431.3039 82.156 l 435.5557 99.4604 m 431.3039 99.4604 l 435.5557 116.7648 m 431.3039 116.7648 l
S Q
q 0.3985 w [] 0 d
270.6218 26.7819 m 270.6218 123.6866 l 435.5557 123.6866 l 435.5557 26.7819 l 270.6218 26.7819 l h
S Q
q
270.6218 26.7819 m 435.5557 26.7819 l 435.5557 123.6866 l 270.6218 123.6866 l h
W n
q 0.3985 w [] 0 d
270.6218 64.8516 m 435.5557 64.8516 l
S Q
q 0.49814 w [] 0 d
269.0715 30.9349 m 272.766 33.3575 l 276.4605 35.6071 l 280.023 37.5971 l 283.7176 39.5006 l 287.4451 41.231 l 291.3375 42.875 l 295.197 44.3458 l
299.2543 45.7302 l 302.9159 46.855 l 306.9403 47.9798 l 311.0636 49.018 l 315.5498 50.0563 l 319.6072 50.9215 l 324.3573 51.8733 l 340.9826 54.9881 l
347.58 56.2859 l 353.9794 57.6702 l 359.95 59.1411 l 363.4136 60.0928 l 366.5473 61.0446 l 369.4502 61.9963 l 372.353 63.0346 l 375.2229 64.1594 l
377.8618 65.2842 l 380.6327 66.582 l 383.2057 67.8798 l 386.0096 69.4372 l 388.9124 71.1677 l 391.6833 72.9846 l 394.3552 74.8881 l 397.0931 76.9647 l
399.831 79.2142 l 402.5029 81.5503 l 405.2738 84.146 l 409.9579 88.8182 l 414.906 94.1825 l 419.5571 99.4604 l 431.0035 112.7848 l 437.172 119.62 l
S Q
q 0.3985 w [2.98883 1.99255] 0 d
376.8633 26.7819 m 376.8633 64.8516 l
S Q
Q
q 0.49814 w [] 0 d
378.557 64.8516 m 378.557 65.787 377.7987 66.5452 376.8633 66.5452 c 375.9279 66.5452 375.1696 65.787 375.1696 64.8516 c 375.1696 63.9162 375.9279 63.1579 376.8633 63.1579 c 377.7987 63.1579 378.557 63.9162 378.557 64.8516 c h 376.8633 64.8516 m
B Q
Q}}%
\put(41.5433,17.1682){\footnotesize $0$}%
\put(82.7756,17.1682){\footnotesize $1$}%
\put(124.0079,17.1682){\footnotesize $2$}%
\put(165.2403,17.1682){\footnotesize $3$}%
\put(206.4726,17.1682){\footnotesize $4$}%
\put(28.2366,28.2629){\footnotesize $-1$}%
\put(21.0689,48.495){\footnotesize $-0.5$}%
\put(35.4042,67.3988){\footnotesize $0$}%
\put(28.2366,88.046){\footnotesize $0.5$}%
\put(35.4042,106.9497){\footnotesize $1$}%
\put(123.6597,5.4074){\small $\eta$}%
\put(11.107,55.2561){\small \rotatebox{90}{\smash{$\ell(\eta)-a\eta$}}}%
\put(281.2275,17.1682){\footnotesize $-2$}%
\put(314.2143,17.1682){\footnotesize $-1$}%
\put(350.7849,17.1682){\footnotesize $0$}%
\put(383.7717,17.1682){\footnotesize $1$}%
\put(416.7584,17.1682){\footnotesize $2$}%
\put(255.0112,27.7687){\footnotesize $-2$}%
\put(255.0112,45.0731){\footnotesize $-1$}%
\put(262.1788,61.9624){\footnotesize $0$}%
\put(262.1788,79.2668){\footnotesize $1$}%
\put(262.1788,96.5712){\footnotesize $2$}%
\put(262.1788,113.8756){\footnotesize $3$}%
\put(350.233,4.5772){\small $\gamma$}%
\put(245.0493,60.3671){\small \rotatebox{90}{\smash{$G_{30}(\gamma)$}}}%
\end{picture}}
\newcommand{\JacobiInverse}{%
\setlength{\unitlength}{1bp}%
\begin{picture}(402.7284,205.517)%
\ifJacobiMarks\put(-4,0){\color{blue}\rule{1.2pt}{205.517bp}}\fi%
\put(0,19.418){\includegraphics[width=43mm]{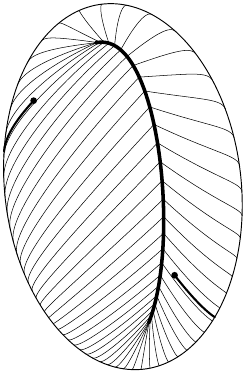}}%
\put(0,0){\JacobiLines{q 0 g 0 G
q 0.3985 w [] 0 d 1 g
18.5506 158.652 17.5322 12.3771 re
f Q
q 0.3985 w [] 0 d 1 g
88.8669 71.4647 17.5322 12.3771 re
f Q
q 0.19925 w [] 0 d
178.7436 29.1401 m 178.7436 33.3918 l 219.2929 29.1401 m 219.2929 33.3918 l 322.7809 29.1401 m 322.7809 33.3918 l 385.7189 29.1401 m 385.7189 33.3918 l
178.7436 168.5592 m 178.7436 164.3075 l 219.2929 168.5592 m 219.2929 164.3075 l 322.7809 168.5592 m 322.7809 164.3075 l 385.7189 168.5592 m 385.7189 164.3075 l
S Q
q 0.19925 w [] 0 d
169.8811 44.0778 m 174.133 44.0778 l 169.8811 68.9741 m 174.133 68.9741 l 169.8811 93.8704 m 174.133 93.8704 l 169.8811 118.7667 m 174.133 118.7667 l
169.8811 143.663 m 174.133 143.663 l 397.1752 44.0778 m 392.9233 44.0778 l 397.1752 68.9741 m 392.9233 68.9741 l 397.1752 93.8704 m 392.9233 93.8704 l
397.1752 118.7667 m 392.9233 118.7667 l 397.1752 143.663 m 392.9233 143.663 l
S Q
q 0.3985 w [] 0 d
169.8811 29.1401 m 169.8811 168.5592 l 397.1752 168.5592 l 397.1752 29.1401 l 169.8811 29.1401 l h
S Q
q
169.8811 29.1401 m 397.1752 29.1401 l 397.1752 168.5592 l 169.8811 168.5592 l h
W n
q 0.3985 w [] 0 d
169.8811 93.8704 m 397.1752 93.8704 l
S Q
q 0.49814 w [0.49814 1.99255] 0 d
219.2929 29.1401 m 219.2929 168.5592 l 322.7809 29.1401 m 322.7809 168.5592 l
S Q
q 0.49814 w [] 0 d
178.8411 175.5302 m 179.1047 159.248 l 179.6976 147.0488 l 180.3564 140.526 l 181.147 135.3476 l 181.9376 131.6629 l 183.5188 126.5343 l 185.9564 121.4555 l
187.5376 119.0156 l 189.1188 116.9741 l 190.7 115.2314 l 193.1376 113.0405 l 197.1564 110.2023 l 202.6905 107.165 l 209.0811 104.4762 l 218.6999 101.0903 l
233.8529 96.2604 l 245.8434 92.6754 l 292.2246 80.0778 l 341.7681 65.5384 l 348.9493 63.248 l 354.5493 61.3061 l 359.3587 59.3144 l 364.1681 57.0239 l
367.3305 55.1318 l 369.7681 53.5384 l 373.7211 50.1525 l 376.1587 47.4637 l 377.7399 45.2728 l 380.1117 40.9409 l 381.6928 36.7583 l 383.3399 30.3849 l
384.394 22.8164 l 385.1846 10.667 l
S Q
q 0.49814 w [2.98883 2.98883] 0 d
178.9729 10.2687 m 179.2364 22.5177 l 180.0929 34.8164 l 181.147 42.584 l 182.7282 49.2562 l 185.1658 55.4305 l 187.5376 59.6629 l 189.1188 61.9036 l
191.5564 64.6919 l 193.9282 67.082 l 196.2999 69.1235 l 201.8999 73.0073 l 208.2905 76.5426 l 214.6811 79.331 l 221.9282 81.7708 l 228.3187 83.4637 l
235.4999 84.9077 l 265.0811 89.6878 l 278.6529 92.1774 l 290.6434 94.6671 l 302.634 97.555 l 323.387 103.2812 l 341.7681 109.0571 l 348.1587 111.3476 l
353.7587 113.5385 l 358.5681 115.7293 l 362.5211 117.8206 l 365.7493 119.7625 l 368.9117 122.0032 l 371.3493 123.9949 l 373.7211 126.3351 l 376.1587 129.2231 l
377.7399 131.5634 l 379.321 134.4513 l 380.9022 138.136 l 382.5493 143.3144 l 383.3399 146.9991 l 384.1305 152.2273 l 384.987 162.8331 l 385.4481 175.0323 l
S Q
Q
q 0.49814 w [] 0 d
243.4676 93.8704 m 243.4676 94.8058 242.7093 95.5641 241.7739 95.5641 c 240.8385 95.5641 240.0802 94.8058 240.0802 93.8704 c 240.0802 92.935 240.8385 92.1767 241.7739 92.1767 c 242.7093 92.1767 243.4676 92.935 243.4676 93.8704 c h 241.7739 93.8704 m
B Q
q 0.49814 w [] 0 d
288.6503 93.8704 m 288.6503 94.8058 287.892 95.5641 286.9567 95.5641 c 286.0213 95.5641 285.263 94.8058 285.263 93.8704 c 285.263 92.935 286.0213 92.1767 286.9567 92.1767 c 287.892 92.1767 288.6503 92.935 288.6503 93.8704 c h 286.9567 93.8704 m
B Q
Q}}%
\put(19.3476,161.3862){\small $y^{(1)}$}%
\put(89.6639,74.1989){\small $y^{(2)}$}%
\put(170.2113,19.9913){\footnotesize $-\chi_0$}%
\put(216.989,19.5264){\footnotesize $0$}%
\put(315.3751,18.5799){\footnotesize $\pi/2$}%
\put(372.3407,19.9913){\footnotesize $\pi-\chi_0$}%
\put(154.2705,41.6037){\footnotesize $-1$}%
\put(147.1029,66.9567){\footnotesize $-0.5$}%
\put(161.4381,90.9812){\footnotesize $0$}%
\put(154.2705,116.7492){\footnotesize $0.5$}%
\put(161.4381,140.7737){\footnotesize $1$}%
\put(190.5,157.8665){\small left}%
\put(242.5,158.8637){\small middle branch}%
\put(347.5,158.8662){\small right}%
\put(278.5238,68.0094){\small $y^{(1)}$}%
\put(296.9708,108.3414){\small $y^{(2)}$}%
\put(280.4113,4.5775){\small $\chi$}%
\put(139.6316,94.1104){\small \rotatebox{90}{\smash{$S'$}}}%
\end{picture}}
\fi
\usepackage{fancyhdr}
\usepackage[unicode,bookmarksnumbered,colorlinks]{hyperref}
\definecolor{ink}{HTML}{183951}
\hypersetup{linkcolor=ink,citecolor=ink,urlcolor=ink,
pdftitle={Computing Geodesics on a Triaxial Ellipsoid. The Direct and Inverse Problems},pdfauthor={V. K. Ionkin, V. A. Chertopolokhov, V. A. Kibkalo}}
\newcommand{\RR}{\mathbb R}
\newcommand{\ZZ}{\mathbb Z}
\newcommand{\dd}{\,\mathrm d}
\newcommand{\dif}{\mathrm d}
\newcommand{\ii}{\mathrm i}
\newcommand{\tp}{^{\mathrm T}}
\newcommand{\Norm}[1]{\lVert #1\rVert}
\newcommand{\eps}{\varepsilon}
\newcommand{\e}[2]{#1\cdot 10^{#2}}
\newcommand{\vt}[2]{\begin{pmatrix}#1\\#2\end{pmatrix}}
\DeclareMathOperator{\sgn}{sgn}
\newtheorem{theorem}{Theorem}
\newtheorem{lemma}{Lemma}
\newtheorem{corollary}{Corollary}
\newtheorem{prop}{Proposition}
\makeatletter
\renewcommand{\@makecaption}[2]{\vskip\abovecaptionskip
  {\small\sbox\@tempboxa{#1. #2}%
   \ifdim\wd\@tempboxa>\hsize #1. #2\par\else\hb@xt@\hsize{\hfil\box\@tempboxa\hfil}\fi}%
  \vskip\belowcaptionskip}
\makeatother
\ifdefined\XeTeXversion
  \def\pdfliteral direct#1{}
\fi
\begin{document}
\thispagestyle{plain}
\begin{center}
{\LARGE\bfseries Computing Geodesics on a Triaxial Ellipsoid.\\[3pt]
   The Direct and Inverse Problems\par}
\vspace{10pt}

{\large
V.\,K.~Ionkin$^{1,2}$,
  V.\,A.~Kibkalo$^{1}$
  V.\,A.~Chertopolokhov$^{2}$,
  \par}

\vspace{6pt}

{\small\itshape
$^{1}$Faculty of Mechanics and Mathematics, Lomonosov Moscow State
University,  Moscow, Russia\\[3pt]
  $^{2}$Research Institute for Brain Development and Peak Performance,
RUDN University,  Moscow, Russia
  \par}

\vspace{4pt}

{\small
  \href{mailto:ionkin-slavik@yandex.ru}{ionkin-slavik@yandex.ru}
  \par}
\end{center}

\begin{quotation}\small
\noindent\textbf{Abstract.}
We consider Jacobi’s problem of a particle moving freely on the surface of a triaxial ellipsoid. The direct problem is to determine the coordinates and velocity vector of the particle given its initial position, direction of motion, and the length of the arc travelled. The inverse problem is to find a shortest geodesic between two given points. For regular geodesics, we derive an explicit formula for the reduced length in terms of Riemann theta functions. The formula remains valid at points of tangency with the caustic, where the integrals in von Braunmühl’s formula diverge, and beyond them. For two distinct points, neither of which lies in a coordinate plane, we reduce the inverse problem to finding the unique zero of a strictly monotone function of one variable. We propose an algorithm that finds this zero without solving the direct problem. For both families of regular geodesics, we determine from the initial data all the constants in the classical solution expressed in real theta series, including the initial phase and the signs of the prefactors. We establish when to apply Poisson summation as a single pair of adjacent branch points coalesces. We prove that, with this choice of series, the number of terms required to compute each coordinate to a prescribed absolute accuracy remains bounded uniformly in the phase. For arcs of arbitrary length, we derive an explicit bound on the position error after a single correction step. The bound is cubic in the residual. We correct previously published formulas for the coordinates and arc length of geodesics passing through umbilic points. We compare the proposed algorithms with existing methods, including those implemented in the GeographicLib library. Numerical experiments demonstrate the advantages of the proposed algorithms in terms of accuracy and computational speed.

\end{quotation}

\section{Introduction}
Many problems require us to track the trajectories of dynamical systems to a prescribed accuracy.
The methods commonly used for this purpose tend to accumulate errors, which limits their use in problems where the algorithms must run continuously.

In completely integrable Hamiltonian systems, studied by A.\,T.~Fomenko and his school~\cite{bf}, trajectories on compact regular common level sets of the first integrals can be described as motions of points on manifolds called Liouville tori.
A wide range of tools is available for describing the topology of such systems at different levels of the first integrals and the bifurcations of their Liouville tori as these levels vary~\cite[\S\,49, part~A, p.~239]{arnold}~\cite{fomenko1986,bf}.
Among these tools are marked Fomenko--Zieschang molecules.
For nondegenerate integrable Hamiltonian systems with two degrees of freedom, they allow one to classify the global structure of the entire Liouville foliation on a fixed regular compact energy surface~\cite{fz1990}.

The study of integrable billiards has led to another way of modeling such systems.
It has been shown that billiard books can realize any nondegenerate bifurcation of two-dimensional Liouville tori~\cite{vk2018}, as well as any rough Fomenko molecule~\cite{vk2021}.
For a number of well-known integrable Hamiltonian systems, billiard models with the same Fomenko--Zieschang invariants have been constructed~\cite{vf2017}.
This makes it possible to study the topological properties of these systems by means of their billiard models.

These results allow us to describe the topology of the system.
In designing numerical algorithms, it is important to distinguish between motion on regular tori and motion on singular level sets of the first integrals.
Let us give a few examples of problems in which trajectories must be computed to a prescribed accuracy.

To render an image by ray tracing, one needs to determine the position of a ray at various instants of time.
In a homogeneous medium in Euclidean space, light travels in a straight line, which greatly simplifies the problem.
In a curved space, geodesics play the role of straight lines.
The computations can then become quite involved and require more elaborate algorithms.

The problem of constructing geodesics in non-Euclidean spaces with complicated geometry arises quite often in mathematical physics. One example is the motion of a body of small mass in the gravitational field of a rotating black hole.
P.~Lynch and O.~Burke~\cite{lynch2025} considered the conversion between three sets of angular variables used to describe the same orbit in the Kerr metric.
Their approach is similar to the one we propose here, and we plan to apply our algorithm to this problem as well.

In recent years, machine learning methods have come into wide use in the study of dynamical systems.
These include sparse identification of nonlinear dynamics (SINDy), deep neural networks (DNNs), physics-informed neural networks (PINNs), and others.
They are used to recover equations of motion from experimental data, to find first integrals, and to predict the behavior of a system over long time intervals.
Differential neural networks, in particular, are used to identify unknown dynamical systems~\cite{poznyak2001,ballesteros2021}.
The equations governing the evolution of the weights form part of the system of equations for the identifier, so the network learns as it runs.
In numerical experiments, a reference trajectory can be used to train a neural network identifier or predictor~\cite{poznyak2023,chertopolokhov2026}.
How reliably we can estimate the model error depends on how accurately we compute this trajectory.

These examples motivate us to seek ways of computing trajectories of dynamical systems to a prescribed accuracy.
As our model system, we have chosen Jacobi's problem of the geodesic motion of a particle on a triaxial ellipsoid.
A.\,V.~Bolsinov and A.\,T.~Fomenko~\cite[\S\,2]{bf1995} described the Liouville foliation of this system and computed the rotation function on the regular tori.
Of particular interest to us is the saddle level of the additional integral.
It corresponds to geodesics passing through umbilic points.
Section~\ref{sec:umb} is devoted to their computation.

As the shortest semiaxis of the ellipsoid tends to zero, we obtain in the limit a billiard inside an ellipse~\cite[Section~2.1]{billiards}.
The umbilic points then become the foci of the ellipse, and the lines of curvature correspond to arcs of confocal ellipses and hyperbolas.

In 1839, C.~Jacobi~\cite{jac} reduced the problem of geodesics on a triaxial ellipsoid to quadratures.
K.~Weierstrass~\cite{wei} and A.~von Braunmühl~\cite{braun} obtained the solution in terms of theta functions.
Yu.\,N.~Fedorov~\cite{fedorov2005} used algebro-geometric methods
to describe families of closed geodesics cut out on a triaxial
ellipsoid by algebraic surfaces. In billiards on the ellipsoid,
a particle follows geodesics between elastic reflections at the
intersections of the ellipsoid with confocal quadrics.
V.~Dragovi\'c and M.~Radnovi\'c~\cite[Theorem~7]{dragovic2006}
gave a criterion in terms of Abelian integrals for such a
trajectory to close. S.~Abenda and
P.\,G.~Grinevich~\cite{abenda2010} showed how to vary
the parameters of the system while preserving the period and the
number of reflections per period. To compute geodesics passing
through umbilic points, we started from Fedorov's earlier formulas
for the Cartesian coordinates and the arc length~\cite[\S\,4,
pp.~278 and~280]{fedorov1999}.
In Section~\ref{sec:umb} we derive corrected versions of these formulas.

In addition to the direct problem described above, applications, particularly in geodesy, also give rise to the inverse problem of finding a shortest geodesic between two given points on the ellipsoid.
C.~Karney~\cite{karney2026} solved both problems using Jacobi's quadratures directly.
In this approach one has to adjust the initial direction of the geodesic sought.
To apply Newton's method, one needs to know the rate at which the endpoint of the arc moves as the initial direction is rotated, that is, the reduced length of the geodesic.
Karney notes~\cite[Section~10]{karney2026} that he knows of no formula for the reduced length when the three semiaxes are distinct, and for this reason his method does not use the derivative.
As it turns out, von Braunmühl~\cite{braun1883} obtained such a formula as early as 1883.
The integrals in it, however, diverge as soon as the geodesic touches the caustic, that is, the line of curvature that bounds it.

In this paper we have compared various forms of the solution of Jacobi's problem and used them to develop efficient algorithms for solving the direct and inverse problems.
In doing so, we have extended von Braunmühl's formula for the reduced length to cover the case where the geodesic touches the caustic.
In our study of shortest geodesics, we have used the results of Itoh and Kiyohara~\cite{ik2004,ik}.

In Theorem~\ref{th:main} we give the solution of the direct problem in terms of real theta series for both families of regular geodesics.
We show how to determine the initial phase and the signs of the factors from the given position and velocity of the particle.

We determine which of the two theta series to sum for geodesics close to those passing through umbilic points and for ellipsoids that are highly flattened or nearly biaxial (Proposition~\ref{pr:close}).
We estimate the error in the position of the particle at a given distance (Theorem~\ref{th:accuracy}) and prove the corrected formulas for geodesics passing through umbilic points (Theorem~\ref{th:umb}).
We express the reduced length in terms of theta functions (Theorem~\ref{th:reduced}).
We prove that for two distinct points, neither of which lies in a coordinate plane, the inverse problem reduces to finding the unique root of a strictly monotone function of one variable (Theorem~\ref{th:inverse}).
From this we also derive the known theorem~\cite{ik2004} describing the points at which geodesics on the ellipsoid cease to be shortest.
The program used to obtain the numerical results of Section~\ref{sec:experiments} accompanies the paper.

\section{Formulation of the problem and Jacobi's equations}\label{sec:jacobi}
Let $0<D_1<D_2<D_3$ be the squares of the lengths of the semiaxes of the ellipsoid, and let $X=(X_1,X_2,X_3)\tp$ be the position vector of a particle.
The equation of the surface and the condition that the velocity vector lie in the tangent plane are
\begin{equation}\label{surf}
\begin{aligned}
\frac{X_1^2}{D_1}+\frac{X_2^2}{D_2}+\frac{X_3^2}{D_3}&=1\\
\frac{X_1X'_1}{D_1}+\frac{X_2X'_2}{D_2}+\frac{X_3X'_3}{D_3}&=0
\end{aligned}
\end{equation}

Since the constraint force is perpendicular to the velocity, the speed remains constant.
We may therefore take as our parameter the signed arc length $s$ measured from the initial point $x$ in the direction of motion.
Here and below, a prime on a coordinate or any other function of the point denotes differentiation with respect to $s$.

The acceleration of the particle is normal to the surface, that is, it is proportional to the vector $D^{-1}X$.
To find the factor of proportionality, it suffices to differentiate the equation of the ellipsoid twice.
We thus obtain the initial value problem
\begin{equation}\label{ode}
 X''=-\frac{(X')\tp D^{-1}X'}{X\tp D^{-2}X}\,D^{-1}X,\qquad
 X(0)=x,\qquad X'(0)=v,
\end{equation}
where $D=\operatorname{diag}(D_1,D_2,D_3)$.
In the direct problem, we are to find $X(s)$ and $X'(s)$ for a given $s$.
We are interested, in particular, in arcs long enough for the particle to travel around the ellipsoid many times.
In the inverse problem, given two points $x$ and $y$, we are to find the length of a geodesic arc of minimum length between them (hereafter simply a shortest geodesic) and its directions at both endpoints.

In addition to the energy, Joachimsthal's integral~\cite{joach} is conserved along a geodesic.
Let $c$ denote its value multiplied by $D_1D_2D_3$.
\begin{equation}\label{first}
 P=D_1D_2D_3\,X\tp D^{-2}X,\qquad c=P\, (X')\tp D^{-1}X'.
\end{equation}
On differentiating the expression for $c$, we find that the two terms cancel by virtue of~\eqref{ode}.
Let us pass to elliptic coordinates.
Consider the family of quadrics confocal with the given ellipsoid
\[
 \sum_{i=1}^{3}\frac{X_i^2}{D_i-\lambda}=1.
\]
At any point of the ellipsoid outside the coordinate planes, one root of this equation in $\lambda$ is zero.
The other two, $\lambda_1$ and $\lambda_2$, correspond to the one-sheeted and two-sheeted hyperboloids through the point.
These two roots are the elliptic coordinates of the point.
Bringing the fractions to a common denominator and canceling $\lambda$, we obtain the equation
\begin{equation}\label{roots}
 \lambda^2-(D_1+D_2+D_3-\Norm X^2)\lambda+P=0,\qquad
 D_1\le\lambda_1\le D_2\le\lambda_2\le D_3.
\end{equation}
By Viète's formulas, $P=\lambda_1\lambda_2$.
Writing the equation of the family of confocal quadrics in the form
\[
 \sum_{i=1}^3X_i^2\prod_{j\ne i}(D_j-\lambda)-\prod_{i=1}^3(D_i-\lambda)=\lambda(\lambda-\lambda_1)(\lambda-\lambda_2)
\]
and substituting $\lambda=D_1,D_2,D_3$ in turn, we obtain the following expressions for the Cartesian coordinates in terms of the elliptic coordinates
\begin{equation}\label{cart}
 X_i^2=D_i\frac{(D_i-\lambda_1)(D_i-\lambda_2)}
                  {\prod_{j\ne i}(D_i-D_j)},\qquad i=1,2,3.
\end{equation}

The curves along which one of the elliptic coordinates is constant are lines of curvature of the ellipsoid.
They intersect at right angles everywhere except at the four umbilic points, where $\lambda_1=\lambda_2=D_2$ and the normal curvature of the surface is the same in all directions.

For $\{j,k\}=\{1,2\}$, put
\[
 w_j=\tfrac12\lambda_j(\lambda_j-\lambda_k)\lambda'_j,\qquad
 R(\lambda)=-\lambda(\lambda-c)\prod_{i=1}^3(\lambda-D_i).
\]
In the notation of this paper, Jacobi's equations~\cite{jac} (see also~\cite[p.~255, formula~(1.17)]{fedorov1999}) take the form
\begin{equation}\label{jacobi}
 w_j^2=R(\lambda_j),\qquad
 \sum_{j=1}^2\frac{\lambda_j\dd\lambda_j}{2w_j}=0,\qquad
 \sum_{j=1}^2\frac{\lambda_j^2\dd\lambda_j}{2w_j}=\dif s .
\end{equation}
The direction of motion determines the signs of $w_j$ at the initial point.
Differentiating the equation of the family of confocal quadrics with respect to $s$, we obtain
\begin{equation}\label{wj}
 w_j(0)=-\sum_{i=1}^3 x_i v_i\prod_{k\ne i}\big(\lambda_j(0)-D_k\big).
\end{equation}

Let us examine the range of values of the first integral $c$.
Consider first a point $X$ outside the coordinate planes.
Put
\[
    n_j=(D-\lambda_j I)^{-1}X,\qquad
    u_j=\frac{n_j}{\|n_j\|},\qquad j=1,2.
\]
The vectors $n_1$, $n_2$, and $D^{-1}X$ are normal to the three confocal quadrics through $X$ and are therefore mutually orthogonal.
It follows that $u_1$ and $u_2$ form an orthonormal basis of the tangent plane to the ellipsoid.
We may thus write the unit velocity vector in the form
\[
    v=u_1\cos\varphi+u_2\sin\varphi.
\]
Using the identity
\[
    D^{-1}n_j=\frac{1}{\lambda_j}
    \left(n_j-D^{-1}X\right)
\]
and the orthogonality of the above vectors, we obtain
\[
    u_1^\top D^{-1}u_1=\frac{1}{\lambda_1},
    \qquad
    u_2^\top D^{-1}u_2=\frac{1}{\lambda_2},
    \qquad
    u_1^\top D^{-1}u_2=0.
\]
Substituting these expressions and the expansion of the velocity vector into the definition of $c$ and recalling that $P=\lambda_1\lambda_2$, we obtain a formula that brings out the geometric meaning of the additional first integral
\begin{equation}\label{angle}
 c=\lambda_2\cos^2\varphi+\lambda_1\sin^2\varphi .
\end{equation}
Thus $\lambda_1\le c\le\lambda_2$.
For $D_1<c<D_3$, $c\ne D_2$, the elliptic coordinates range over the intervals

\begin{equation}\label{intervals}
\begin{array}{@{}c@{}}

\displaystyle
B_1=[D_1,\min(c,D_2)],\qquad
B_2=[\max(c,D_2),D_3].
\\[4pt]
\mbox{%
\setlength{\unitlength}{1pt}%
\begin{picture}(310,52)
%
\put(0,34){\vector(1,0){144}}
\put(72,34){\pdfliteral direct{q 1 0 0 rg}%
\rule[-0.8pt]{30pt}{1.6pt}%
\pdfliteral direct{Q}}
\multiput(12,31)(60,0){3}{\line(0,1){6}}
\put(102,31){\line(0,1){6}}
\put(12,46){\makebox(0,0){$D_1$}}
\put(72,46){\makebox(0,0){$D_2$}}
\put(102,46){\makebox(0,0){$c$}}
\put(132,46){\makebox(0,0){$D_3$}}
\put(42,25){\makebox(0,0)[t]
    {$\underbrace{\hspace{60pt}}_{\lambda_1}$}}
\put(117,25){\makebox(0,0)[t]
    {$\underbrace{\hspace{30pt}}_{\lambda_2}$}}
%
\put(166,34){\vector(1,0){144}}
\put(208,34){\pdfliteral direct{q 1 0 0 rg}%
\rule[-0.8pt]{30pt}{1.6pt}%
\pdfliteral direct{Q}}
\multiput(178,31)(60,0){3}{\line(0,1){6}}
\put(208,31){\line(0,1){6}}
\put(178,46){\makebox(0,0){$D_1$}}
\put(208,46){\makebox(0,0){$c$}}
\put(238,46){\makebox(0,0){$D_2$}}
\put(298,46){\makebox(0,0){$D_3$}}
\put(193,25){\makebox(0,0)[t]
    {$\underbrace{\hspace{30pt}}_{\lambda_1}$}}
\put(268,25){\makebox(0,0)[t]
    {$\underbrace{\hspace{60pt}}_{\lambda_2}$}}
\end{picture}%
}
\end{array}
\end{equation}

\begin{figure}[htbp]
\centering
\includegraphics[width=\linewidth]{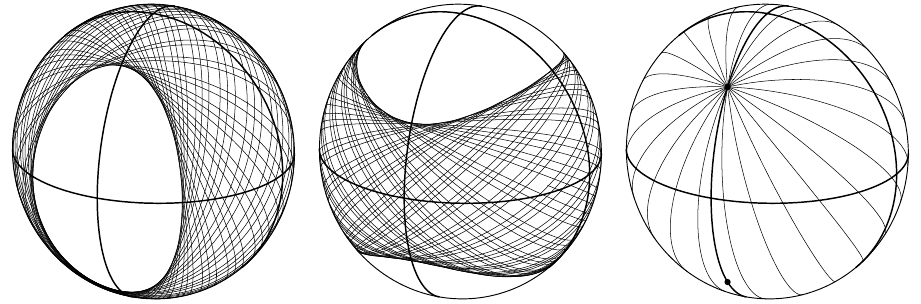}\par
\smallskip
\makebox[.333\linewidth]{\small (a) \ $D_1<c<D_2$}%
\makebox[.333\linewidth]{\small (b) \ $D_2<c<D_3$}%
\makebox[.333\linewidth]{\small (c) \ $c=D_2$}%
\caption{Geodesics on an ellipsoid with semiaxes $\sqrt{3.6}$, $2$, and $\sqrt{4.4}$.
Only the visible side is shown. The sections by the coordinate planes are drawn with heavy lines.
In (a) and (b), arcs of length~$700$ start at $(0,2,0)$ with initial velocities $(1,0,\sqrt{2})/\sqrt{3}$ and $(\sqrt{3},0,1)/2$, respectively.
The lines of curvature $\lambda_1=c$ and $\lambda_2=c$ to which these geodesics are tangent can be seen as the boundaries of the band swept out by each geodesic.
Panel (c) shows geodesics leaving the umbilic point $(3,0,\sqrt{11})/\sqrt{5}$ in different directions.
The dots mark the umbilic points.}
\label{fig:geometry}
\end{figure}

The geodesic then lies in a band bounded by the lines of curvature $\lambda_1=c$ or $\lambda_2=c$ to which it is tangent (Figure~\ref{fig:geometry}).
These lines form the caustic, and $c$ is therefore called the caustic parameter.
The geodesics with $c<D_2$ and those with $c>D_2$ form two distinct families.
For $c=D_1$ and $c=D_3$ we obtain the sections of the ellipsoid by the planes $X_1=0$ and $X_3=0$, respectively, while $c=D_2$ corresponds to geodesics passing through umbilic points.

As $c$ crosses $D_2$, one pair of Liouville tori gives way to another.
This bifurcation corresponds to the atom $C_2$~\cite[pp.~4--5]{bf1995}.

Following Jacobi, we introduce the parameter $\eta$ and the variables $z_j=-\lambda_j$ by setting
\begin{equation}\label{ds}
 \dif s=\lambda_1\lambda_2\dd\eta,\qquad \eta(0)=0.
\end{equation}
Equations~\eqref{jacobi} then take the form
\begin{equation}\label{abel}
 \sum_{j=1}^2\frac{\dd z_j}{2w_j}=\dif\eta,\qquad
 \sum_{j=1}^2\frac{z_j\dd z_j}{2w_j}=0,\qquad
 w_j^2=P_5(z_j),
\end{equation}
where
\[
 P_5(z)=R(-z)=z(z+c)\prod_{i=1}^3(z+D_i).
\]
Upon integration, the first sum becomes a sum of two Abelian integrals and varies linearly with $\eta$, while the second sum is constant.
Recovering the two points $(z_j,w_j)$ of the curve $w^2=P_5(z)$ from these sums is precisely the Jacobi inversion problem.

We shall call a geodesic regular if all five roots of $P_5$ are distinct.
It follows from~\eqref{intervals} that the derivative $\dif s/\dif\eta=P$ lies between the positive numbers $D_1\max(c,D_2)$ and $D_3\min(c,D_2)$.
In particular, each value of the arc length corresponds to a unique value of $\eta$.

\section{Solution of the direct problem}\label{sec:theta}

\subsection{Coordinates of a point on the geodesic}\label{sec:coord}
For completeness, we give the formulas for the position of a point at a given value of $\eta$. We first
specify the cycles and the normalization of the differentials, since the conventions
in~\cite{fedorov1999,alber,dubrovin1981} differ.

For now, assume that the geodesic is regular. Order the roots of $P_5$ so that $e_1<\ldots<e_5=0$. Then
$e_1=-D_3$ and $e_4=-D_1$, while the order of $-D_2$ and $-c$ depends on which of the two families the
geodesic belongs to. By~\eqref{intervals}, $z_2=-\lambda_2\in[e_1,e_2]$ and $z_1=-\lambda_1\in[e_3,e_4]$.
To construct the Riemann surface of the curve~\eqref{abel}, take two copies of the extended complex plane
and cut each along $[e_1,e_2]$, $[e_3,e_4]$, and $[e_5,+\infty]$. Glue the upper bank of each cut on
either sheet to the lower bank of the corresponding cut on the other sheet. The resulting surface has
genus two.

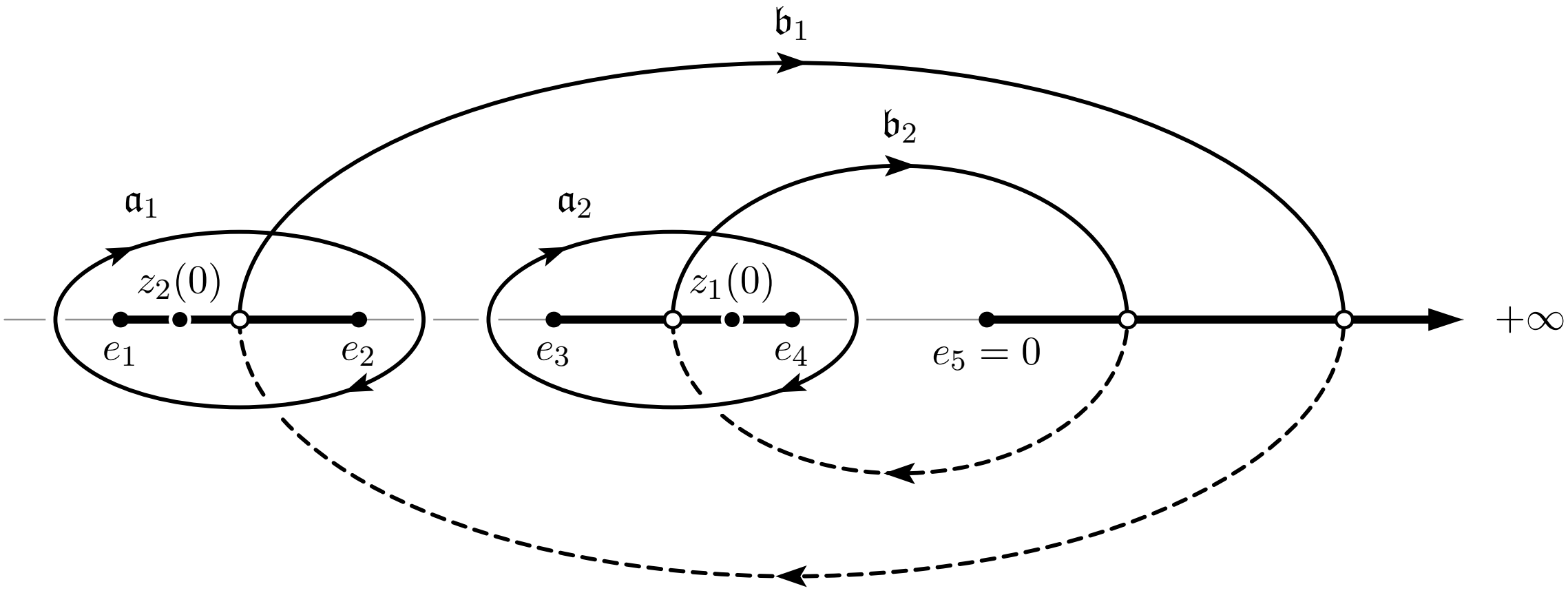
\begin{figure}[htbp]
\centering
\begingroup
\ifdefined\XeTeXversion
  \def\JCpdf#1{}%
\else
  \ifdefined\pdfliteral
    \let\JCpdf\pdfliteral
  \else
    \def\JCpdf{\pdfextension literal}%
  \fi
\fi
\unitlength=\dimexpr\linewidth/1500-1sp\relax
\edef\JCscale{\csname strip@pt\endcsname\dimexpr\unitlength*800/803\relax}
\def\JCblue{0 0 0}
\def\JCred{0 0 0}
\def\JCtip{15 0 m -14 10 l -8 0 l -14 -10 l h f}
\def\JCarcs{%
  205 0 m 205 130.89 433.34 237 715 237 c
  996.66 237 1225 130.89 1225 0 c S
  605 0 m 605 78.42 699.02 142 815 142 c
  930.98 142 1025 78.42 1025 0 c S}
\def\JCoval{%
  -170 0 m -170 44.74 -93.89 81 0 81 c
  93.89 81 170 44.74 170 0 c
  170 -44.74 93.89 -81 0 -81 c
  -93.89 -81 -170 -44.74 -170 0 c h}
\def\JCloop#1{%
  q 1 0 0 1 #1 0 cm
  1 G 18 w \JCoval\space S
  \JCblue\space RG \JCblue\space rg 3.7 w \JCoval\space S
  q 0.836 0.334 -0.334 0.836 -109.3 62.05 cm \JCtip\space Q
  q -0.836 -0.334 0.334 -0.836 109.3 -62.05 cm \JCtip\space Q
  Q}
\def\JCdot#1{#1 0 m #1 0 l S}
\def\JCchanges{\JCdot{205} \JCdot{605} \JCdot{1025} \JCdot{1225}}
\definecolor{JCblue}{RGB}{0,0,0}
\definecolor{JCred}{RGB}{0,0,0}
\def\JCname#1#2#3{\makebox(0,0){\color{#1}$\mathfrak{#2}_{#3}$}}
\begin{picture}(1500,561)(-30,-252)
  \put(0,0){\JCpdf{%
    q \JCscale\space 0 0 \JCscale\space 0 0 cm 1 J 1 j
    0.56 G 1.6 w -12 0 m 1335 0 l S
    0 G 0 g 7.4 w 95 0 m 315 0 l 495 0 m 715 0 l 895 0 m 1312 0 l S
    1335 0 m 1303 10.5 l 1303 -10.5 l h f
    14.5 w \JCdot{95} \JCdot{315} \JCdot{495} \JCdot{715} \JCdot{895}
    \JCred\space RG \JCred\space rg 3.7 w
    q 1 0 0 -1 0 0 cm [12 8.6] 0 d \JCarcs\space Q
    q -1 0 0 -1 715 -237 cm \JCtip\space Q
    q -1 0 0 -1 815 -142 cm \JCtip\space Q
    \JCloop{205} \JCloop{605}
    \JCarcs\space
    q 1 0 0 1 715 237 cm \JCtip\space Q
    q 1 0 0 1 815 142 cm \JCtip\space Q
    18 w \JCchanges\space 1 G 12 w \JCchanges\space
    Q}}
  \put(95,-32){\makebox(0,0){$e_1$}}
  \put(315,-32){\makebox(0,0){$e_2$}}
  \put(495,-32){\makebox(0,0){$e_3$}}
  \put(715,-32){\makebox(0,0){$e_4$}}
  \put(895,-32){\makebox(0,0){$e_5=0$}}
  \put(1397,0){\makebox(0,0){$+\infty$}}
  \put(115,106){\JCname{JCblue}{a}{1}}
  \put(515,106){\JCname{JCblue}{a}{2}}
  \put(715,274){\JCname{JCred}{b}{1}}
  \put(815,179){\JCname{JCred}{b}{2}}

  \put(150,0){\color{white}\circle*{21}}
  \put(150,0){\color{black}\circle*{14}}
  \put(150,34){\makebox(0,0){$z_2(0)$}}
  \put(660,0){\color{white}\circle*{21}}
  \put(660,0){\color{black}\circle*{14}}
  \put(660,34){\makebox(0,0){$z_1(0)$}}

\end{picture}%
\endgroup
\caption{Projections of the cycles onto the $z$-plane. Thick lines indicate the cuts and open circles mark
the crossings between sheets. Solid arcs lie on the first sheet and dashed arcs on the second.}
\label{fig:jacobi-cycles}
\end{figure}

An integral between two points on this surface generally depends on the path. To construct the Riemann
matrix in the definition of the theta function, we need the periods of $\dif z/w$ and $z\dd z/w$. For each
differential, it suffices to compute the periods along the four cycles in Figure~\ref{fig:jacobi-cycles}.
All other periods are integer linear combinations of these four.

We call the sheet on which $w>0$ on the upper bank of $[e_1,e_2]$ the first sheet. Let $\mathfrak a_1$ and
$\mathfrak a_2$ be clockwise loops on this sheet around $[e_1,e_2]$ and $[e_3,e_4]$, respectively. The
cycle $\mathfrak b_j$ runs from the $j$th cut to the third cut on the first sheet and returns on the
second. The cycles $\mathfrak a_j$ and $\mathfrak b_j$ intersect only once on the surface. The apparent
crossing in the lower half-plane occurs only in projection, since the two arcs lie on different sheets.

To compute the integrals along these cycles, set
\[
 J(l_1,l_2)=\int_{l_1}^{l_2}\vt{1}{z}
 \frac{\dd z}{\sqrt{|P_5(z)|}},
 \qquad J_j=J(e_j,e_{j+1}),\quad j=1,\ldots,4.
\]

Let us deform the paths of integration toward the real axis. We can then compute the cycle integrals from
the $J_i$ by accounting for the phase of the square root as well as its absolute value. As we approach the
real axis from above, the successive intervals from $e_1$ to $e_5$ contribute the factors $1,\ii,-1,-\ii$.

Both the sign of $w$ and the direction of integration reverse from one bank of a cut to the other. Hence
\[
 \oint_{\mathfrak a_1}\vt{1}{z}\frac{\dd z}{w}=2J_1,
 \qquad
 \oint_{\mathfrak a_2}\vt{1}{z}\frac{\dd z}{w}=-2J_3.
\]

On $\mathfrak b_1$ and $\mathfrak b_2$, the contributions along the cuts cancel, while those between the
cuts add. Thus
\[
 \oint_{\mathfrak b_1}\vt{1}{z}\frac{\dd z}{w}
 =2\ii(J_2-J_4),
 \qquad
 \oint_{\mathfrak b_2}\vt{1}{z}\frac{\dd z}{w}
 =-2\ii J_4.
\]

Using these vectors as columns, we obtain the matrices of periods along $\mathfrak a_j$ and $\mathfrak
b_j$, respectively,
\[
 A=(2J_1,-2J_3),\qquad
 B=2\ii(J_2-J_4,-J_4).
\]

To use the standard definition of the Riemann theta function, we must normalize the differentials so that
their matrix of periods along $\mathfrak a_j$ is the identity. To do so, it suffices to multiply the
column of differentials on the left by $A^{-1}$. The first matrix then becomes the identity, and the
second becomes the Riemann matrix $A^{-1}B=\ii Y$, where $Y$ is the real symmetric positive definite
matrix that enters the definition of the theta function.

To see how this normalization affects~\eqref{abel}, multiply both equations by two and write them in
vector form,
\[
 \sum_{j=1}^2\vt{1}{z_j}\frac{\dd z_j}{w_j}
 =2\vt{1}{0}\dif\eta.
\]
Multiplying both sides on the left by $A^{-1}$ gives the normalized Abelian differentials. Let $U$ and $V$
be the first and second columns of $2A^{-1}$. In this notation,
\begin{equation}\label{period}
 Y=A^{-1}\big(2(J_2-J_4),-2J_4\big),
 \qquad (U,V)=2A^{-1}.
\end{equation}
By~\eqref{abel},
\begin{equation}\label{proisvodnaya}
 A^{-1}\sum_{j=1}^2\vt{1}{z_j}\frac{\dd z_j}{w_j}
 =U\underbrace{\sum_{j=1}^2\frac{\dd z_j}{2w_j}}_{\dd\eta}
 +V\underbrace{\sum_{j=1}^2\frac{z_j\dd z_j}{2w_j}}_{0}
 =U\dd\eta.
\end{equation}
Thus $U$ and $V$ describe how the sum of the normalized Abelian integrals varies with the first and second
sums of the original integrals, respectively. The second sum is constant along the geodesic, so $U$
determines both the direction and the speed of motion on the Jacobian of the curve. We will use $V$ to
compute the arc length.

To determine the initial position, we also need two incomplete integrals and the signs of the quantities
in~\eqref{wj}. Let
\[
 \widetilde J_1=J(e_1,z_2(0)),\quad \widetilde J_3=J(e_3,z_1(0)),\quad
 \sigma_j=\sgn w_j(0).
\]
If $w_j(0)=0$, the $j$th coordinate starts at a turning point. In this case, we take $\sigma_j$ to be the
sign of $w_j$ for small $s>0$. For each point $(z_j(0),w_j(0))$, choose a path from $-\infty$ along the
real axis that passes above the branch points. On either sheet,
\[
 \int_{-\infty}^{+\infty}\vt{1}{z}\frac{\dd z}{w}=0.
\]
Indeed, let us close the segment $[-R,R]$ with a semicircle $C_R$ in the upper half-plane. By Cauchy's
theorem,
\[
 \int_{-R}^{R}\vt{1}{z}\frac{\dd z}{w}
 =-\int_{C_R}\vt{1}{z}\frac{\dd z}{w}.
\]
Since $w^2$ is a polynomial of degree five, the integral on the right is $O(R^{-1/2})$ and tends to zero
as $R\to\infty$, as claimed.

On the first sheet, the integrals over $(-\infty,e_1)$, $(e_2,e_3)$, and $(e_4,e_5)$ are purely imaginary.
The last two are $\ii J_2$ and $-\ii J_4$, respectively, so
\[
 \int_{-\infty}^{e_1}\vt{1}{z}\frac{\dd z}{w}
 =\ii(J_4-J_2).
\]
Passing to the second sheet reverses the sign of $w$ and hence that of this integral.

On the first sheet, $w>0$ on the upper bank of the first cut and $w<0$ on the upper bank of the second. We
must therefore multiply the last expression by $\sigma_2$ for the path to $z_2(0)$ and by $-\sigma_1$ for
the path to $z_1(0)$.

We have shown that the derivative of the sum of the normalized Abelian integrals with respect to $\eta$ is
$U$. It remains to evaluate this sum at $\eta=0$.

We evaluate the two path integrals separately. On the first sheet,
\[
 \int_{-\infty}^{z_2(0)}\vt{1}{z}\frac{\dd z}{w}
 =\ii(J_4-J_2)+\widetilde J_1,
\]
\[
 \int_{-\infty}^{z_1(0)}\vt{1}{z}\frac{\dd z}{w}
 =\ii(J_4-J_2)+J_1+\ii J_2-\widetilde J_3
 =J_1-\widetilde J_3+\ii J_4.
\]
Choosing the appropriate sheet for each initial point, we add the two expressions and normalize to obtain
the initial value of the sum of the Abelian integrals,
\begin{equation}\label{sum}
 A^{-1}\big\{\sigma_2[\widetilde J_1+\ii(J_4-J_2)]
 -\sigma_1[J_1-\widetilde J_3+\ii J_4]\big\}.
\end{equation}
We split this expression into its real and imaginary parts,
\[
\underbrace{
A^{-1}[\sigma_2\widetilde J_1-
\sigma_1(J_1-\widetilde J_3)]
}_{p_0}
+
\underbrace{
iA^{-1}[\sigma_2(J_4-J_2)-\sigma_1J_4]
}_{iYb}.
\]
Here
\begin{equation}\label{phase}
 p_0=A^{-1}\big[\sigma_2 \widetilde J_1-\sigma_1(J_1-\widetilde J_3)\big],
 \qquad b=\tfrac12\vt{-\sigma_2}{\sigma_1},\qquad
 p=p_0+U\eta .
\end{equation}

Let $u$ denote the sum of the normalized Abelian integrals. Equations~\eqref{proisvodnaya} and~\eqref{sum}
give
\[
 u=A^{-1}\sum_{j=1}^2
 \int_\infty^{(z_j,w_j)}
 \vt{1}{z}\frac{\dd z}{w}
 =p+\ii Yb.
\]

By~\eqref{proisvodnaya}, as the point moves along the geodesic, the real part of $u$ varies linearly with
$\eta$ and the imaginary part remains constant. We call $p$ the phase and $p_0$ the initial phase. Thus
motion on the ellipsoid corresponds to linear motion in the variables $u$.

Let us recall the definition of the Riemann theta function with characteristic $(\alpha,\beta)$ in our
normalization~\cite{mum,dubrovin1981}. For $z\in\mathbb C^2$ we have
\[
 \Theta[\alpha,\beta](z)=
 \sum_{n\in\ZZ^2+\alpha}
 \exp\big\{-\pi n\tp Yn+2\pi\ii n\tp(z+\beta)\big\}.
\]
Here each component of $\alpha$ and $\beta$ is either $0$ or $1/2$. We abbreviate the characteristic as
$2\alpha_1\,2\alpha_2\mid 2\beta_1\,2\beta_2$.
Completing the square for $z=p+\ii Yb$ gives
\[
 \Theta[\alpha,\beta](p+\ii Yb)=
 e^{\pi b\tp Yb-2\pi\ii b\tp(p+\beta)}\,\Theta[\alpha+b,\beta](p).
\]
Since $2\alpha\in\ZZ^2$, the substitution $n\mapsto -n$ leaves the index set unchanged. Averaging the
original series and the transformed series gives
\begin{equation}\label{series}
 \Theta[\alpha,\beta](p)=
 \sum_{n\in\ZZ^2+\alpha}
 e^{-\pi n\tp Yn}
 \cos\big(2\pi n\tp(p+\beta)\big).
\end{equation}
Every term in this series is real for real $p$.

By~\eqref{cart}, the squared coordinates are proportional to the products $(z_1-e_j)(z_2-e_j)$. Each
product is in turn proportional to the square of a ratio of theta functions~\cite[p.~260,
formula~(2.12)]{fedorov1999}. The common denominator has characteristic $11\mid01$. To obtain the
characteristic of the numerator, we add the characteristic of the branch point $e_j$ to that of the
denominator modulo one. We find the characteristic of $e_j$ from~\eqref{sum} by taking $e_j$ as the
endpoint of one path and writing the resulting half-period as $\beta+\ii Y\alpha$. For $e_1,\ldots,e_4$
this gives $10\mid00$, $10\mid10$, $01\mid10$, and $01\mid11$, respectively. Passing to~\eqref{series}
adds $b$ to $\alpha$, interchanging $0$ and $1$ in both components of $2\alpha$. Let $\Theta_0$ denote the
theta function in the denominator, and let $\Theta_1,\Theta_2,\Theta_3$ denote the series for the branch
points $-D_1,-D_2,-D_3$, respectively. We also write $\Theta_4$ for the series associated with $-c$, which
we will need in Section~\ref{sec:inverse}. The table below lists the resulting characteristics.
\begin{center}
\begin{tabular}{@{}lccccc@{}}
\toprule
Family & $\Theta_0$ & $\Theta_1$ & $\Theta_2$ & $\Theta_3$ & $\Theta_4$\\
\midrule
$D_1<c<D_2$ & $00\mid01$ & $01\mid10$ & $10\mid11$ & $10\mid01$ & $01\mid11$\\
$D_2<c<D_3$ & $00\mid01$ & $01\mid10$ & $01\mid11$ & $10\mid01$ & $10\mid11$\\
\bottomrule
\end{tabular}
\end{center}

The Poisson summation formula gives an alternative representation of each series in~\eqref{series},
\begin{equation}\label{poisson}
 \Theta[\alpha,\beta](p)=\frac{1}{\sqrt{\det Y}}\sum_{n\in\ZZ^2}(-1)^{2\alpha\tp n}
 \exp\big\{-\pi(n-p-\beta)\tp Y^{-1}(n-p-\beta)\big\}.
\end{equation}
We call the series on the right the dual series and~\eqref{series} the original series. For $\Theta_0$,
$\alpha=0$, so every term in~\eqref{poisson} is positive. Hence $\Theta_0(p)>0$ for all real $p$.

To recover the Cartesian coordinates, it suffices to express the products $(z_1+D_i)(z_2+D_i)$ in terms of
theta functions. The representation of the coordinates as ratios of theta functions with a common
denominator goes back to K.~Weierstrass~\cite{wei}. A.~von Braunm\"uhl~\cite[\S\,2, p.~563,
formulas~(9)--(10)]{braun} gave these expressions in the course of his derivation without stating a
separate theorem. For $D_1<c<D_2$, his factors coincide with $|k_i|$ in our notation. See
also~\cite[pp.~141--142, Lemma~6.5 and Example~6.6]{knorrer1980} for a representation with a common
denominator. In our formulation, the initial data determine both the phase $p_0$ and the signs of the
factors $k_i$ for either family of regular geodesics.

\begin{theorem}\label{th:main}
Let the geodesic be regular. For any $\eta$, the Cartesian coordinates of the point on the geodesic are
given in terms of the phase~\eqref{phase} by
\begin{equation}\label{Q}
 X_i=k_i\frac{\Theta_i(p_0+U\eta)}
 {\Theta_0(p_0+U\eta)},\qquad i=1,2,3,
\end{equation}
where the constants $k_i$ satisfy
\begin{equation}\label{scale}
 |k_i|=\left(
 \frac{D_i^3|D_i-c|}
 {\prod_{j\ne i}|D_i-D_j|}
 \right)^{1/4},
 \qquad
 \begin{aligned}
 \sgn k_1&=\sgn x_1,\\
 \sgn k_2&=\sigma_1\sgn x_2,\\
 \sgn k_3&=\sigma_1\sigma_2\sgn x_3 .
 \end{aligned}
\end{equation}
If $x_i=0$, we take $\sgn x_i$ to be the sign of $X_i$ for small $s>0$.
\end{theorem}

\begin{proof}
By~\eqref{cart}, the square of $X_i$ is proportional to $(z_1+D_i)(z_2+D_i)$. For
$e\in\{e_1,\ldots,e_4\}$, consider $E(u)=(z_1-e)(z_2-e)$ as a function of the sum $u$ of the normalized
Abelian integrals. The dependence of $E$ on $u$ is implicit through $z_1$ and $z_2$.

When one point on the curve tends to infinity, $E$ has a double pole and only the integral to the other
point remains in the sum $u$. By the Riemann vanishing theorem, these are precisely the values of $u$ at
which the theta function with characteristic $\delta=11\mid01$ vanishes. This function gives the common
denominator for all three coordinates.

Replacing the point at infinity by $(e,0)$ gives a double zero of $E$ and shifts $u$ by the half-period
$h_e$. To shift the zeros of the theta function by the same half-period, we add its characteristic
$\eps_e$ to $\delta$. This gives the numerator. The squared ratio of the two theta functions has the same
zeros and poles as $E$, with the same multiplicities. Their quotient is therefore holomorphic on the
compact Jacobian and hence constant. We thus obtain the inversion formula~\cite[p.~260,
formula~(2.12)]{fedorov1999}
\[
 E(u)=C_e\left(
 \frac{\Theta[\delta+\eps_e](u)}
      {\Theta[\delta](u)}
 \right)^2.
\]

To find $|C_e|$, observe that a shift by $h_e$ interchanges the characteristics of the numerator and
denominator. The absolute value of the ratio is therefore replaced by its reciprocal. Hence
\[
 |C_e|^2=|E(u)E(u+h_e)|.
\]

To evaluate this product for $z_1,z_2\ne e$, choose a linear function $f$ such that $(z_j-e)f(z_j)=w_j$,
$j=1,2$. Three of the five zeros of $w-(z-e)f(z)$ on the curve are then $(z_1,w_1)$, $(z_2,w_2)$, and
$(e,0)$. By Abel's theorem, the sum of the integrals to the two remaining points $(z_j^*,w_j^*)$ is
$-u-h_e$ modulo periods. In the identity
\[
 P_5(z)-(z-e)^2f(z)^2=
 (z-e)(z-z_1)(z-z_2)(z-z_1^*)(z-z_2^*)
\]
we divide both sides by $z-e$ and set $z=e$. This gives
\[
 E(u)E(-u-h_e)=P'_5(e).
\]
Replacing each $w_j$ by $-w_j$ reverses the sign of $u$ but leaves the $z_j$ unchanged. Thus $E$ is even,
and
\[
 |C_e|=\sqrt{|P'_5(e)|}.
\]

On passing from $u=p+\ii Yb$ to the phase $p$, the common exponential factor cancels and the remaining
factor has unit modulus. Hence
\begin{equation}\label{thomae}
 \frac{\Theta_e(p)^2}{\Theta_0(p)^2}
 =\frac{|(z_1-e)(z_2-e)|}{\sqrt{|P'_5(e)|}},
\end{equation}
where $\Theta_e$ is the theta function associated with the branch point $e$. For $e=-D_i$, we have
$\Theta_e=\Theta_i$ and
\[
 |P'_5(-D_i)|=
 D_i|D_i-c|\prod_{j\ne i}|D_i-D_j|.
\]
Comparing~\eqref{thomae} with~\eqref{cart} gives the expression for $|k_i|$ in~\eqref{scale}. Since both
sides of~\eqref{Q} are analytic in $\eta$, it suffices to determine the sign of $k_i$ at the start of the
motion.

Fix $\sigma_1,\sigma_2$. By~\eqref{thomae}, each $\Theta_i(p_0)$ is nonzero and has constant sign
throughout the open rectangle $e_3<z_1(0)<e_4$, $e_1<z_2(0)<e_2$. For $i=1,2,3$, let $(\widetilde
J_3,\widetilde J_1)$ tend to $(0,0)$, $(J_3,0)$, and $(J_3,J_1)$, respectively. By~\eqref{phase},
$p_0+\beta$ tends to an integer vector in each case. In the corresponding limits, every cosine
in~\eqref{series} equals $1$ for $\Theta_1$, $\sigma_1$ for $\Theta_2$, and $\sigma_1\sigma_2$ for
$\Theta_3$. Since $\Theta_0(p_0)>0$, this gives the signs of the $k_i$ in~\eqref{scale}. For initial
points in a coordinate plane or at a turning point, we take the limit as $s\to0+$.
\end{proof}

One could also determine $k_i$ directly from the initial condition, $k_i=x_i\Theta_0(p_0)/\Theta_i(p_0)$.
Near the plane $X_i=0$, however, this requires dividing two small numbers, and the resulting error affects
the entire trajectory.

We encountered a similar normalization issue in the related Neumann problem of motion on the unit
sphere~\cite{knorrer}. In the formulas of B.\,A.~Dubrovin~\cite[p.~68, formulas following
(5.3.15)]{dubrovin1981}, the ratio of theta functions equals one at $t=0$ and its prefactor is $\alpha_i$,
where $\alpha_i^2=1/\prod_{j\ne i}(a_i-a_j)$ and the $a_i$ are distinct parameters of the potential. This
would give $\sum_i x_i^2(0)=\sum_i\alpha_i^2=0$, contradicting the equation of the sphere. With this
normalization, the prefactor must be the initial coordinate of the point.

\subsection{Coalescing branch points}\label{sec:close}
The smallest eigenvalue of $Y$ determines how many terms of~\eqref{series} we need for a given accuracy.
Let us see how this eigenvalue changes as two adjacent roots of $P_5$ approach each other. The roots
$e_1,e_2$ approach each other as $c\to D_3$ and, for $c<D_2$, also when $D_2$ and $D_3$ differ only
slightly, i.e., when the ellipsoid is nearly biaxial (close to an ellipsoid of revolution). Similarly,
$e_3$ and $e_4$ approach each other as $c\to D_1$ and, for $c>D_2$, also as $D_2\to D_1$. When $e_2$ and
$e_3$ approach each other, $c\to D_2$, i.e., the geodesic is close to one passing through the umbilics.
Finally, $e_4$ and $e_5$ approach each other as $D_1\to0$, when motion on the ellipsoid becomes billiard
motion.

It was proved in~\cite[Theorem~8, part~3, pp.~1436--1437]{dec} that, after Siegel reduction, the number of
terms needed to evaluate the oscillatory part of the theta function for fixed genus and accuracy is
bounded independently of the period matrix. For a single pair of coalescing adjacent roots, we will show
when the original series suffices and when to use the dual series. We will also estimate the truncation
error in each Cartesian coordinate uniformly in the phase.

\begin{prop}\label{pr:close}
Suppose that for some $j\in\{1,2,3,4\}$ the roots $e_j$ and $e_{j+1}$ tend to a common limit $e$, while
the other roots remain fixed, pairwise distinct, and different from $e$. Set $\Delta=e_{j+1}-e_j$. Then,
as $\Delta\to0$, the smallest eigenvalue of $Y$ for odd $j$ and of $Y^{-1}$ for even $j$ stays bounded
away from zero.

To compute the coordinates~\eqref{Q}, use the original series~\eqref{series} for odd $j$ and the dual
series~\eqref{poisson} for even $j$. For any $\varepsilon>0$, there exists an $N$ such that, for every
phase $p$ and all sufficiently small $\Delta>0$, retaining at most $N$ terms in each sum suffices to keep
the absolute truncation error in each coordinate at or below $\varepsilon$.
\end{prop}

\begin{proof}
We first examine the behavior of the integrals $J_k$. Write
\[
 P_5(z)=(z-e_j)(z-e_{j+1})Q(z),\qquad
 Q(z)=\prod_{k\ne j,j+1}(z-e_k),\qquad
 F(z)=\frac{1}{\sqrt{|Q(z)|}}\vt{1}{z}.
\]
Since $Q(e)\ne0$, the function $F$ is smooth in a neighborhood of $e$. On the shrinking interval, set
$z=e_j+\delta$. Then $F(z)=F(e_j)+\mathcal O(\Delta)$, whence
\[
 J_j=\int_0^\Delta
 \frac{F(e_j+\delta)\,\dd\delta}{\sqrt{\delta(\Delta-\delta)}}
 =\pi F(e_j)+\mathcal O(\Delta)
 \longrightarrow \pi F(e).
\]
Here we have used the identity $\int_0^\Delta\dd\delta/\sqrt{\delta(\Delta-\delta)}=\pi$.

We now turn to the neighboring intervals with $1\le j\pm1\le4$. Set $z=e_j-\delta$ on the left and
$z=e_{j+1}+\delta$ on the right. In both cases $\delta(\delta+\Delta)$ replaces $\delta(\Delta-\delta)$
under the square root. For small fixed $r>0$, the contribution from $\delta\ge r$ is bounded, while for
$0\le\delta\le r$ we have $F(z)=F(e_j)+\mathcal O(\delta+\Delta)$. After division by the square root, the
remainder is $\mathcal O(1+\sqrt{\Delta/\delta})$, so its integral is bounded. Consequently,
\[
 \begin{aligned}
 J_{j\pm1}
 &=F(e_j)\int_0^r
 \frac{\dd\delta}{\sqrt{\delta(\delta+\Delta)}}+\mathcal O(1)\\
 &=F(e_j)\ln\frac{(\sqrt r+\sqrt{r+\Delta})^2}{\Delta}
   +\mathcal O(1)
 =\ln(1/\Delta) F(e_j)+\mathcal O(1).
 \end{aligned}
\]
Comparing this with the expression for $J_j$ and noting that $\Delta\ln(1/\Delta)\to0$, we obtain
\[
 J_{j\pm1}=\frac{\ln(1/\Delta)}{\pi}J_j+\mathcal O(1).
\]

Thus the integral over the shrinking interval has a finite limit, while the integrals over the neighboring
intervals grow logarithmically.

\emph{Eigenvalue bound.}
Let $M$ denote $Y$ for odd $j$ and $Y^{-1}$ for even $j$. We seek a lower bound for $\det M$ and an upper
bound for $\lambda_{\max}(M)$. For $m<n$ we have
\[
 d_{mn}=\det(J_m,J_n)
 =\int_{e_m}^{e_{m+1}}\int_{e_n}^{e_{n+1}}
 \frac{y-x}{\sqrt{|P_5(x)P_5(y)|}}\,\dd y\,\dd x>0.
\]
From~\eqref{period} we have
\[
 Y=A^{-1}\widetilde A,\qquad
 A=2(J_1,-J_3),\qquad
 \widetilde A=2(J_2-J_4,-J_4).
\]
Since $\det A=-4d_{13}$ and $\det\widetilde A=-4d_{24}$, we obtain
\[
 \det M=
 \begin{cases}
 \det Y=d_{24}/d_{13}, & j\text{ odd},\\
 \det Y^{-1}=d_{13}/d_{24}, & j\text{ even}.
 \end{cases}
\]
In either case, consider the two intervals defining the determinant in the denominator. One shrinks to
$e$, while the other stays a positive distance from $e$. The denominator therefore has a finite positive
limit.

In the numerator, at least one of the intervals is adjacent to the shrinking interval $[e_j,e_{j+1}]$. On
the other interval, we restrict the integration to a fixed subinterval in its interior, away from $e$.
Then $y-x$ is bounded away from zero, and the integral over the adjacent interval grows as
$\ln(1/\Delta)$. Hence $\det M\ge c_1\ln(1/\Delta)$.

To compute $M$, we invert a matrix with a nonsingular limit. The entries of the other matrix grow at most
as $\ln(1/\Delta)$. Consequently, $\lambda_{\max}(M)\le c_2\ln(1/\Delta)$. Since $M$ is a positive
definite matrix of order two, its determinant is the product of its smallest and largest eigenvalues. Thus
the rate of decay of the terms of the series is uniformly bounded below even as the roots coalesce, since
\[
 \lambda_{\min}(M)
 =\frac{\det M}{\lambda_{\max}(M)}
 \ge\frac{c_1}{c_2}>0.
\]

\emph{Truncation error.}
By the Poisson summation formula, the original series~\eqref{series} and the dual series~\eqref{poisson}
represent the same theta function $\Theta_i(p)$, although they may converge at different rates. The decay
of the terms is governed by $Y$ in the first series and by $Y^{-1}$ in the second. To use the bound for
$\lambda_{\min}(M)$ just obtained, we choose the original series for odd $j$ and the dual series for even
$j$.

The common factor $1/\sqrt{\det Y}$ in~\eqref{poisson} cancels in~\eqref{Q}. We therefore estimate the
series for $\Theta_i(p)$ when $j$ is odd and for $\sqrt{\det Y}\,\Theta_i(p)$ when $j$ is even. In either
case, the absolute value of each term is at most $e^{-\pi q\tp Mq}$, where $q=n$ in~\eqref{series} and
$q=n-p-\beta$ in~\eqref{poisson}.

A small denominator or a large $|k_i|$ may amplify the truncation error. Let us therefore see how the
terms themselves depend on $\Delta$.

We substitute the asymptotic expressions for $J_{j\pm1}$ into $M=A^{-1}\widetilde A$ for odd $j$ and into
$M=\widetilde A^{-1}A$ for even $j$. Since the inverse matrices are bounded, we obtain
\[
 M=\frac{\ln(1/\Delta)}{\pi}aa\tp+\mathcal O(1),\qquad
 a=\begin{cases}
 (1,0)\tp,&j=1,\\
 (1,-1)\tp,&j=2,\\
 (0,1)\tp,&j=3,4.
 \end{cases}
\]
For example, when $j=2$, both $J_1$ and $J_3$ have leading term $(\ln(1/\Delta)/\pi)J_2$. Since
$2\widetilde A^{-1}J_2=(1,-1)\tp$, we obtain $a=(1,-1)\tp$. When $j=3$, the terms $(\ln(1/\Delta)/\pi)J_3$
cancel in the difference $J_2-J_4$, and the second column of $Y$ is
$-2A^{-1}J_4=(\ln(1/\Delta)/\pi)(0,1)\tp+\mathcal O(1)$.

To retain Gaussian decay in all directions in our estimate of the terms, we separate out $\mu\|q\|^2$ from
the quadratic form $q\tp Mq$, where $\mu=c_1/(2c_2)$. Since $\lambda_{\min}(M)\ge2\mu$, the smallest
eigenvalue of the remaining matrix $M-\mu I$ is at least $\mu$.

In an orthonormal basis with the first axis along $a$, the first diagonal entry of $M-\mu I$ is
$(\ln(1/\Delta)/\pi)\|a\|^2+\mathcal O(1)$, the second is $d\ge\mu$, and the off-diagonal entry is
$\gamma=\mathcal O(1)$. Completing the square in the second coordinate reduces the coefficient of the
square of the first by $\gamma^2/d=\mathcal O(1)$. Since the first coordinate of $q$ is $a\tp q/\|a\|$, we
obtain, for some $C>0$ independent of $\Delta$,

\[
 q\tp Mq\ge(\ln(1/\Delta)/\pi-C)(a\tp q)^2+\mu\|q\|^2.
\]

To obtain a common bound for all terms of the chosen series, set $h_i=\min_n|a\tp q|$, where the minimum
is taken over the indices of this series. Since $a\tp q$ ranges over all integers shifted by a constant,
$0\le h_i\le1/2$. Using $e^{-\ln(1/\Delta)}=\Delta$, we obtain for $\ln(1/\Delta)>\pi C$
\[
 e^{-\pi q\tp Mq}
 \le e^{-(\ln(1/\Delta)-\pi C)h_i^2}e^{-\pi\mu\|q\|^2}
 \le e^{\pi C/4}\Delta^{h_i^2}e^{-\pi\mu\|q\|^2}.
\]
For example, when $j=3$, we have $a\tp q=n_2$. If $n_2\in\ZZ+1/2$, then $h_i=1/2$ and the factor
$\Delta^{h_i^2}=\Delta^{1/4}$ offsets the possible growth of $|k_i|$ of order $\Delta^{-1/4}$.

\emph{Bound for the denominator.}
For even $j$, all terms of the series for $\sqrt{\det Y}\,\Theta_0(p)$ are positive. Choose one with
$|a\tp q|=h_0$ and $q$ of bounded norm. To do so, it suffices to round the components of $p+\beta$ to the
nearest integers and, if necessary, adjust one of them by one. Then $q\tp
Mq=(\ln(1/\Delta)/\pi)h_0^2+\mathcal O(1)$, so for some $c_3>0$ we obtain
\[
 \sqrt{\det Y}\,\Theta_0(p)\ge c_3\Delta^{h_0^2}.
\]

For odd $j$, we have $h_0=0$. Since $a\tp n$ is an integer, $|a\tp n|\ge1$ whenever $a\tp n\ne0$. By our
bound on the quadratic form, the sum of the corresponding terms is therefore $\mathcal O(\Delta)$. On the
line $a\tp n=0$ we are left with a one-dimensional theta series whose parameter is bounded above and
bounded away from zero. By the Poisson summation formula, its sum is uniformly bounded away from zero.
Hence for sufficiently small $\Delta$, $\Theta_0(p)$ is also bounded away from zero, which allows us to
control the amplification of the error in division.

\emph{Bounds for the numerators.}
Let us verify that
\[
 |k_i|\Delta^{h_i^2-h_0^2}=\mathcal O(1),\qquad i=1,2,3.
\]
For odd $j$, $|k_i|$ can grow only when two of the numbers $D_1,D_2,D_3$ approach each other. For both
corresponding coordinates, we have $|k_i|=\mathcal O(\Delta^{-1/4})$ and $h_i=1/2$ by~\eqref{scale} and
the table of characteristics. For even $j$ and fixed $p$, the value of $h_i$ is determined by the shift
$a\tp\beta$ modulo one. This shift is $\beta_1-\beta_2$ for $j=2$ and $\beta_2$ for $j=4$. The table shows
that only $h_2$ can differ from $h_0$ in the first case, and only $h_1$ in the second. But these are
precisely the cases in which $|k_2|=\mathcal O(\Delta^{1/4})$ and $|k_1|=\mathcal O(\Delta^{3/4})$,
respectively. For the other coordinates, $h_i=h_0$ and the factors $k_i$ remain bounded. This suffices
since $h_0^2\le1/4$.

We now divide the numerator and denominator in~\eqref{Q} by $\Delta^{h_0^2}$, first canceling the common
factor $1/\sqrt{\det Y}$ for even $j$. The resulting denominator is bounded away from zero, and each term
in either sum is bounded in absolute value by $C_1e^{-\pi\mu\|q\|^2}$. For any shift of the lattice, the
annulus $m\le\|q\|<m+1$ contains $\mathcal O(m+1)$ lattice points. The tails of both sums outside the disk
$\|q\|\le R$ therefore tend uniformly to zero as $R\to\infty$. For sufficiently large $R$, the truncated
denominator is also bounded away from zero. Since the coordinates themselves are bounded, the error in the
ratio tends uniformly to zero. It remains to note that the number of points in a disk of fixed radius is
bounded independently of the shift of the lattice.

Thus we have proved that as two roots of $P_5(z)$ approach each other, a fixed finite number of terms
suffices to maintain the prescribed accuracy in computing the Cartesian coordinates from~\eqref{Q}.
\end{proof}

Let us now see what happens when two semiaxes of the ellipsoid become equal. Suppose, for example, that
$c<D_2$ and $D_3\to D_2$. In the limit we obtain an ellipsoid of revolution about the $X_1$-axis.

As we have seen, when these roots approach each other, each term of the theta series contains a factor
$(D_3-D_2)^{n_1^2}$. The larger $|n_1|$, the faster the term decays. In the limit, only the terms with
$n_1=0$ remain in $\Theta_0$ and $\Theta_1$. Thus each of these series, and hence the coordinate $X_1$
(which specifies a parallel), depends only on $p_2$.

It remains to determine where on this parallel the point lies. In $\Theta_2$ and $\Theta_3$, it suffices
to retain the terms with $n_1=\pm1/2$, whose decay is exactly offset by the growth of the factors
$k_2,k_3$. The phase component $p_1$ then enters the expressions for the coordinates only through the sine
and cosine of $\pi p_1$. Thus, with a suitable choice of the positive direction, the angle of rotation of
the point about the axis of revolution is the sum of $\pi p_1$ and a function of $p_2$.

For $c>D_2$ and $D_1\to D_2$, the phase components exchange roles. Thus our formulas remain applicable as
two roots of $P_5(z)$ approach each other.

In our computations, when the difference between the squares of the semiaxes was zero, we replaced it by a
number of order $10^{-40}$. We did the same for $c=D_1$ and $c=D_3$, when the geodesic lies in a
coordinate plane, but took the distance between the roots to be of order $10^{-70}$ so that it would
remain much smaller than the difference between the squares of the semiaxes.

If, however, $c$ lies between the squares of two nearly equal semiaxes, three roots approach each other at
once. Proposition~\ref{pr:close} does not cover this case, which we tested only numerically
(Section~\ref{sec:direct}).
General algorithms for computing Riemann theta functions are described in~\cite{dec}. Numerical methods
for hyperelliptic curves, including the case of coalescing branch points, are discussed in~\cite{fk}.

\subsection{Position of a point at a given distance}\label{sec:length}
Theorem~\ref{th:main} allows us to find the position of a point once we know the phase $p=p_0+U\eta$. In
general, however, equal increments of $\eta$ correspond to arcs of different lengths. To describe motion
at constant speed, we must determine which phase $p$ corresponds to a given arc length $s$. To do so, let
us see how $s$ is related to the parameter $\eta$ that governs the change in phase.

Let $\ell(\eta)$ denote the arc length measured from the initial point, and let $\partial_U$ and
$\partial_V$ denote the directional derivatives along the vectors $U$ and $V$ in~\eqref{period}. Set
$\Psi(p)=\partial_V\ln \Theta_0(p)$.
Weierstrass~\cite[p.~265]{wei} expressed the arc length in terms of the logarithmic derivative of a theta
function. A similar relation between parameters occurs in the description of wave solutions by
M.\,S.~Alber and Yu.\,N.~Fedorov~\cite{alber}. With our normalization, the arc length formula takes the
form
\begin{equation}\label{arc}
 \ell(\eta)=a\eta+\Psi(p_0+U\eta)-\Psi(p_0),\qquad
 a=P(0)-\partial_U \Psi(p_0).
\end{equation}
Let us derive this identity. By~\eqref{ds},
\[
 \frac{\dd\ell}{\dd\eta}=\lambda_1\lambda_2=z_1z_2.
\]
To express this product in terms of theta functions, we use the classical Jacobi inversion formulas.

Let $\xi_1,\xi_2$ denote the sums of the integrals of $\dd z/(2w)$ and $z\dd z/(2w)$, respectively, taken
from the point at infinity to the points $(z_1,w_1)$ and $(z_2,w_2)$ of the curve~\eqref{abel}. By the
definition of $u$ and~\eqref{period}, we have
\[
 u=2A^{-1}\xi=U\xi_1+V\xi_2,\qquad
 \xi=(\xi_1,\xi_2)\tp.
\]

Let $\sigma$ be the Kleinian sigma function of this curve. In our notation,
\[
 \sigma(\xi)=C e^{Q(\xi)}
 \Theta[11\mid01](2A^{-1}\xi),
\]
where $C$ is a nonzero constant and $Q$ is a quadratic form. By the classical Jacobi inversion formulas
for curves of genus two~\cite{baker,klein},
\[
 z_1z_2=\frac{\partial^2\ln\sigma(\xi_1,\xi_2)}
                 {\partial\xi_1\partial\xi_2}.
\]

The quadratic form $Q$ contributes a constant term to the mixed derivative of the logarithm. We denote
this term by $a$. On passing from $u=p+\ii Yb$ to $p$, the theta function with characteristic $11\mid01$
becomes $\Theta_0(p)$ apart from a factor whose logarithm is a linear function of $p$ plus a constant.
This factor therefore has no effect on the mixed derivative.

Since differentiation with respect to $\xi_1$ and $\xi_2$ corresponds to differentiation in the directions
$U$ and $V$, we obtain
\[
 \frac{\dd\ell}{\dd\eta}
 =a+\partial_U\partial_V\ln\Theta_0(p)
 =a+\partial_U\Psi(p_0+U\eta).
\]
At $\eta=0$ the left-hand side is $P(0)$, which determines $a$. Integrating the last identity and using
$\ell(0)=0$, we arrive at~\eqref{arc}.

Since the summation indices in~\eqref{series} are integers for $\Theta_0$, this function has period one in
each argument. As $\Theta_0(p)>0$, the function $\Psi$ is continuous and has the same periodicity, so it
is bounded. From~\eqref{arc} and $p=p_0+U\eta$ we obtain
\[
 \lim_{\eta\to\infty}\frac{\ell(\eta)}{\eta}=a,
 \qquad
 \lim_{\eta\to\infty}\frac{p-p_0}{\ell(\eta)}
 =\frac{U}{a}.
\]
Thus $a$ is the mean rate of change of arc length with respect to $\eta$, and the vector $\omega=U/a$
gives the mean change in phase per unit of arc length. We call its components the frequencies. When we
compute the phase on long arcs, the error in the frequencies is multiplied by the distance traveled. It is
therefore particularly important to determine the frequencies accurately.

Let us see how to compute $a$ and $\omega$ in terms of the complete integrals over the intervals in which
the elliptic coordinates vary,
\[
 I_{jk}=\int_{B_j}\frac{\lambda^k\dd\lambda}
 {\sqrt{R(\lambda)}},
 \qquad j=1,2,\quad k=0,1,2.
\]
Here $R(\lambda)=-\lambda(\lambda-c)\prod_{i=1}^3(\lambda-D_i)$ is the polynomial introduced in Jacobi's
equations. We already know four of the six integrals, since $J_1=(I_{20},-I_{21})\tp$ and
$J_3=(I_{10},-I_{11})\tp$.

Suppose that as the point travels along an arc of length $s$, the coordinates $\lambda_1$ and $\lambda_2$
complete $N_1$ and $N_2$ oscillations, respectively. In one oscillation, each coordinate traverses its
interval $B_j$ twice. As the direction of motion reverses, $\dd\lambda_j$ and $w_j$ change sign
simultaneously. The contributions from the two traversals therefore add. By the definition of $w_j$,
\[
 \frac{\dd\lambda_j}{w_j}
 =\frac{2\dd s}{\lambda_j(\lambda_j-\lambda_k)},
 \qquad \{j,k\}=\{1,2\}.
\]
Since $0<\lambda_1<\lambda_2$, the first ratio is negative and the second positive as $s$ increases.

Integrating~\eqref{jacobi} and noting that incomplete oscillations make a bounded contribution, we obtain
\[
 \begin{aligned}
  0&=N_2I_{21}-N_1I_{11}+\mathcal O(1),\\
  s&=N_2I_{22}-N_1I_{12}+\mathcal O(1).
 \end{aligned}
\]
Similarly, the first equation in~\eqref{abel} and the relation $z_j=-\lambda_j$ give
\[
 \eta=N_1I_{10}-N_2I_{20}+\mathcal O(1).
\]
Thus, as $s\to\infty$, the ratio of the number of oscillations of the first coordinate to that of the
second tends to
\[
 r=\frac{I_{21}}{I_{11}}.
\]
We find $a$ by dividing the expressions for $s$ and $\eta$ by $N_2$ and taking the limit of their ratio.

To compute the frequencies, we use $A=(2J_1,-2J_3)$. Since $I_{21}=rI_{11}$, we have
\[
 A\vt{1}{r}=2(J_1-rJ_3)
 =2(I_{20}-rI_{10})\vt{1}{0}.
\]
Recalling that $U$ is the first column of $2A^{-1}$ and that $\omega=U/a$, we finally obtain
\begin{equation}\label{freq}
 a=\frac{I_{22}-rI_{12}}{rI_{10}-I_{20}},\qquad
 \omega=-\frac{1}{I_{22}-rI_{12}}\vt{1}{r}.
\end{equation}

An expression for the rotation function in Jacobi's problem in terms of complete integrals was also
obtained in~\cite[Section~2.2, Theorem~2.1]{bf1995}. The relation between the frequencies and the action
variables is discussed in~\cite[\S\,6, formula~(6.15)]{zaslavsky1988}. For the related Neumann problem,
the action variables were computed in~\cite{dullin}.

When the semiaxes of the ellipsoid differ only slightly, subtracting nearly equal numbers in~\eqref{freq}
leads to a loss of accuracy. We use the following trick. We subtract $D_2(I_{21}-rI_{11})$ from the
difference $I_{22}-rI_{12}$ and add $(I_{21}-rI_{11})/D_2$ to the difference $rI_{10}-I_{20}$. Both extra
terms are zero by definition. This amounts to replacing $\lambda^2$ by $\lambda(\lambda-D_2)$ in the first
pair of integrals and $1$ by $1-\lambda/D_2$ in the second. Since $\lambda\le D_2$ on $B_1$ and
$\lambda\ge D_2$ on $B_2$, we now add quantities of the same sign in both cases.

Now suppose the length $s$ is given. If the distance traveled is large, solving $\ell(\eta)=s$ requires us
to subtract $s$ from a nearly equal number $a\eta$. We already know, however, that this difference is
bounded. It therefore makes sense to take the difference itself as the unknown. Denote this correction by
$\gamma=a\eta-s$. We first compute the phase $p_s=p_0+\omega s$. It suffices to know it modulo two, since
the series $\Theta_i$ have period two in each argument. Substituting $\eta=(s+\gamma)/a$ into~\eqref{arc},
we obtain a single equation
\begin{equation}\label{root}
 G_s(\gamma)=\ell(\eta)-s=\gamma+\Psi(p_s+\omega \gamma)-\Psi(p_0)=0.
\end{equation}

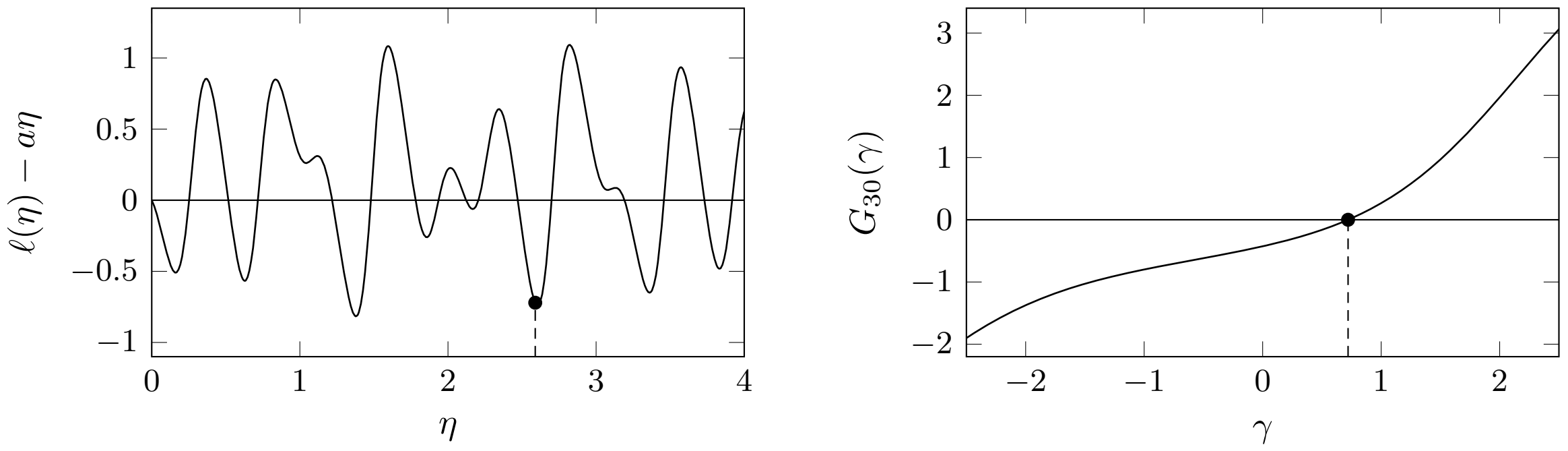
\begin{figure}[htbp]
\centering
\begin{tikzpicture}
\begin{axis}[height=50mm,xmin=0,xmax=4,ymin=-1.1,ymax=1.35,ytick={-1,-.5,0,.5,1},
  xlabel={$\eta$},ylabel={$\ell(\eta)-a\eta$}]
\draw (axis cs:0,0)--(axis cs:4,0);
\addplot[no marks] coordinates {
(0.000,0.000)(0.017,-0.042)(0.035,-0.101)(0.101,-0.369)(0.128,-0.460)(0.143,-0.493)(0.156,-0.508)(0.163,-0.509)(0.169,-0.506)
(0.181,-0.487)(0.193,-0.452)(0.205,-0.397)(0.228,-0.235)(0.249,-0.034)(0.297,0.485)(0.322,0.697)(0.335,0.775)(0.348,0.826)
(0.361,0.851)(0.368,0.854)(0.375,0.851)(0.388,0.828)(0.402,0.781)(0.418,0.710)(0.434,0.615)(0.466,0.395)(0.540,-0.176)
(0.576,-0.408)(0.592,-0.487)(0.608,-0.539)(0.615,-0.555)(0.622,-0.564)(0.629,-0.567)(0.635,-0.564)(0.647,-0.541)(0.659,-0.495)
(0.671,-0.427)(0.684,-0.336)(0.705,-0.127)(0.756,0.442)(0.783,0.677)(0.798,0.761)(0.812,0.816)(0.819,0.833)(0.827,0.845)
(0.834,0.849)(0.842,0.847)(0.851,0.839)(0.860,0.822)(0.881,0.765)(0.902,0.685)(0.967,0.410)(0.988,0.339)(1.007,0.293)
(1.026,0.268)(1.036,0.262)(1.045,0.261)(1.063,0.270)(1.104,0.306)(1.115,0.311)(1.124,0.310)(1.135,0.304)(1.145,0.290)
(1.166,0.240)(1.189,0.153)(1.214,0.025)(1.298,-0.509)(1.329,-0.679)(1.344,-0.745)(1.358,-0.790)(1.371,-0.812)(1.377,-0.816)
(1.383,-0.814)(1.391,-0.806)(1.398,-0.788)(1.412,-0.729)(1.426,-0.635)(1.440,-0.507)(1.465,-0.210)(1.518,0.570)(1.545,0.867)
(1.558,0.966)(1.571,1.033)(1.584,1.073)(1.591,1.082)(1.598,1.083)(1.604,1.079)(1.611,1.068)(1.624,1.031)(1.639,0.968)
(1.656,0.881)(1.687,0.675)(1.761,0.127)(1.796,-0.085)(1.810,-0.157)(1.824,-0.208)(1.837,-0.242)(1.851,-0.259)(1.860,-0.260)
(1.869,-0.253)(1.879,-0.236)(1.888,-0.210)(1.908,-0.135)(1.949,0.061)(1.967,0.137)(1.988,0.197)(1.997,0.214)(2.008,0.225)
(2.017,0.227)(2.028,0.223)(2.039,0.211)(2.050,0.191)(2.071,0.142)(2.120,0.005)(2.144,-0.044)(2.156,-0.058)(2.167,-0.062)
(2.177,-0.058)(2.188,-0.045)(2.207,0.005)(2.226,0.087)(2.287,0.458)(2.310,0.573)(2.323,0.614)(2.335,0.636)(2.342,0.640)
(2.348,0.640)(2.361,0.625)(2.374,0.592)(2.387,0.542)(2.418,0.376)(2.448,0.171)(2.519,-0.358)(2.552,-0.571)(2.567,-0.647)
(2.582,-0.702)(2.595,-0.731)(2.601,-0.737)(2.607,-0.737)(2.614,-0.731)(2.622,-0.716)(2.636,-0.662)(2.649,-0.575)(2.663,-0.453)
(2.687,-0.169)(2.741,0.585)(2.768,0.879)(2.781,0.976)(2.795,1.043)(2.808,1.081)(2.815,1.090)(2.823,1.092)(2.834,1.081)
(2.846,1.055)(2.859,1.013)(2.873,0.953)(2.900,0.807)(2.976,0.355)(2.999,0.241)(3.020,0.160)(3.041,0.106)(3.051,0.089)
(3.061,0.078)(3.071,0.073)(3.082,0.072)(3.122,0.086)(3.140,0.086)(3.150,0.080)(3.160,0.070)(3.179,0.035)(3.199,-0.023)
(3.220,-0.107)(3.291,-0.450)(3.316,-0.557)(3.329,-0.600)(3.341,-0.629)(3.352,-0.646)(3.362,-0.650)(3.369,-0.646)(3.377,-0.635)
(3.390,-0.595)(3.404,-0.529)(3.417,-0.436)(3.443,-0.181)(3.492,0.425)(3.513,0.652)(3.536,0.831)(3.548,0.888)(3.559,0.922)
(3.566,0.932)(3.573,0.935)(3.581,0.930)(3.588,0.918)(3.604,0.872)(3.621,0.795)(3.658,0.563)(3.735,-0.028)(3.767,-0.249)
(3.784,-0.345)(3.800,-0.414)(3.814,-0.459)(3.821,-0.473)(3.828,-0.480)(3.835,-0.481)(3.841,-0.478)(3.853,-0.454)(3.865,-0.409)
(3.878,-0.342)(3.901,-0.164)(3.946,0.265)(3.966,0.433)(3.988,0.572)(3.999,0.619)(4.010,0.652)};
\draw[densely dashed] (axis cs:2.58907,-1.1)--(axis cs:2.58907,-0.72073);
\addplot[only marks,mark=*] coordinates {(2.58907,-0.72073)};
\end{axis}
\begin{axis}[at={(80mm,0)},height=50mm,xmin=-2.5,xmax=2.5,ymin=-2.2,ymax=3.4,xtick={-2,...,2},ytick={-2,...,3},
  xlabel={$\gamma$},ylabel={$G_{30}(\gamma)$}]
\draw (axis cs:-2.5,0)--(axis cs:2.5,0);
\addplot[no marks] coordinates {
(-2.547,-1.960)(-2.435,-1.820)(-2.323,-1.690)(-2.215,-1.575)(-2.103,-1.465)(-1.990,-1.365)(-1.872,-1.270)(-1.755,-1.185)(-1.632,-1.105)
(-1.521,-1.040)(-1.399,-0.975)(-1.274,-0.915)(-1.138,-0.855)(-1.015,-0.805)(-0.871,-0.750)(-0.367,-0.570)(-0.167,-0.495)(0.027,-0.415)
(0.208,-0.330)(0.313,-0.275)(0.408,-0.220)(0.496,-0.165)(0.584,-0.105)(0.671,-0.040)(0.751,0.025)(0.835,0.100)(0.913,0.175)
(0.998,0.265)(1.086,0.365)(1.170,0.470)(1.251,0.580)(1.334,0.700)(1.417,0.830)(1.498,0.965)(1.582,1.115)(1.724,1.385)
(1.874,1.695)(2.015,2.000)(2.362,2.770)(2.549,3.165)};
\draw[densely dashed] (axis cs:0.72073,-2.2)--(axis cs:0.72073,0);
\addplot[only marks,mark=*] coordinates {(0.72073,0)};
\end{axis}
\end{tikzpicture}
\caption{Determining the parameter $\eta$ for a given arc length $s=30$ on the ellipsoid with semiaxes $1,2,3$.
The initial point of the geodesic is $(1,4,6)/3$ and the initial velocity is $(-2,4,-3)/\sqrt{29}$.
The plot on the left shows how much the arc length $\ell(\eta)$ differs from its linear approximation $a\eta$, where $a\approx11.86553$.
To find the correction $\gamma$, we solve equation~\eqref{root}, whose left-hand side is plotted on the right.
Having found its root $\gamma\approx0.72073$, we obtain $\eta=(s+\gamma)/a\approx2.58907$.
This value of $\eta$ corresponds to the marked point on the left, where $\ell(\eta)-a\eta=-\gamma\approx-0.72073$.}
\label{fig:shift}
\end{figure}

From the single quantity $\gamma$ we find both components of the phase $p=p_s+\omega \gamma$ and, in turn,
the point~\eqref{Q} and its velocity
\[
 X'_i=\frac{k_i}{P}\,\partial_U\frac{\Theta_i(p)}{\Theta_0(p)},\qquad P=a+\partial_U\Psi(p).
\]
Figure~\ref{fig:shift} illustrates the computation of the correction. In Karney's
method~\cite[Section~9]{karney2026}, the point at a given distance is found by solving a system of two
equations.

Two consequences of the arc length formula~\eqref{arc} are important for computation. The exact correction
$\gamma$ is bounded independently of $s$, and for an approximate value of $\gamma$, the residual
$G_s(\gamma)$ equals the signed error in arc length.

\begin{lemma}\label{pr:root}
Set $M=\max_{p\in[0,1]^2}|\Psi(p)-\Psi(p_0)|$. For every $s\in\RR$, equation~\eqref{root} has a unique
real solution, and this solution lies in $[-M,M]$.

For any $\gamma$, formulas~\eqref{Q} with phase $p_s+\omega\gamma$ give the point
$X\big(s+G_s(\gamma)\big)$ on the same geodesic.
\end{lemma}
\begin{proof}
Setting $\eta=(s+\gamma)/a$ and using $\omega=U/a$, we obtain from~\eqref{arc}
\[
 \ell(\eta)=s+\gamma+\Psi(p_s+\omega\gamma)-\Psi(p_0)
 =s+G_s(\gamma),
\]
and by~\eqref{ds},
\[
 G'_s(\gamma)=\frac{1}{a}\frac{\dd\ell}{\dd\eta}
 =\frac{\lambda_1\lambda_2}{a}>0.
\]
Thus $G_s$ is strictly increasing. The definition of $M$ and the periodicity of $\Psi$ imply that
$G_s(-M)\le0\le G_s(M)$, which proves existence and uniqueness of the root.
\end{proof}

Lemma~\ref{pr:root} suggests a simple way to refine the computed position. Suppose that we have
solved~\eqref{root} approximately, with residual $\rho=G_s(\gamma)$. Then, in place of the desired point
$X(s)$, we have obtained the point $x_\rho=X(s+\rho)$ and the velocity vector $v_\rho=X'(s+\rho)$.

We thus know how far and in which direction to move along the geodesic to reach the desired point. We use
the fact that over short distances the geodesic differs little from its tangent. We first move a signed
distance $-\rho$ along the tangent. The resulting point $\widetilde X$ lies outside the ellipsoid. To
bring it closer to the surface, we take one Newton step for the equation $X\tp D^{-1}X=1$ in the direction
of its gradient $2D^{-1}X$. This gives
\begin{equation}\label{shift}
 \widetilde X=x_\rho-\rho v_\rho,\qquad
 \widehat X=\widetilde X-
 \frac{\widetilde X\tp D^{-1}\widetilde X-1}
 {2\Norm{D^{-1}\widetilde X}^2}\,D^{-1}\widetilde X .
\end{equation}

Madan and Levin~\cite[Sections~3 and 3.1, formula~(1)]{madanlevin} use a step along the tangent followed
by projection onto an implicitly defined surface. For $f(y)=y\tp D^{-1}y-1$, the first projection step
coincides with the correction in~\eqref{shift}. By restricting ourselves to one step, we obtain a cubic
error bound with an explicit constant, valid for any $\rho$.

\begin{theorem}\label{th:accuracy}
Let $X(s)$ be a geodesic of the ellipsoid, as in~\eqref{ode}, with $\Norm{X'}=1$. Set $K=\sqrt{D_3}/D_1$.
Then for all $s,\rho\in\RR$ the point $\widehat X$ given by~\eqref{shift} satisfies
\begin{equation}\label{cubic}
 \Norm{\widehat X-X(s)}\le K^2|\rho|^3.
\end{equation}
\end{theorem}

\begin{proof}
We compare the expression for $\widehat X$ with the Taylor expansion of $X(s)$ about $s+\rho$. To estimate
the remainder, we first bound the third derivative of $X$.

Set
\[
 N(y)=\frac{D^{-1}y}{\Norm{D^{-1}y}^2},
 \qquad h=(X')\tp D^{-1}X'.
\]
Then by~\eqref{ode} we have $X''=-hN(X)$. For any point $y$ on or outside the ellipsoid,
$\Norm{D^{-1}y}^2\ge y\tp D^{-1}y/D_3\ge1/D_3$. Thus for any two such points,
\[
 \Norm{N(y_1)-N(y_2)}
 =\frac{\Norm{D^{-1}(y_1-y_2)}}
 {\Norm{D^{-1}y_1}\,\Norm{D^{-1}y_2}}
 \le\frac{D_3}{D_1}\Norm{y_1-y_2},
\]
where the equality is easily verified by squaring both sides.

Since $\Norm{X'}=1$, we have $h\le1/D_1$ and $\Norm{X''}\le\sqrt{D_3}/D_1=K$. Consequently,
$|h'|\le2K/D_1$, and the preceding estimate gives $\Norm{\dif N(X)/\dif s}\le D_3/D_1$. Differentiating
$X''=-hN(X)$, we obtain
\[
 \Norm{X'''}\le
 \frac{2K\sqrt{D_3}}{D_1}+\frac{D_3}{D_1^2}=3K^2.
\]

Thus, by Taylor's formula,
\[
 X(s)=\widetilde X+\tfrac12\rho^2X''(s+\rho)+R,
 \qquad \Norm{R}\le\tfrac12K^2|\rho|^3.
\]
We will show that the normal correction in~\eqref{shift} reproduces the second-derivative term with an
error of the same order.

Indeed, since $x_\rho\tp D^{-1}v_\rho=0$, we have
\[
 \widetilde X\tp D^{-1}\widetilde X-1
 =\rho^2v_\rho\tp D^{-1}v_\rho.
\]
Substituting this identity into~\eqref{shift} and using~\eqref{ode}, we obtain
\[
 \widehat X-X(s)=
 \tfrac12\rho^2(v_\rho\tp D^{-1}v_\rho)
 \big(N(x_\rho)-N(\widetilde X)\big)-R.
\]
Since $\Norm{\widetilde X-x_\rho}=|\rho|$, the bounds above give
\[
 \Norm{\widehat X-X(s)}
 \le\frac{\rho^2}{2D_1}\frac{D_3}{D_1}|\rho|
 +\tfrac12K^2|\rho|^3
 =K^2|\rho|^3.
\]
\end{proof}

Let us now also account for the errors in computing the phase, the coordinates of the point, its velocity,
and the residual.

\begin{corollary}\label{cor:accuracy}
Let $X(s)$ be a regular geodesic on the ellipsoid and $\gamma$ an approximate solution of~\eqref{root}
with residual $\rho=G_s(\gamma)$, where $|\rho|\le1/K$ and $K=\sqrt{D_3}/D_1$.

Suppose that the error in determining the phase $p=p_s+\omega\gamma$ modulo $2\ZZ^2$ has norm at most
$\delta$, and that the relative error in computing the vector $(x_\rho,v_\rho,\rho)$ at the computed phase
is at most $\eps$ in norm.

Then, for sufficiently small $\delta$ and $\eps$, the point $\widehat X$ obtained from~\eqref{shift} using
these approximate data satisfies
\[
 \Norm{\widehat X-X(s)}
 \le K^2|\rho|^3+C(\delta+\eps),
\]
where the constant $C$ depends on the geodesic but is independent of the arc length $s$.
\end{corollary}

\begin{proof}
Since the functions $\Psi$ and $\Theta_i/\Theta_0$ and their derivatives are continuous and periodic,
their derivatives are bounded. Moreover, by~\eqref{first}, $P=D_1D_2D_3\Norm{D^{-1}X}^2\ge D_1D_2$, so the
denominator in the expression for the velocity is bounded away from zero.

By the mean value theorem, a change in phase of at most $\delta$ therefore changes the coordinates,
velocity, and residual by at most $C_1\delta$. Since $\Norm{x_\rho}\le\sqrt{D_3}$, $\Norm{v_\rho}=1$, and
$|\rho|\le1/K$, the total error in these quantities, including the relative computational error, is at
most $C_2(\delta+\eps)$.

Let $\widehat X_*$ denote the point obtained from~\eqref{shift} for the same $s$ and $\gamma$ in exact
arithmetic. Since the inputs to~\eqref{shift} are bounded and $\Norm{D^{-1}\widetilde X}\ge1/\sqrt{D_3}$,
the derivatives of this map are bounded in some neighborhood of the exact data. Consequently,
\[
 \Norm{\widehat X-\widehat X_*}\le C(\delta+\eps).
\]
Applying~\eqref{cubic} to $\widehat X_*$, we obtain
\[
 \Norm{\widehat X-X(s)}
 \le\Norm{\widehat X-\widehat X_*}
 +\Norm{\widehat X_*-X(s)}
 \le C(\delta+\eps)+K^2|\rho|^3.
\]
All the bounds used here are uniform in $s$.
\end{proof}

Although the constant $C$ in this bound is independent of the arc length, the error in determining the
phase itself may grow with $|s|$. Indeed, since $p=p_0+\omega(s+\gamma)$, an error $\Delta\omega$ in the
frequencies produces a phase error of $(s+\gamma)\Delta\omega$. To this we must add the errors in
determining the initial phase and in reducing the arguments of the theta functions modulo two.

Thus, when we compute each point independently of the preceding ones, errors do not carry over from one
step to the next. This gives us an advantage over numerical integration. However, to maintain a given
accuracy on increasingly long arcs, we must compute the frequencies and the product $\omega s$ more
accurately. Since the correction $\gamma$ is bounded, once the arc is sufficiently long we need
approximately one additional bit of precision each time its length doubles.

\section{Geodesics passing through umbilic points}\label{sec:umb}

When $c=D_2$, two roots of the polynomial $P_5$ coincide, so we cannot apply Theorem~\ref{th:main} directly.
It is precisely this value of $c$ that corresponds to geodesics passing through umbilic points.
For these geodesics, Yu.\,N.~Fedorov~\cite[\S\,4, pp.~277--280]{fedorov1999} expressed the Cartesian coordinates of the particle and the arc length in terms of theta functions of one variable.
Taking equations~(4.10) of that paper as our starting point, we shall determine the constants in the solution afresh and compare the resulting formulas with those given there.

\subsection{Formulas for the coordinates and the arc length}

By symmetry, it suffices to take $O=(O_1,0,O_3)$.
Setting $\lambda_1=\lambda_2=D_2$ in~\eqref{cart}, we obtain
\[
 O_1=\sqrt{\frac{D_1(D_2-D_1)}{D_3-D_1}},\qquad
 O_3=\sqrt{\frac{D_3(D_3-D_2)}{D_3-D_1}}.
\]
Since $\lambda_1\le c\le\lambda_2$, every direction of the velocity at $O$ gives the same value $c=D_2$.
Conversely, every geodesic with $c=D_2$ passes through umbilic points~\cite[Section~6]{karney2026}.

Let $\alpha$ be the angle between the initial velocity $v$ and the unit tangent $t_O$ to the section $X_2=0$ pointing toward the endpoint of the shortest semiaxis.
Put
\begin{equation}\label{umb:angle}
 t_O=\frac{(O_3/D_3,0,-O_1/D_1)}{\sqrt{O_3^2/D_3^2+O_1^2/D_1^2}},
 \qquad v=\cos\alpha\,t_O\pm\sin\alpha\,(0,1,0).
\end{equation}
The sign tells us to which side of the plane $X_2=0$ the particle moves.
If $\alpha=0$ or $\alpha=\pi$, it moves along the ellipse itself.
In what follows we assume that $0<\alpha<\pi$.

\emph{What changes in Jacobi's equations.}
When $c=D_2$, two roots of $P_5$ coincide, so we cannot apply Theorem~\ref{th:main} directly.
Let us return from $z_j=-\lambda_j$ to the variables $\lambda_j$.
In~\eqref{jacobi} we have
\[
 R(\lambda)=(\lambda-D_2)^2F(\lambda),\qquad
 F(\lambda)=-\lambda(\lambda-D_1)(\lambda-D_3).
\]
Dividing $w_j^2=R(\lambda_j)$ by $(\lambda_j-D_2)^2$, we obtain two points $P_j=(\lambda_j,w_j/(\lambda_j-D_2))$ on the elliptic curve $w^2=F(\lambda)$.
The value $\lambda=D_2$ corresponds to two points $D_\pm=(D_2,\pm\kappa)$ on this curve, where $\kappa=\sqrt{D_2(D_2-D_1)(D_3-D_2)}$.
At $O$ itself we understand the quotient $w_j/(\lambda_j-D_2)$ as its limit as $s\to0+$.

For comparison with the paper by Yu.\,N.~Fedorov~\cite[\S\,4]{fedorov1999}, let us pass to his parameter $\tau=-\eta$.
Fedorov denotes our arc length $s$ by $t$ and uses the letter $s$ for the number $\kappa$.
From~\eqref{ds} and~\eqref{abel} we obtain
\[
 \dif s=-\lambda_1\lambda_2\dd\tau,\qquad
 \sum_{j=1}^2\frac{\dd\lambda_j}{2w_j}=\dif\tau,\qquad
 \sum_{j=1}^2\frac{\lambda_j\dd\lambda_j}{2w_j}=0.
\]
Since $w_j=(\lambda_j-D_2)w(P_j)$, both sums involve the differential $\dif\lambda/((\lambda-D_2)w)$ with poles at $D_\pm$.
Multiplying it by $\lambda-D_2$, we obtain the differential $\dif\lambda/w$, which has no poles.
Let us begin by normalizing it.

Choose $w>0$ on $(D_1,D_3)$ and $w=-\ii\sqrt{|F(\lambda)|}$ on the lower bank of the cut $(0,D_1)$.
Normalize $\bar\omega=\dif\lambda/(Aw)$ so that its integral from $0$ to $D_1$ along the lower bank and back along the upper bank is $2\pi\ii$.
We traverse the second cycle from $D_3$ to $D_1$ and back on the other sheet.
The normalizing factor $A$ and the second period $B$ are then
\begin{equation}\label{umb:AB}
 A=\frac1\pi\int_0^{D_1}\frac{\dd\lambda}{\sqrt{|F(\lambda)|}},
 \qquad B=-\frac2A\int_{D_1}^{D_3}\frac{\dd\lambda}{\sqrt{F(\lambda)}}.
\end{equation}
Here a single number plays the role of the matrix $A$ of Section~\ref{sec:theta}.
Let us multiply the differential with poles by $\kappa$ so that its residues at $D_\pm$ are $\pm1$, and subtract a multiple of $\bar\omega$ so that the integral over the first cycle vanishes.
We obtain the differential of the third kind
\[
 \Omega=\frac{\kappa}{\lambda-D_2}\frac{\dd\lambda}{w}-C\bar\omega,
 \qquad C=\frac{\kappa}{\pi}\int_0^{D_1}
 \frac{\dd\lambda}{(\lambda-D_2)\sqrt{|F(\lambda)|}}.
\]

In place of the components of the vector $u$ of Section~\ref{sec:theta}, we introduce the sums $z$ and $Z$ of the integrals of $\bar\omega$ and $\Omega$, respectively ($z_1$ and $Z_1$ in Fedorov's notation).
Both sums vary linearly with $\tau$, since
\[
 \dif z=\frac1A\sum_{j=1}^2
 \frac{(\lambda_j-D_2)\dd\lambda_j}{w_j}
 =-\frac{2D_2}{A}\dd\tau,\qquad
 \dif Z=2\kappa\dd\tau-C\dd z.
\]
Choose the paths from the point at infinity so that, in the limit as $s\to0+$, replacing $w$ by $-w$ interchanges them.
Then $z(0)=0$.
Setting $Z(0)=2\varepsilon$, we obtain~\cite[formula~(4.10)]{fedorov1999}
\begin{equation}\label{umb:abel}
 \begin{aligned}
 z&=\sum_{j=1}^2\int_\infty^{P_j}\bar\omega=\rho\tau,
 &\rho&=-2D_2/A,\\
 Z&=\sum_{j=1}^2\int_\infty^{P_j}\Omega=2(\sigma\tau+\varepsilon),
 &\sigma&=\kappa+CD_2/A.
 \end{aligned}
\end{equation}
Here and below, $\rho$ denotes the derivative of $z$ with respect to $\tau$.
As $s\to0+$, both integrals of $\Omega$ diverge.
We shall find the finite limit $2\varepsilon$ of their sum in the proof.

In the variable $u=\int_\infty^P\bar\omega$, the poles $D_\pm$ correspond to the values $\pm h$.
To compute $h$, we choose a path through $D_3$ along which $\int_\infty^{D_3}\bar\omega=\pi\ii$.
Indeed, the substitution $\lambda=D_1D_3/t$ gives $\int_{D_3}^\infty\dd\lambda/\sqrt{|F(\lambda)|}=\pi A$.
The two shifts entering the solution have the form
\begin{equation}\label{umb:h}
 h=\int_\infty^{D_+}\bar\omega=\pi\ii+h_0,\qquad
 h_0=-\frac1A\int_{D_2}^{D_3}\frac{\dd\lambda}{\sqrt{F(\lambda)}},
 \qquad \varepsilon=\ln\cot\frac\alpha2+\frac{\pi\ii}2 .
\end{equation}

On the elliptic curve, theta functions of one variable suffice.
In Fedorov's normalization, for $j,k\in\{0,1\}$ they have the form
\[
 \theta_{jk}(u)=\sum_{m\in\ZZ+k/2}
 \exp\left\{\tfrac12 Bm^2+m(u+j\pi\ii)\right\}
 =\Theta[k/2,j/2]\big(u/(2\pi\ii)\big),
\]
where in the last equality we have used the normalization of Section~\ref{sec:theta} with $Y=-B/(2\pi)$.

For geodesics passing through umbilic points, A.~von Braunmühl~\cite[\S\,5, p.~573]{braun} expressed the coordinates in terms of exponentials and theta functions of one variable.
He gave these formulas in the text without stating them as a separate theorem.
Yu.\,N.~Fedorov~\cite[p.~278, formulas~(4.11), p.~280, Remark~4.4]{fedorov1999} obtained expressions of the same form by inverting the generalized Abel map.
Below we determine the constants from the given initial direction at $O$ and derive the arc length formula in the same normalization.

\begin{theorem}\label{th:umb}
Let $0<D_1<D_2<D_3$.
Suppose that a geodesic leaves the umbilic point $O=(O_1,0,O_3)$, $O_1,O_3>0$, with initial velocity~\eqref{umb:angle}, where $0<\alpha<\pi$.
Set $s=\tau=0$ at $O$ and use the notation of~\eqref{umb:AB}--\eqref{umb:h}.
Then for all $\tau=-\eta\in\RR$ the coordinates of the point on the geodesic are
\begin{equation}\label{umb:solution}
 \begin{aligned}
 X_1&=\frac{k_1}{G}\left(e^{Z/2}\theta_{00}(z+h)-e^{-Z/2}\theta_{00}(z-h)\right),\qquad
 X_2=\frac{k_2}{G}\,\theta_{11}(z),\\
 X_3&=\frac{k_3}{G}\left(e^{Z/2}\theta_{01}(z+h)-e^{-Z/2}\theta_{01}(z-h)\right),\\
 G&=e^{Z/2}\theta_{11}(z+h)+e^{-Z/2}\theta_{11}(z-h),
 \end{aligned}
\end{equation}
where $z=\rho\tau$, $Z=2(\sigma\tau+\varepsilon)$, and
\begin{equation}\label{umb:k}
 k_1=O_1\frac{\theta_{11}(h)}{\theta_{00}(h)},\qquad
 k_2=\pm\ii AD_2\frac{\theta_{11}(h)}{\theta'_{11}(0)},\qquad
 k_3=O_3\frac{\theta_{11}(h)}{\theta_{01}(h)}.
\end{equation}
The sign in $k_2$ is the same as in~\eqref{umb:angle}.
The denominator $G$ never vanishes.
For the signed arc length we have
\begin{equation}\label{umb:arc}
 s=\frac{2D_2H}{A}\,\tau+\frac2A\big[L(z,Z)-L(0,2\varepsilon)\big],\qquad
 L=\frac{\partial_z G-C\,\partial_Z G}{G},\qquad
 H=-\frac1{2\pi}\int_0^{D_1}\frac{\lambda\dd\lambda}{\sqrt{|F(\lambda)|}}.
\end{equation}
In taking the partial derivatives, $z$ and $Z$ are treated as independent variables.
\end{theorem}

\begin{proof}
\emph{Passing to sums of integrals.}
By~\eqref{cart}, it suffices to express the products $(\lambda_1-D_i)(\lambda_2-D_i)$ in terms of $z$ and $Z$.
Put $u_j=\int_\infty^{P_j}\bar\omega$, so that $z=u_1+u_2$.
For brevity, write $\theta=\theta_{11}$, $f=\theta'/\theta$.

The choice of path in~\eqref{umb:h} and the definition of $B$ give $u(D_3)=\pi\ii$, $u(D_1)=\pi\ii+B/2$.
Modulo the periods, these are precisely the points at which $\theta_{01}$ and $\theta_{00}$ vanish, respectively, while $\theta$ has a zero at $u=0$.
This follows from the oddness of $\theta$ and a shift of the argument by half-periods in the series.
The equalities $f(u+2\pi\ii)=f(u)$ and $f(u+B)=f(u)-1$ give $\oint f(u)\dd u=2\pi\ii$ around any period parallelogram whose boundary avoids the zeros.
By the argument principle, each of these functions has exactly one simple zero inside the parallelogram.

The function $\lambda(u)$ has a double pole at $u=0$.
The differences $\lambda-D_1$ and $\lambda-D_3$ have double zeros at the branch points, while $\lambda-D_2$ has two simple zeros at $u=\pm h$.
Thus these three differences are proportional, respectively, to
\begin{equation}\label{umb:lambda}
 \frac{\theta_{00}^2(u)}{\theta^2(u)},\qquad
 \frac{\theta_{01}^2(u)}{\theta^2(u)},\qquad
 \frac{\theta(u-h)\theta(u+h)}{\theta^2(u)}.
\end{equation}
Indeed, the corresponding quotients are doubly periodic and have no poles.

To introduce $Z$ into these formulas, we write
\[
 \Omega=\big(f(u-h)-f(u+h)\big)\dd u,\qquad
 e^Z=\prod_{j=1}^2\frac{\theta(u_j-h)}{\theta(u_j+h)}.
\]
Indeed, the two sides of the first equality have the same poles and residues.
The integrals of $f(u\pm h)\dd u$ over the first cycle are equal, since the lines $\Re u=B/2\pm h_0$ lie in the same strip $B<\Re u<0$, which contains no poles of $f$.
The difference between the two sides is holomorphic and has zero first period, so it vanishes.
At $u=0$ this gives $C=2f(h)$.
We obtain the second equality by integrating the first and using $\theta(-h)/\theta(h)=-1$ at both lower limits.

Multiply the numerators and the denominator in~\eqref{umb:solution} by $e^{Z/2}\prod_j\theta(u_j+h)$.
After substituting for $e^Z$, we use the identities
\[
 \begin{aligned}
 \theta(z+h)\prod_j\theta(u_j-h)
 +\theta(z-h)\prod_j\theta(u_j+h)
 &=c_1\theta(z)\prod_j\theta(u_j),\\
 \theta_{0k}(z+h)\prod_j\theta(u_j-h)
 -\theta_{0k}(z-h)\prod_j\theta(u_j+h)
 &=c_{0k}\theta(z)\prod_j\theta_{0k}(u_j),
 \end{aligned}
\]
where $k=0,1$.
Choose $u_2$ so that the zeros of each right-hand side as a function of $u_1$ are distinct.
At $u_1=-u_2$ the left-hand side of each identity vanishes by the parity of the functions involved.
The other zero of the right-hand side of the first identity is $u_1=0$.
In the second identity it coincides with the zero of $\theta_{0k}(u_1)$.
Substituting these values and taking account of the half-period shifts, we obtain zero on the left as well.
The factors of quasiperiodicity are the same on both sides.
Hence the quotient of the two sides is doubly periodic, has no poles, and is independent of $u_1$ and, by symmetry, of $u_2$.
Setting $u_2=h$ gives $c_1=\theta(2h)/\theta(h)$ and $c_{0k}=-\theta(2h)/\theta_{0k}(h)$.

The first identity transforms the denominator and the second the numerators of $X_1$ and $X_3$.
Canceling $\theta(z)$ and squaring the fractions, we obtain $X_1^2,X_3^2,X_2^2$, up to constant factors, as the products of the values of the first, second, and third expressions in~\eqref{umb:lambda}, respectively, at $u=u_1$ and $u=u_2$.

\emph{How the initial angle enters the solution.}
Substituting $X(s)=O+vs+\mathcal O(s^2)$ into~\eqref{roots} and~\eqref{cart} and using $O\tp v=-(\kappa/D_2)\cos\alpha$, we obtain, as $s\to0+$,
\[
 \begin{aligned}
 (\lambda_2-D_2)-(D_2-\lambda_1)
 &=2(\kappa/D_2)s\cos\alpha+\mathcal O(s^2),\\
 (\lambda_2-D_2)(D_2-\lambda_1)
 &=(\kappa/D_2)^2s^2\sin^2\alpha+\mathcal O(s^3).
 \end{aligned}
\]
Thus the leading terms of $D_2-\lambda_1$ and $\lambda_2-D_2$ are $(\kappa/D_2)s(1-\cos\alpha)$ and $(\kappa/D_2)s(1+\cos\alpha)$, respectively.
The definition of $w_j$ preceding~\eqref{jacobi} now shows that $P_1\to D_-$ and $P_2\to D_+$.

We then have $u_1\to-h$, $u_2\to h$, and $\lambda'(\pm h)=\pm A\kappa$, where the prime denotes differentiation with respect to $u$.
Expanding the factors that vanish in the expression for $e^Z$, we obtain
\[
 e^{Z(0)}=-\lim_{s\to0+}\frac{u_2-h}{u_1+h}
 =\lim_{s\to0+}\frac{\lambda_2-D_2}{\lambda_1-D_2}
 =-\cot^2\frac\alpha2 .
\]
Taking the argument of the negative number to be $\pi$, we obtain the expression for $\varepsilon=Z(0)/2$ in~\eqref{umb:h}.

At $\tau=0$ we have $G=(e^\varepsilon-e^{-\varepsilon})\theta(h)=2\ii\theta(h)/\sin\alpha$.
From $X(0)=O$ we find $k_1,k_3$.
To determine $k_2$, we differentiate $X_2$ with respect to $\tau$ at zero.
Since $\dif s/\dif\tau=-D_2^2$, we obtain $k_2\rho\theta'(0)/G(0,2\varepsilon)=-D_2^2 v_2$, which gives~\eqref{umb:k}.

The series gives $\theta(u\pm\pi\ii)=\mp\theta_{01}(u)$.
Thus, for $\xi=\sigma\tau+\ln\cot(\alpha/2)$,
\[
 \ii G=e^\xi\theta_{01}(z+h_0)+e^{-\xi}\theta_{01}(z-h_0)>0,
\]
since all the terms of the series for $\theta_{01}$ are positive for real arguments.
The solution obtained near $O$ therefore extends to all real $\tau$.

\emph{Arc length.}
As in Section~\ref{sec:length}, we shall express the arc length in terms of the logarithmic derivative of the common denominator.
To this end, let us show that $L=f(u_1)+f(u_2)$.

After substituting for $e^Z$ and simplifying the fractions, we find that the denominator of $L$ is $c_1\theta(z)\theta(u_1)\theta(u_2)$.
For a fixed generic value of $u_2$, there remain two possible poles in $u_1$, at $z=0$ and $u_1=0$ modulo the periods.
At $z=0$ the numerator also vanishes, since $C=2f(h)$.
At $u_1=0$ we have $\dif Z/\dif u_1=-C$, so $\partial_zG-C\partial_ZG$ coincides there with the total derivative of $G$ with respect to $u_1$.
The zero of $G$ is simple, and the residue of $L$ is one, as is that of $f(u_1)$.

When $u_1$ is shifted by $2\pi\ii$ or $B$, the functions $L$ and $f(u_1)$ acquire the same increments, $0$ and $-1$, respectively.
In the second case we must take into account that $e^Z$ is multiplied by $e^{2h}$.
Thus $L-f(u_1)-f(u_2)$ is doubly periodic and has no poles in $u_1$ and, by symmetry, in $u_2$.
This constant is zero, since it changes sign when $(u_1,u_2)$ is replaced by $(-u_1,-u_2)$.

Near the point at infinity, $\dif u=\dif\lambda/(Aw)$ gives $\lambda(u)=-4/(A^2u^2)+\mathcal O(1)$.
The principal part of $f'(u)$ is the same as that of $A^2\lambda(u)/4$.
Their difference is doubly periodic and has no poles.
Since $\oint f'(u)\dd u=0$ and $\oint\lambda\dd u=-4\pi\ii H/A$ over the first cycle, we find that $f'(u)=A^2\lambda(u)/4+AH/2$.
It now follows from~\eqref{jacobi} and~\eqref{umb:abel} that
\[
 \sum_j\lambda_j\dd u_j=\frac2A\dd s,\qquad
 \dif L=\frac A2\dd s+\frac{AH}2\dd z
       =\frac A2\dd s-D_2H\dd\tau.
\]
Integrating from $\tau=0$, we obtain~\eqref{umb:arc}.
\end{proof}

We used formulas~\eqref{umb:solution} and~\eqref{umb:arc} to check the computations (Section~\ref{sec:direct}).
In the program, instead of setting $c=D_2$, we took $|c-D_2|$ of order $10^{-70}$ and summed the series~\eqref{poisson}.

The expressions we have obtained differ somewhat from those given by Yu.\,N.~Fedorov~\cite{fedorov1999}.
For ease of comparison, we list the main differences in Table~\ref{tab:fed}.

\begin{table}[htbp]
\centering
\caption{Comparison with Fedorov's formulas~\cite[\S\,4]{fedorov1999}.
Fedorov takes $\alpha$ to be the angle with the plane $X_2=0$, so $\sin\alpha$ is the same in both notations.
The last row gives the coefficients of $\partial_z\ln G$ and $\partial_Z\ln G$.}
\label{tab:fed}
\small\renewcommand{\arraystretch}{1.35}
\begin{tabular}{@{}lll@{}}
\toprule
Quantity & In~\cite{fedorov1999} & In this paper\\
\midrule
p.~277, $\Omega$ & $\ldots-C\omega$ & $\ldots-C\bar\omega$\\
p.~278, $k_1$ & $\sqrt{D_1(D_2-D_3)}$ in the numerator & $\sqrt{D_1(D_1-D_2)}$\\
p.~278, shift & $q/2=\int_{D_2}^{D_3}\dif\lambda/(A\sqrt F)$ & $h=\pi\ii+h_0$\\
p.~278, $O\to-O$ & $\ii\rho\in\RR$, $\Delta Z_1=q$ & $\rho\in\RR$, $\Delta Z=-2\sigma B/\rho$\\
p.~279, $e^\varepsilon-e^{-\varepsilon}$ & $2/\sin\alpha$ & $2\ii/\sin\alpha$\\
p.~279, $k_2$ & $\pm A\sqrt{D_2}\,\theta_{11}(q/2)/\theta'_{11}(0)$ & $\pm\ii AD_2\,\theta_{11}(h)/\theta'_{11}(0)$\\
p.~280, arc length & $-1/A$, $C/A$, \quad $Z_1=\sigma\tau+\varepsilon$ & $2/A$, $-2C/A$, \quad $Z=2(\sigma\tau+\varepsilon)$\\
\bottomrule
\end{tabular}
\end{table}

\subsection{Successive passages through umbilic points}

After leaving $O$, the particle first returns to the plane $X_2=0$ when $z=-B$, that is, when $\tau=-B/\rho$.
Shifting the summation index by one gives $\theta_{jk}(z-B)=(-1)^j e^{z-B/2}\theta_{jk}(z)$.

When $\tau$ is replaced by $\tau-B/\rho$, the exponent $Z/2$ changes by $-\sigma B/\rho$.
The terms with arguments $z\pm h$ also acquire the factors $e^{\pm h}=-e^{\pm h_0}$.
Canceling the common factor $e^{z-B/2}$ in~\eqref{umb:solution} and making the dependence of the coordinates on $\tau$ and $\alpha$ explicit, we obtain, for a fixed choice of sign in~\eqref{umb:angle},
\[
 X(\tau-B/\rho,\alpha)=-X(\tau,\alpha_1),\qquad
 \ln\cot\frac{\alpha_1}2=\ln\cot\frac\alpha2-\Delta,\qquad
 \Delta=\frac{\sigma B}{\rho}-h_0.
\]
At $\tau=0$ the right-hand side is $-O$.
We obtain the next arc by reflecting the arc that leaves $O$ at the new angle $\alpha_1$ through the origin.
Let $\alpha_n$ denote the angle between the velocity and the vector $(-1)^nt_O$ as the particle passes through $(-1)^nO$.
Repeating the argument, we arrive at Hart's law~\cite[pp.~83--84]{hart}
\begin{equation}\label{umb:law}
 \tan\frac{\alpha_{n+1}}2=e^\Delta\tan\frac{\alpha_n}2,
 \qquad \alpha_0=\alpha .
\end{equation}
If we use the value $q=-2h_0$ given in~\cite[p.~278]{fedorov1999} for the increment of $Z$, the shifts $-h_0$ and $h_0$ cancel and the angle remains unchanged.

M.~Roberts~\cite[pp.~279--280]{roberts} expressed the factor relating the tangents of the half-angles at two successive passages through the same umbilic point in terms of the logarithmic derivative of a Jacobi theta function.
Hart's own formula~\cite{hart} in our notation reads
\begin{equation}\label{umb:hart}
 \Delta=2\int_0^{\pi/2}
 \frac{\sqrt{(D_3-D_2)(D_2-D_1)}\,\dif\vartheta}
 {\sqrt{D_3\tan^2\vartheta+D_2}\,\sqrt{D_1\tan^2\vartheta+D_2}} .
\end{equation}
A factor of~2 is missing in~\cite[formula~(39)]{karney2026}.
For semiaxes $1/\sqrt2,1,\sqrt2$, the result is $0.5391$ without this factor and $1.0783$ with it, as in Appendix~F of the same paper.
For four ellipsoids, the values of $\sigma B/\rho-h_0$, the integral~\eqref{umb:hart}, and Roberts's expression agreed to 38 digits.
For semiaxes $1,2,3$ we have $\Delta\approx1.5192$.

Thus, after two passages the particle returns to $O$ with a different direction of motion.
Since $\Delta>0$, it follows from~\eqref{umb:law} that $\alpha_n\to\pi$ as $n\to+\infty$ and $\alpha_n\to0$ as $n\to-\infty$.
On the $n$th arc, if we measure $z$ from the beginning of the arc, $\xi-n\Delta$ takes the place of $\xi$ in the expression for $\ii G$.
On the interval $0\le z\le-B$ the functions $\theta_{01}(z\pm h_0)$ are bounded away from zero, and the numerator of $X_2$ is bounded.
Hence, as $|n|\to\infty$, we have $|G|\to\infty$ and $X_2\to0$ everywhere on the arc.
In both directions the geodesic approaches the ellipse $X_2=0$~\cite{hart,arnold}.

\section{The inverse problem}\label{sec:inverse}

\subsection{Reduced length}
Let $X(s,\varphi)$ be the point at arc length $s$ along the geodesic
that leaves $x$ at the angle $\varphi$ defined in~\eqref{angle}.
Let us vary the initial angle by $\dif\varphi$ while keeping the arc
length $s$ fixed. The displacement of the point is then
\[
 \dif X=\frac{\partial X}{\partial\varphi}\dd\varphi.
\]
By Gauss's lemma, this vector is orthogonal to the geodesic.
The length of $\partial X/\partial\varphi$, taken with a sign chosen
to make it positive for small $s>0$, is called the reduced length
of the arc and is denoted by $m(s)$. Thus
\[
 \Norm{\dif X}=|m(s)|\,|\dif\varphi|.
\]
On the unit sphere, for example, $m=\sin s$.
The reduced length satisfies the Jacobi equation
\begin{equation}\label{jeq}
 m''+\frac{D_1D_2D_3}{P^2}\,m=0,\qquad m(0)=0,\quad m'(0)=1,
\end{equation}
where the coefficient of $m$ is the Gaussian curvature of the ellipsoid.
The first positive zero of $m$ gives the first point conjugate to $x$.

To relate $m$ to the shortest geodesic from $x$ to $y$, fix the constant $c$
and specify the paths of the two elliptic coordinates from their values at $x$
to their values at $y$, including any turns at the endpoints of the
intervals in~\eqref{intervals}. For these paths, Maupertuis' abbreviated action is
\begin{equation}\label{action}
 S(c)=\sum_{j=1}^2\int\sqrt{\lambda_j}\,|\lambda_j-c|\,\dif\mu_j,\qquad
 \dif\mu_j=\frac{|\dif\lambda_j|}{2\sqrt{|\lambda_j-c|\prod_i|\lambda_j-D_i|}} ,
\end{equation}
where each integral follows the path of the corresponding coordinate
from $\lambda_j(x)$ to $\lambda_j(y)$ through all its turns.
As $c$ varies, the turning points $\lambda_j=c$ move, but the integrand
vanishes there. Hence
\begin{equation}\label{daction}
 S'(c)=\frac12\int\sqrt{\lambda_1}\dd\mu_1-\frac12\int\sqrt{\lambda_2}\dd\mu_2 ,
\end{equation}
where the prime denotes differentiation with respect to $c$.
In this notation, equations~\eqref{jacobi} take the form
\begin{equation}\label{split}
 \sqrt{\lambda_1}\dd\mu_1=\sqrt{\lambda_2}\dd\mu_2,\qquad
 \dif s=(\lambda_2-\lambda_1)\sqrt{\lambda_1}\dd\mu_1 .
\end{equation}
By the first equality in~\eqref{split}, the two coordinates reach
their final values simultaneously when
\[
 S'(c)=0.
\]
Thus, to determine the unknown constant $c$, we seek a stationary
point of $S(c)$.

We also set
\[
 \psi=\sqrt{(c-\lambda_1)(\lambda_2-c)},\qquad W=U-cV,\qquad
 Q=\prod_{i=1}^3(D_i-c).
\]
The function $\psi$ vanishes wherever the geodesic touches the caustic.
The vectors $U,V$ are defined in~\eqref{period}.

In his study of geodesics issuing from a common point,
A.~von Braunm\"uhl~\cite[pp.~98--100, formula~(12$'$)]{braun1883}
derived an integral expression for the reduced length.
He gave it in the course of his calculation and did not state it
as a separate theorem. For arcs that do not touch the caustic, his formula
gives~\eqref{braun} in our notation. We now express the absolute value
of the reduced length in terms of the second derivative of the abbreviated
action, allowing for turns of the elliptic coordinates.

\begin{lemma}\label{lem:braun}
Let a geodesic arc with constant $c$ join $x$ to $y$, and suppose that
$\psi(x)\psi(y)\ne0$. If the paths in~\eqref{action} are those traced
by the elliptic coordinates along this arc, then its reduced length $m$
satisfies
\begin{equation}\label{braun}
 |m|=4\,\psi(x)\,\psi(y)\,|S''(c)|.
\end{equation}
\end{lemma}

\begin{proof}
Fix $x$ and $c$ and regard $S'$ as a function of the endpoint $y$.
The squared line element on the ellipsoid is
\[
 \dif s^2=\frac{\lambda_2-\lambda_1}{4}
 \left(
 \frac{\lambda_1\dd\lambda_1^2}{\prod_i|\lambda_1-D_i|}
 +\frac{\lambda_2\dd\lambda_2^2}{\prod_i|\lambda_2-D_i|}
 \right).
\]
Thus~\eqref{daction} gives
\[
 \Norm{\nabla_y S'}^2
 =\frac{1}{4(\lambda_2-\lambda_1)}
 \left(\frac{1}{c-\lambda_1}+\frac{1}{\lambda_2-c}\right)
 =\frac{1}{4\psi(y)^2}.
\]

Varying the initial angle $\varphi$ at fixed arc length changes both
the constant $c$ and the endpoint $y$, but the identity $S'=0$
continues to hold. Differentiating it gives
\[
 S''(c)\frac{\dif c}{\dif\varphi}
 +\left\langle\nabla_y S',\frac{\partial X}{\partial\varphi}
 \right\rangle=0.
\]
Both vectors in the inner product are tangent to the ellipsoid and
orthogonal to the geodesic. For the first vector, orthogonality follows
from the constancy of $S'$ along the geodesic. For the second, it follows
from Gauss's lemma. The absolute value of the inner product is therefore
$|m|/(2\psi(y))$. Also, by~\eqref{angle},
\[
 \left|\frac{\dif c}{\dif\varphi}\right|
 =(\lambda_2(x)-\lambda_1(x))|\sin 2\varphi|=2\psi(x).
\]
Substituting these expressions into the differentiated identity $S'=0$
and taking absolute values, we obtain
\[
 2\psi(x)|S''(c)|=\frac{|m|}{2\psi(y)},
\]
which proves~\eqref{braun}.
\end{proof}

In the inverse problem, Lemma~\ref{lem:braun} allows us to compute $|m|$
together with the length of the shortest geodesic. If the arc touches
the caustic, formal differentiation under the integral sign
in~\eqref{daction} introduces the nonintegrable factor
$|\lambda_j-c|^{-3/2}$. Section~\ref{sec:algorithm} explains how
to evaluate $S''$ in this case.

A.~von Braunm\"uhl~\cite[\S\,9, p.~581, formulas~(22)--(23)]{braun}
derived an equation in theta functions for the points where geodesics
issuing from a common point touch the envelope of the family.
In our notation, these conjugate points are characterized by $m(s)=0$
for $s\ne0$. We now give a theta function formula for the signed
reduced length $m(s)$ itself. The formula holds even where the geodesic
touches the caustic.

\begin{theorem}\label{th:reduced}
Let $X(s)$ be a regular geodesic with constant $c$ and initial phase $p_0$.
Set $p=p_0+U\eta$, where $\eta$ is defined in~\eqref{ds} and
$U,V$ in~\eqref{period}. Then for every $s\in\RR$ the reduced length is
\begin{equation}\label{reduced}
 m(s)=\frac{\sqrt{c\,|Q|}}{Q}\,
 \frac{\Theta_4(p_0)\,\partial_W\Theta_4(p)
       -\Theta_4(p)\,\partial_W\Theta_4(p_0)
       +g\eta\,\Theta_4(p_0)\,\Theta_4(p)}
      {\Theta_0(p_0)\,\Theta_0(p)}.
\end{equation}
Here $W=U-cV$, $Q=\prod_{i=1}^3(D_i-c)$, and the quantity
\[
 g=Q\,\frac{P}{\psi^2}-\partial_U\partial_W\ln|\Theta_4(p)|,
 \qquad P=\lambda_1\lambda_2,\qquad
 \psi^2=(c-\lambda_1)(\lambda_2-c),
\]
has the same value at every point of the geodesic off the caustic.
\end{theorem}

\begin{proof}
\emph{Reduction to a single integral.}
For fixed $c$, the level curves of $S'$ are geodesics by~\eqref{split}.
As we saw in the proof of Lemma~\ref{lem:braun}, the distance
between neighboring level curves is, to first order,
\begin{equation}\label{grad}
 |\dif n|=\frac{|\dif S'|}{\Norm{\nabla_y S'}}
 =2\psi(y)\,|\dif S'|.
\end{equation}

Thus $m$ and $\psi$ have similar geometric interpretations.
The former measures the transverse separation of geodesics that leave
the same point at different angles. The latter measures the transverse
separation of geodesics with the same constant $c$, hence the same caustic.

The transverse displacement of neighboring geodesics satisfies the Jacobi
equation, and $\dif S'$ is constant along a geodesic. It follows
from~\eqref{grad} that $\psi$ also satisfies the Jacobi equation away from
the caustic. We can therefore use the known solution $\psi$ to find $m$.

First suppose that $\psi(x)\ne0$. Multiply the Jacobi equations for $m$
and $\psi$ by $\psi$ and $m$, respectively, and subtract to obtain
\[
 (m'\psi-m\psi')'=m''\psi-m\psi''=0.
\]
The expression in parentheses is therefore constant and equals $\psi(x)$
by the initial conditions in~\eqref{jeq}. Dividing by $\psi^2$ and
integrating, we obtain, up to the first contact with the caustic,
\begin{equation}\label{lower}
 m(s)=\psi(x)\psi(X(s))\int_0^s\frac{\dd r}{\psi^2}
 =\psi(x)\psi(X(s))\int_0^\eta\frac{P}{\psi^2}\dd\eta',
\end{equation}
where the last equality follows from~\eqref{ds}.

\emph{Finding an antiderivative.}
Setting $e=-c$ in~\eqref{thomae} gives
$\psi=(c|Q|)^{1/4}|\Theta_4/\Theta_0|$.
The integrand thus has a double pole at each point of contact with the
caustic. We seek an antiderivative with simple poles at these points
in terms of a logarithmic derivative of $\Theta_4$.
Since differentiation with respect to $\eta$ corresponds to the
direction $U$, it suffices to show that for $W=U+eV$ the difference
\begin{equation}\label{diff}
 Q\,\frac{P}{\psi^2}
 -\partial_U\partial_W\ln\Theta_4(p)
\end{equation}
is constant.

We first locate the possible poles of the two terms in~\eqref{diff}.
Since
\[
 Q\frac{P}{\psi^2}
 =-Q\frac{z_1z_2}{(z_1-e)(z_2-e)},
\]
the first term can have poles only at $z_1=e$ or $z_2=e$.
These are precisely the zeros of $\Theta_4$
(see the proof of Theorem~\ref{th:main}), so the second term may also
have poles there. By symmetry, it suffices to consider $z_1=e$.

\emph{Comparing the poles.}
We examine how the argument of the theta function changes as
each of the two points moves. By the definition of $\xi_1,\xi_2$
in Section~\ref{sec:length},
\[
 \dif\xi=\sum_{j=1}^2\vt{1}{z_j}\frac{\dd z_j}{2w_j},
 \qquad \dif p=U\dd\xi_1+V\dd\xi_2.
\]
Fix the second point in general position and set $z_1-e=P'_5(e)t^2$.
Choosing the sign of $t$ appropriately, we obtain
$w_1=P'_5(e)t+\mathcal O(t^3)$ from $w_1^2=P_5(z_1)$.
Thus $\dif z_1/(2w_1)=(1+\mathcal O(t^2))\dd t$, so
\[
 \Delta\xi=t\vt{1}{e}+\mathcal O(t^3),\qquad
 \Delta p=t(U+eV)+\mathcal O(t^3)
 =tW+\mathcal O(t^3).
\]
Now hold the first point fixed at $(e,0)$ and move the second.
Then $\xi$ varies in the direction $(1,z_2)\tp$ and $p$ in the
direction $U+z_2V$. Since $\Theta_4$ remains zero, we have
\[
 \partial_U\Theta_4+z_2\partial_V\Theta_4=0,\qquad
 \frac{\partial_U\Theta_4}{\partial_W\Theta_4}
 =\frac{z_2}{z_2-e}.
\]

The product $(z_1-e)(z_2-e)$ has a double zero in $t$, so the inversion
formula shows that $\Theta_4$ has a simple zero. Writing $p_*$ for
the value of $p$ at $t=0$, we obtain
$\Theta_4(p)=t\,\partial_W\Theta_4(p_*)+\mathcal O(t^2)$.
Hence
\[
 \partial_U\partial_W\ln\Theta_4
 =\frac{\partial_U\partial_W\Theta_4}{\Theta_4}
 -\frac{\partial_U\Theta_4\,\partial_W\Theta_4}{\Theta_4^2}
 =-\frac{z_2}{t^2(z_2-e)}+\mathcal O(t^{-1}).
\]
The coefficient of $t^{-2}$ in the first term of~\eqref{diff} is the same,
since $P'_5(e)=eQ$.

Both terms are periodic on the Jacobian, since differentiating twice
eliminates the change in the logarithm of the theta function under a
shift by a period. The difference in~\eqref{diff} can therefore have
at most a simple pole along the curve $\Theta_4=0$. Multiplying it
by $\Theta_4$ gives an entire function with the same quasiperiodicity
factors as $\Theta_4$. Any such function is proportional to
$\Theta_4$~\cite{mum}, so the difference is a constant $g$.

Integrating~\eqref{diff} along the geodesic gives
\[
 Q\int_0^\eta\frac{P}{\psi^2}\dd\eta'
 =g\eta+\frac{\partial_W\Theta_4(p)}{\Theta_4(p)}
 -\frac{\partial_W\Theta_4(p_0)}{\Theta_4(p_0)}.
\]
Until the first contact with the caustic, $\Theta_4$ retains its sign,
so substitution into~\eqref{lower} gives~\eqref{reduced}.
Since $\Theta_0>0$, the right-hand side of~\eqref{reduced} is analytic
in $\eta$, and the identity extends across every point of contact.
The case $\psi(x)=0$ follows by approaching $x$ along the same geodesic
through points off the caustic.
\end{proof}

Thus $\Theta_4$ is the only series we need in addition to those used
to compute the coordinates. By~\eqref{ds}, the periodicity of the theta
functions, and the positivity of $\Theta_0$, the reduced length $m$
grows at most linearly in $|s|$. If $\psi(x)=0$, then $\Theta_4(p_0)=0$
and the term proportional to $\eta$ vanishes. In this case $m$ is bounded.

\subsection{An equation for the constant \texorpdfstring{$c$}{c}}
Which coordinate paths must we consider in the equation $S'(c)=0$
to find the shortest geodesic between $x$ and $y$? Suppose that both
points lie off the coordinate planes. By a full oscillation we mean
one passage of $\lambda_j$ back and forth over its entire interval
in~\eqref{intervals}. We denote the integral over a full oscillation
by $\oint$. For $c\ne D_2$ we have
\begin{equation}\label{sphere}
 \oint\dif\mu_1=\oint\dif\mu_2 .
\end{equation}
Indeed, the differential $\dif\lambda/\sqrt{(\lambda-c)\prod_i(\lambda-D_i)}$
is regular at $\lambda=\infty$, so a contour around one of the
intervals in~\eqref{intervals} can be deformed into a contour around
the other. Since $\lambda_1\le c\le\lambda_2$, we obtain
\begin{equation}\label{first1}
 \oint\sqrt{\lambda_1}\dd\mu_1<\sqrt c\oint\dif\mu_1=\sqrt c\oint\dif\mu_2<\oint\sqrt{\lambda_2}\dd\mu_2 ,
\end{equation}
that is, by the time $\lambda_1$ completes one full oscillation,
the second coordinate has yet to complete its first.

We shall show that a shortest geodesic cannot extend any farther.
Let two points set out from $x$ with the same $c$ and $\lambda'_2(x)$
but opposite values of $\lambda'_1(x)$. In the common parameter
of~\eqref{split}, $\lambda_2$ varies in the same way for both points.
Over a full oscillation, $\lambda_1$ traverses the same parts of its
interval in a different order and returns to its initial value.
Since both points have visited each endpoint once, the signs of their
Cartesian coordinates also agree. Thus the points meet, having traveled
equal distances by~\eqref{action}. Let us extend one of the geodesics
beyond the meeting point. We could have followed the other geodesic
up to that point without changing the total length of the path.
This would, however, create a corner, and smoothing it would give a
shorter path.

When $c=\lambda_1(x)$, the two geodesics coincide because $\lambda'_1(x)=0$.
In this case $\Theta_4(p_0)=0$, so by~\eqref{reduced} the reduced length
vanishes when $\lambda_1$ returns to $c$. A geodesic also ceases to be
minimizing beyond a conjugate point. Thus, along a regular shortest
geodesic, $\lambda_1$ completes at most one full oscillation and
$\lambda_2$ less than one.

\emph{Possible coordinate paths.}
Suppose that $\lambda_1(y)\le\lambda_1(x)$, interchanging the points if
necessary. Denote the two values of $\lambda_2$ at these points, in
increasing order, by $\lambda_*\le\lambda^*$. Then~\eqref{intervals}
gives $\lambda_1(x)\le c\le\lambda_*$.

Along a shortest geodesic, a coordinate can turn at most once at each
endpoint of its interval, since two turns at the same endpoint are a full
oscillation apart. If the coordinate visits both endpoints on its way
from the larger value to the smaller one, it must reach the upper endpoint
first and the lower one second. Otherwise it would traverse the interval
between the prescribed values in addition to a full oscillation.
When these values coincide, both orders give the same integrals.

By~\eqref{cart}, a turn at $D_i$ is necessary precisely when
$X_i(x)$ and $X_i(y)$ have opposite signs. This leaves two paths
to check, one with a turn at $c$ (contact with the caustic) and one
without. In Table~\ref{tab:paths}, braces mark the admissible intervals
and arrows show the coordinate paths.

\begin{table}[htbp]
\centering
\caption{Possible coordinate paths from $(3,\,6)$ to $(2,\,7)$ for
$D_1=1$, $D_2=4$, $D_3=9$. We assume that $X_1$ and $X_3$ retain their
signs. The notation $a\to b$ means that the corresponding variable
changes from $a$ to $b$.}
\label{tab:paths}
\small
\setlength{\unitlength}{\dimexpr\linewidth/156\relax}
\definecolor{turnC}{RGB}{168,54,24}
\definecolor{turnD}{RGB}{0,83,130}
\newcommand{\turnatc}{\textcolor{turnC}{c}}
\newcommand{\turnatd}{\textcolor{turnD}{4}}
\newcommand{\markturn}[2]{%
 \put(#1,36){\line(0,1){2}}%
 \put(#1,41){\makebox(0,0){$#2$}}}
\newcommand{\pathrow}[5]{%
 \put(0,#1){\makebox(0,0)[l]{#2}}%
 \put(36,#1){\makebox(0,0){#3}}%
 \put(\firstpos,#1){\makebox(0,0){$#4$}}%
 \put(\secondpos,#1){\makebox(0,0){$#5$}}}
\newcommand{\branchlabel}[2]{\put(145,#1){\makebox(0,0){#2}}}
\newcommand{\pathsaxis}[7]{%
 \def\firstpos{#4}\def\secondpos{#5}%
 \put(0,39){\makebox(0,0)[l]{#1}}%
 \linethickness{.4pt}
 \put(42,37){\vector(1,0){106}}%
 \markturn{46}{D_1{=}1}\markturn{58}{2}\markturn{70}{3}
 \markturn{82}{\textcolor{turnD}{D_2{=}4}}
 \markturn{106}{6}\markturn{118}{7}\markturn{142}{D_3{=}9}
 \markturn{#2}{\turnatc}
 \put(46,35.6){\makebox(0,0)[lt]{$\underbrace{\hspace{#3\unitlength}}_{\displaystyle\lambda_1}$}}
 \put(#6,35.6){\makebox(0,0)[lt]{$\underbrace{\hspace{#7\unitlength}}_{\displaystyle\lambda_2}$}}
 \put(0,30){\makebox(0,0)[l]{Signs of $X_2$}}%
 \put(36,30){\makebox(0,0){Contact}}%
 \put(145,30){\makebox(0,0){Branch of $S'$}}%
 \put(0,26){\line(1,0){156}}%
 {\color{black!30}\put(0,13){\line(1,0){156}}}%
 \put(0,0){\line(1,0){156}}}
\begin{picture}(156,44)
 \pathsaxis{(a) $3<c<4$}{74.8}{28.8}{60.4}{112}{82}{60}
 \pathrow{22.5}{Same}{no}{3\to2}{6\to7}\branchlabel{22.5}{middle}
 \pathrow{16.5}{}{yes}{3\to\turnatc\to2}{6\to7}\branchlabel{16.5}{left}
 \pathrow{9.5}{Opposite}{no}{3\to2}{6\to\turnatd\to7}\branchlabel{9.5}{left}
 \pathrow{3.5}{}{yes}{3\to\turnatc\to2}{6\to\turnatd\to7}\branchlabel{3.5}{middle}
\end{picture}

\medskip
\begin{picture}(156,44)
 \pathsaxis{(b) $4<c<6$}{94}{36}{64}{118}{94}{48}
 \pathrow{22.5}{Same}{no}{3\to2}{6\to7}\branchlabel{22.5}{middle}
 \pathrow{16.5}{}{yes}{3\to2}{6\to\turnatc\to7}\branchlabel{16.5}{right}
 \pathrow{9.5}{Opposite}{no}{3\to\turnatd\to2}{6\to7}\branchlabel{9.5}{right}
 \pathrow{3.5}{}{yes}{3\to\turnatd\to2}{6\to\turnatc\to7}\branchlabel{3.5}{middle}
\end{picture}
\end{table}

In this example, if $X_1$ changes sign, we insert a turn at $D_1$
before $2$. If $X_3$ changes sign, we insert a turn at $D_3$ before $7$.
The numbers $3$ and $2$ stand for $\lambda_1(x)$ and $\lambda_1(y)$,
and $6$ and $7$ for $\lambda_*$ and $\lambda^*$, respectively.
If $\lambda_2(x)>\lambda_2(y)$, we read the path of $\lambda_2$
from right to left.

\emph{The three branches of $S'(c)$.}
For a given $c$, the limits of integration in~\eqref{daction} depend on
the path. The choice of path common to both diagrams gives the
\emph{middle} branch of $S'(c)$. The other choice gives the \emph{left}
branch for $c<D_2$ and the \emph{right} branch for $c>D_2$.

To specify both $c$ and the branch by a single parameter, we set
\begin{equation}\label{chi}
 c=\lambda_1(x)+\big(\lambda_*-\lambda_1(x)\big)\sin^2\chi,\qquad
 -\chi_0<\chi<\pi-\chi_0,\qquad
 \sin^2\chi_0=\frac{D_2-\lambda_1(x)}{\lambda_*-\lambda_1(x)},
\end{equation}
where $0<\chi_0<\pi/2$. As $\chi$ increases, we pass through all
three branches in succession,
\[
 D_2\xrightarrow[\chi<0]{\text{left}}\lambda_1(x)
    \xrightarrow[0\le\chi\le\pi/2]{\text{middle}}\lambda_*
    \xrightarrow[\chi>\pi/2]{\text{right}}D_2.
\]

We use $c$ to select the diagram in Table~\ref{tab:paths}, then choose
the row according to the branch and the signs of $X_2$.
For example, both $\chi=\pi/4$ and $\chi=3\pi/4$ give $c=4.5$.
If the signs of $X_2$ agree, $\lambda_2$ follows the path $6\to7$ on the
middle branch and $6\to c\to7$ on the right branch.
Thus on the right branch we add $2\int_c^6\sqrt{\lambda_2}\dd\mu_2$
to the integral $\int_6^7\sqrt{\lambda_2}\dd\mu_2$.

At $c=\lambda_*$ the extra segment of the path of $\lambda_2$ disappears,
and at $c=\lambda_1(x)$ the same happens for $\lambda_1$.
Since the singularity $|\lambda_j-c|^{-1/2}$ is integrable, the
contribution of such a segment to $S'$ tends to zero and the branches
join continuously.

In the general case, C.~Karney~\cite[Section~10, formula~(56)]{karney2026}
reduced the inverse problem to a single equation for the initial azimuth.
In studying $S'(c)$, we shall use the relations between complete integrals
derived by Itoh and Kiyohara. In particular, with the appropriate change
of notation, the transformations in~\eqref{full} and~\eqref{fullder}
follow from the proof of Proposition~4.1
in~\cite[formulas~(4.4)--(4.5) and the calculations that follow]{ik}.
We shall show that the parameter $\chi$ combines the three branches
of $S'(c)$ into a single continuous, strictly monotone function on
the entire interval in~\eqref{chi}.

\begin{theorem}\label{th:inverse}
Let $x\ne y$ be two points off the coordinate planes with
$\lambda_1(y)\le\lambda_1(x)$. Choose the paths according to
Table~\ref{tab:paths} and set $c=c(\chi)$ as in~\eqref{chi}.
Then the derivative $S'(c)$ in~\eqref{daction} is continuous as a
function of $\chi$. If $X_2(x)$ and $X_2(y)$ have the same sign,
it decreases strictly from $+\infty$ to $-\infty$. If their signs
are opposite, it increases strictly from $-\infty$ to $+\infty$.
Its unique zero corresponds to a shortest geodesic of length $S(c)$
between $x$ and $y$.
\end{theorem}
\begin{proof}
\emph{Limits and continuity.}
At the left endpoint of the interval in~\eqref{chi}, $c\to D_2-0$,
and at the right endpoint, $c\to D_2+0$. In both cases the roots $c$
and $D_2$ coalesce. The integral in~\eqref{daction} whose path reaches
one of these roots diverges logarithmically. By Table~\ref{tab:paths},
when the signs of $X_2$ agree, this is the first integral at the left
endpoint and the second at the right. When the signs differ, the roles
are reversed. This gives the stated limits.

We have already established continuity where the branches meet.
The difficulty arises on the middle branch when the signs of $X_2$
differ. Here both integrals diverge as $c\to D_2$. To isolate their
difference, we first consider full oscillations,
\begin{equation}\label{full}
 \Phi(c)=\oint\sqrt{\lambda_1}\dd\mu_1-\oint\sqrt{\lambda_2}\dd\mu_2
 =-\sum_{j=1}^2\oint\frac{|\lambda_j-c|}{\sqrt{\lambda_j}+\sqrt c}\dd\mu_j .
\end{equation}
Here we subtracted $\sqrt c$ from both $\sqrt{\lambda_1}$ and
$\sqrt{\lambda_2}$, which leaves the difference unchanged by~\eqref{sphere},
and used $\lambda_1\le c\le\lambda_2$. By~\eqref{action},
\[
 \Phi(c)=-\int_{B_1\cup B_2}\sqrt{\frac{|\lambda-c|}{|\lambda-D_2|}}\;
 \frac{\dif\lambda}{\big(\sqrt\lambda+\sqrt c\,\big)\sqrt{(\lambda-D_1)(D_3-\lambda)}} .
\]
Extend the integrand by zero to the gap between $B_1$ and $B_2$.
For $|c-D_2|\le h$, the first factor is bounded above by
$1+\sqrt{h/|\lambda-D_2|}$, and $\sqrt\lambda+\sqrt c\ge2\sqrt{D_1}$.
The resulting bound is integrable on $[D_1,D_3]$.
As $c\to D_2$, the gap closes and the first factor tends to one
almost everywhere. By the dominated convergence theorem, both
one-sided limits of $\Phi$ are finite and equal.

We now return from full oscillations to the prescribed coordinate paths.
From each integral in~\eqref{full} we subtract the integral over
the segments needed to complete the oscillation. Since the second
integral enters the difference with a minus sign, we obtain
\begin{equation}\label{split2}
 2S'=\Phi-\int\sqrt{\lambda_1}\dd\mu_1
          +\int\sqrt{\lambda_2}\dd\mu_2,
\end{equation}
where both integrals are taken over the missing segments. On this branch
these segments are independent of $c$ and bounded away from $D_2$.
Thus $S'$ also has the same limit from both sides as $c\to D_2$.

\emph{Monotonicity.}
If neither path reaches $c$, the limits of integration in~\eqref{daction}
are fixed. As $c$ increases, $\dif\mu_1$ decreases and $\dif\mu_2$
increases, so $S''<0$. By Table~\ref{tab:paths}, this is the case on
the middle branch when the signs of $X_2$ agree and on the two outer
branches when they differ.

On the remaining branches, one path reaches $c$ and turns.
The segments needed to complete the oscillations in~\eqref{split2}
therefore exclude $c$ and have fixed endpoints. The integrals over these
segments enter~\eqref{split2} with signs opposite to those
in~\eqref{daction}. Their combined contribution to $2S''$ is therefore
nonnegative, and
\begin{equation}\label{lowerbound}
 S''(c)\ge\tfrac12\,\Phi'(c).
\end{equation}

The inequality $\Phi'(c)>0$ for $c\ne D_2$ is a special case of
part~2 of Proposition~4.1 in~\cite{ik}, with $n=2$,
$b_1=c$, and $A(\lambda)=\sqrt{\lambda}$.
We give a direct derivation that also yields an explicit formula
for the derivative.

To differentiate the integrals with a moving limit, it is convenient
to subtract $\sqrt c$ from $\sqrt{\lambda_1}$ and $\sqrt{\lambda_2}$,
as in the derivation of~\eqref{full}. The integrands then vanish at
the moving endpoint $\lambda_j=c$, and their derivatives have an
integrable singularity of order $|\lambda_j-c|^{-1/2}$.
We may therefore differentiate under the integral sign.

The terms arising from differentiation of $\sqrt c$ cancel
by~\eqref{sphere}. It remains to note that by~\eqref{action},
\[
 (\sqrt{\lambda_j}-\sqrt c)
 \frac{\partial}{\partial c}\dif\mu_j
 =\frac{\sqrt{\lambda_j}-\sqrt c}
        {2(\lambda_j-c)}\dif\mu_j
 =\frac{\dif\mu_j}{2(\sqrt{\lambda_j}+\sqrt c)}.
\]
Thus we obtain
\begin{equation}\label{fullder}
 \Phi'(c)=\frac12\oint\frac{\dif\mu_1}{\sqrt{\lambda_1}+\sqrt c}-\frac12\oint\frac{\dif\mu_2}{\sqrt{\lambda_2}+\sqrt c}
 =\frac1{4\sqrt c}\sum_{j=1}^2\oint\frac{|\lambda_j-c|}{\big(\sqrt{\lambda_j}+\sqrt c\,\big)^2}\dd\mu_j>0 .
\end{equation}
For the second equality we subtracted $1/(2\sqrt c)$ from both
fractions and used~\eqref{sphere}. Hence $S''>0$ on these branches.
It remains to determine how $S'$ varies as $\chi$ increases.
In the interior of each branch, for $c\ne D_2$, we have
\[
 \frac{\dif S'}{\dif\chi}
 =S''(c)\frac{\dif c}{\dif\chi}.
\]
By~\eqref{chi}, $c$ decreases on the outer branches and increases on
the middle branch. When $X_2(x)$ and $X_2(y)$ have the same sign,
we found $S''>0$ on the outer branches and $S''<0$ on the middle one.
Thus $\dif S'/\dif\chi<0$ on all three branches. When the signs of $X_2$
differ, the signs of $S''$ reverse, so $\dif S'/\dif\chi>0$.

By the continuity established above, $S'$ is strictly monotone over
the entire range of $\chi$. Its limits at the endpoints of this interval
then imply that it has exactly one zero.

\emph{Relation to the shortest geodesic.}
Since the ellipsoid is compact, a shortest geodesic between $x$ and $y$
exists. If it is regular, its coordinate paths appear
in Table~\ref{tab:paths} and it corresponds to the zero just found.

We obtain the case $c=D_2$ by passing to the limit.
By~\eqref{angle}, only finitely many such geodesics issue from $x$.
We approximate $y$ by points $y_n$ off these geodesics, preserving
the signs of the coordinates and the condition $\lambda_1(y_n)\le\lambda_1(x)$.
We have already proved the assertion for $y_n$. Let $\chi_n$ and $\chi_*$
correspond to the zeros of $S'$ for $y_n$ and $y$, respectively.
We can choose values of $\chi$ arbitrarily close to $\chi_*$ on
either side, avoiding the branch junctions and requiring $c\ne D_2$.
For small changes in $y$, the values of $S'$ at these two points retain
opposite signs, so $\chi_n\to\chi_*$. In~\eqref{action} the factor
$\sqrt{|\lambda_j-c|}$ occurs in the numerator, so $S$ is continuous
even at $c=D_2$. By continuity of the distance, we conclude in the limit
that $S(c(\chi_*))$ equals the length of the shortest geodesic.
\end{proof}

The points beyond which geodesics issuing from $x$ cease to be
minimizing form the \emph{cut locus} of $x$. We have shown that
a shortest geodesic cannot extend beyond one full oscillation of
$\lambda_1$. Up to the end of this oscillation, the coordinate paths
are among those in Table~\ref{tab:paths}, so the arc is minimizing
by Theorem~\ref{th:inverse}. For endpoints in the coordinate planes
the same conclusion follows by continuity.

After one full oscillation, $\lambda_1$ returns to $\lambda_1(x)$
and $X_1$ changes sign. The endpoint depends continuously on the initial
direction and is unchanged when we reverse the sign of $\lambda'_1(x)$.
This gives the known description of the cut locus~\cite{ik2004,ik}.
For $x$ off the coordinate planes, it is an arc of the line of curvature
$\lambda_1=\lambda_1(x)$ on the far side of the plane $X_1=0$.
Its endpoints correspond to $c=\lambda_1(x)$.
Two shortest geodesics lead to each interior point of the arc.
They correspond to the same root of $S'=0$, since they differ only
in the order in which they visit the endpoints of $B_1$.

\begin{figure}[htbp]
\centering
\begin{tikzpicture}
\begin{scope}[x=1mm,y=1mm,line cap=round,line join=round]
\foreach \xc in {10.902,37.706}{
\begin{scope}[shift={(\xc,28.15)}]
\draw[line width=.235pt] (-2.950,24.578) -- (-3.117,24.518) -- (-3.287,24.389) -- (-3.449,24.192) -- (-3.577,23.978) --
  (-3.697,23.719) -- (-3.833,23.347) -- (-4.054,22.501) -- (-4.237,21.448) -- (-4.382,20.197) --
  (-4.486,18.761) -- (-4.553,16.997) -- (-4.570,15.216) -- (-4.545,13.295) -- (-4.470,11.060) --
  (-4.359,8.905) -- (-4.207,6.668) -- (-4.016,4.369) -- (-3.766,1.816) -- (-3.501,-0.543) --
  (-3.203,-2.896) -- (-2.876,-5.223) -- (-2.489,-7.705) -- (-2.110,-9.908) -- (-1.675,-12.205) --
  (-1.260,-14.195) -- (-0.833,-16.053) -- (-0.398,-17.764) -- (0.080,-19.444) -- (0.517,-20.796) --
  (0.950,-21.958) -- (1.374,-22.917) -- (1.786,-23.665) -- (2.003,-23.981) -- (2.216,-24.232) --
  (2.388,-24.390) -- (2.589,-24.519) -- (2.782,-24.580) -- (2.950,-24.578);
\draw[line width=.235pt] (9.898,1.776) -- (9.879,2.943) -- (9.813,4.264) -- (9.716,5.403) -- (9.582,6.521) --
  (9.413,7.615) -- (9.209,8.681) -- (8.970,9.714) -- (8.685,10.755);
\draw[line width=.235pt] (-8.685,-10.755) -- (-8.254,-12.066) -- (-7.800,-13.207) -- (-7.526,-13.806) -- (-7.239,-14.378) --
  (-6.687,-15.339) -- (-6.362,-15.833) -- (-6.025,-16.296) -- (-5.391,-17.051) -- (-5.023,-17.426) --
  (-4.723,-17.701) -- (-4.339,-18.016) -- (-3.947,-18.296) -- (-3.547,-18.541) -- (-3.141,-18.751) --
  (-2.728,-18.925) -- (-2.394,-19.038) -- (-1.973,-19.147) -- (-1.634,-19.208) -- (-1.206,-19.252) --
  (-0.777,-19.258) -- (-0.345,-19.228) -- (0.086,-19.162) -- (0.432,-19.082) -- (0.863,-18.950) --
  (1.206,-18.819) -- (1.634,-18.622) -- (2.058,-18.390) -- (2.478,-18.123) -- (2.811,-17.884) --
  (3.222,-17.555) -- (3.628,-17.193) -- (4.026,-16.798) -- (4.416,-16.371) -- (4.799,-15.913) --
  (5.463,-15.012) -- (6.094,-14.019) -- (6.687,-12.940) -- (7.239,-11.781) -- (7.800,-10.408) --
  (8.254,-9.104) -- (8.698,-7.590) -- (9.042,-6.178) -- (9.359,-4.565) -- (9.604,-2.917) --
  (9.762,-1.414) -- (9.867,0.266) -- (9.898,1.776);
\draw[line width=.235pt] (9.898,1.776) -- (10.123,0.968) -- (10.351,0.023) -- (10.516,-0.788) -- (10.652,-1.596) --
  (10.759,-2.400) -- (10.836,-3.197) -- (10.884,-3.986) -- (10.902,-4.837);
\draw[line width=.235pt] (-10.902,4.837) -- (-10.865,6.030) -- (-10.746,7.250) -- (-10.568,8.301) -- (-10.295,9.409) --
  (-10.128,9.937) -- (-9.943,10.445) -- (-9.738,10.934) -- (-9.515,11.402) -- (-9.068,12.189) --
  (-8.796,12.594) -- (-8.506,12.975) -- (-8.201,13.332) -- (-7.880,13.663) -- (-7.544,13.968) --
  (-7.193,14.246) -- (-6.829,14.497) -- (-6.528,14.679) -- (-6.141,14.880) -- (-5.742,15.053) --
  (-5.415,15.171) -- (-4.998,15.292) -- (-4.570,15.384) -- (-4.134,15.447) -- (-3.690,15.480) --
  (-3.239,15.484) -- (-2.782,15.459) -- (-2.320,15.404) -- (-1.853,15.319) -- (-1.382,15.206) --
  (-0.530,14.929) -- (-0.054,14.735) -- (0.421,14.513) -- (1.275,14.045) -- (2.214,13.423) --
  (3.136,12.699) -- (3.945,11.964) -- (4.816,11.062) -- (5.650,10.075) -- (6.364,9.121) --
  (7.111,7.996) -- (7.804,6.809) -- (8.378,5.697) -- (8.954,4.420) -- (9.462,3.110) --
  (9.898,1.776);
\draw[line width=.5pt] (10.902,-4.837) -- (10.882,-3.352) -- (10.821,-1.855) -- (10.719,-0.351) -- (10.578,1.154) --
  (10.397,2.655) -- (10.178,4.146) -- (9.920,5.622) -- (9.626,7.077) -- (9.295,8.505) --
  (8.930,9.902) -- (8.532,11.261) -- (8.102,12.579) -- (7.573,14.027) -- (7.080,15.238) --
  (6.561,16.393) -- (6.017,17.486) -- (5.451,18.514) -- (4.864,19.473) -- (4.260,20.359) --
  (3.639,21.170) -- (3.005,21.901) -- (2.267,22.637) -- (1.611,23.190) -- (0.950,23.657) --
  (0.571,23.885) -- (0.190,24.083) -- (-0.476,24.359) -- (-1.140,24.544) -- (-1.799,24.638) --
  (-2.452,24.639) -- (-3.096,24.549) -- (-3.729,24.367) -- (-4.347,24.095) -- (-4.693,23.899) --
  (-5.034,23.673) -- (-5.368,23.419) -- (-5.696,23.136) -- (-6.017,22.825) -- (-6.331,22.487) --
  (-6.861,21.828) -- (-7.435,20.976) -- (-7.908,20.147) -- (-8.351,19.242) -- (-8.820,18.120) --
  (-9.245,16.910) -- (-9.626,15.618) -- (-9.959,14.250) -- (-10.212,12.995) -- (-10.426,11.692) --
  (-10.623,10.150) -- (-10.768,8.558) -- (-10.860,6.925) -- (-10.898,5.468) -- (-10.892,3.778) --
  (-10.842,2.284) -- (-10.736,0.566) -- (-10.578,-1.154) -- (-10.368,-2.869) -- (-10.108,-4.570) --
  (-9.840,-6.040) -- (-9.489,-7.693) -- (-9.091,-9.307) -- (-8.707,-10.684) -- (-8.228,-12.207) --
  (-7.709,-13.671) -- (-7.152,-15.069) -- (-6.561,-16.393) -- (-6.017,-17.486) -- (-5.368,-18.655) --
  (-4.693,-19.734) -- (-3.996,-20.716) -- (-3.369,-21.493) -- (-2.730,-22.190) -- (-1.987,-22.885) --
  (-1.234,-23.468) -- (-0.855,-23.717) -- (-0.476,-23.937) -- (0.190,-24.252) -- (0.571,-24.391) --
  (0.950,-24.500) -- (1.329,-24.580) -- (1.705,-24.630) -- (2.080,-24.650) -- (2.452,-24.639) --
  (2.822,-24.599) -- (3.187,-24.529) -- (3.549,-24.429) -- (3.907,-24.299) -- (4.521,-24.000) --
  (4.864,-23.789) -- (5.202,-23.550) -- (5.533,-23.281) -- (5.858,-22.984) -- (6.408,-22.398) --
  (7.008,-21.625) -- (7.504,-20.862) -- (8.038,-19.896) -- (8.532,-18.832) -- (8.930,-17.826) --
  (9.345,-16.595) -- (9.714,-15.283) -- (10.035,-13.897) -- (10.308,-12.443) -- (10.505,-11.120) --
  (10.683,-9.559) -- (10.809,-7.950) -- (10.875,-6.511) -- (10.902,-4.837);
\end{scope}}
\begin{scope}[shift={(10.902,28.15)}]
\draw[line width=1.05pt] (-8.058,-8.394) -- (-8.291,-7.121) -- (-8.483,-5.842) -- (-8.635,-4.559) -- (-8.747,-3.273) --
  (-8.818,-1.987) -- (-8.848,-0.700) -- (-8.837,0.544) -- (-8.784,1.784) -- (-8.688,3.019) --
  (-8.552,4.206) -- (-8.379,5.344) -- (-8.162,6.469) -- (-7.909,7.540) -- (-7.611,8.592) --
  (-7.280,9.584) -- (-6.918,10.512) -- (-6.515,11.408) -- (-6.088,12.234) -- (-5.627,13.019) --
  (-5.114,13.785) -- (-4.574,14.495) -- (-3.994,15.169) -- (-3.360,15.818) -- (-2.706,16.412) --
  (-1.978,16.996) -- (-1.196,17.546) -- (-0.381,18.048) -- (0.448,18.488) -- (1.300,18.873) --
  (2.133,19.180) -- (2.911,19.397) -- (3.615,19.518);
\fill (-8.058,-8.394) circle[radius=1.8pt];
\node[inner sep=0pt,font=\small] at (-5.658,-8.244) {$x$};
\fill (3.615,19.518) circle[radius=1.8pt];
\node[inner sep=0pt,font=\small] at (8.265,22.218) {$y^{(1)}$};
\end{scope}
\begin{scope}[shift={(37.706,28.15)}]
\draw[line width=1.05pt,dash pattern=on 3.2pt off 2.2pt] (8.058,-17.336) -- (8.044,-16.536) -- (7.982,-15.696) -- (7.872,-14.849) -- (7.711,-13.966) --
  (7.504,-13.079) -- (7.251,-12.189) -- (6.954,-11.297) -- (6.624,-10.434) -- (6.251,-9.573) --
  (5.836,-8.714) -- (5.378,-7.859) -- (4.891,-7.039) -- (4.381,-6.255) -- (3.827,-5.479) --
  (3.250,-4.742) -- (2.653,-4.045) -- (2.118,-3.471) -- (1.549,-2.909) -- (0.976,-2.389) --
  (0.372,-1.886) -- (-0.232,-1.428) -- (-0.829,-1.015) -- (-1.448,-0.626) -- (-2.118,-0.245) --
  (-3.227,0.299) -- (-4.406,0.783) -- (-5.688,1.229) -- (-8.596,2.145) -- (-9.313,2.412) --
  (-9.881,2.669);
\fill (8.058,-17.336) circle[radius=1.8pt];
\node[inner sep=0pt,font=\small] at (5.908,-17.736) {$x$};
\fill (-9.881,2.669) circle[radius=1.8pt];
\node[inner sep=0pt,font=\small] at (-7.231,5.869) {$y^{(2)}$};
\end{scope}
\end{scope}
\begin{axis}[yticklabel style={/pgf/number format/use period},at={(67.6mm,3.5mm)},width=96mm,height=65mm,xmin=-.75,xmax=2.7,ymin=-1.3,ymax=1.5,ytick={-1,-.5,0,.5,1},
  xtick={-0.61548,0,1.57080,2.52611},xticklabels={$-\chi_0$,$0$,$\pi/2$,$\pi-\chi_0$},xlabel={$\chi$},ylabel={$S'$}]
\draw (axis cs:-.75,0)--(axis cs:2.7,0);
\draw[dotted,line width=.5pt] (axis cs:0,-1.3)--(axis cs:0,1.5) (axis cs:1.57080,-1.3)--(axis cs:1.57080,1.5);
\addplot[no marks] coordinates {
(-0.614,1.640)(-0.610,1.313)(-0.601,1.068)(-0.591,0.937)(-0.579,0.833)(-0.567,0.759)(-0.543,0.656)(-0.506,0.554)(-0.482,0.505)
(-0.458,0.464)(-0.434,0.429)(-0.397,0.385)(-0.336,0.328)(-0.252,0.267)(-0.155,0.213)(-0.009,0.145)(0.221,0.048)(0.403,-0.024)
(1.107,-0.277)(1.859,-0.569)(1.968,-0.615)(2.053,-0.654)(2.126,-0.694)(2.199,-0.740)(2.247,-0.778)(2.284,-0.810)(2.344,-0.878)
(2.381,-0.932)(2.405,-0.976)(2.441,-1.063)(2.465,-1.147)(2.490,-1.275)(2.506,-1.427)(2.518,-1.671)};
\addplot[no marks,dashed] coordinates {
(-0.612,-1.679)(-0.608,-1.433)(-0.595,-1.186)(-0.579,-1.030)(-0.555,-0.896)(-0.518,-0.772)(-0.482,-0.687)(-0.458,-0.642)(-0.421,-0.586)
(-0.385,-0.538)(-0.349,-0.497)(-0.264,-0.419)(-0.167,-0.348)(-0.070,-0.292)(0.040,-0.243)(0.137,-0.209)(0.246,-0.180)(0.695,-0.084)
(0.901,-0.034)(1.083,0.016)(1.265,0.074)(1.580,0.189)(1.859,0.305)(1.956,0.351)(2.041,0.395)(2.114,0.439)(2.174,0.481)
(2.223,0.520)(2.271,0.565)(2.308,0.605)(2.344,0.652)(2.381,0.710)(2.405,0.757)(2.429,0.815)(2.453,0.889)(2.478,0.993)
(2.490,1.067)(2.502,1.172)(2.515,1.385)(2.522,1.630)};
\addplot[only marks,mark=*] coordinates {(0.34123,0)(1.02704,0)};
\node[font=\small] at (axis cs:-.33,1.33) {left};
\node[font=\small] at (axis cs:.785,1.33) {middle branch};
\node[font=\small] at (axis cs:2.12,1.33) {right};
\node[font=\small] at (axis cs:1.02,-.45) {$y^{(1)}$};
\node[font=\small] at (axis cs:1.30,.36) {$y^{(2)}$};
\end{axis}
\end{tikzpicture}%
\caption{The inverse problem on the ellipsoid with semiaxes $1,2,3$.
The two views on the left show the shortest geodesics from $x$ to
$y^{(1)}$ (solid curve) and $y^{(2)}$ (dashed curve) in full.
Thin lines trace the intersections of the ellipsoid with the coordinate planes.
The right panel uses the same line styles for the corresponding graphs
of $S'(c(\chi))$, with $c(\chi)$ given by~\eqref{chi}.
Vertical dotted lines separate the three branches.
Each curve crosses the $\chi$-axis at a single point, marked by a dot
on the middle branch.
The elliptic coordinates of $x$, $y^{(1)}$, and $y^{(2)}$ are
$(3,\,6)$, $(2.5,\,7.6)$, and $(2.6,\,8.4)$, respectively.
The corresponding signs of the Cartesian coordinates are
$(-,-,-)$, $(+,-,+)$, and $(+,+,-)$.}
\label{fig:inverse}
\end{figure}
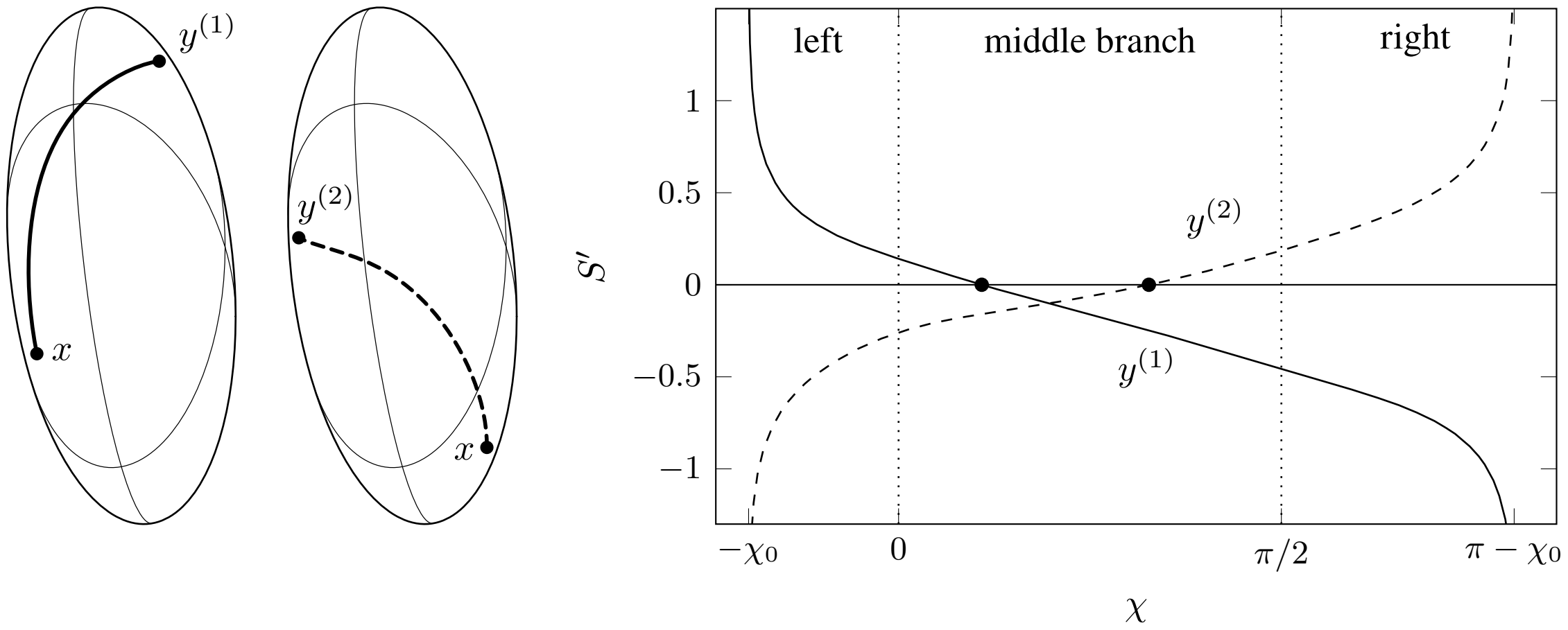

We solve $S'(c(\chi))=0$ by Newton's method, using the monotonicity of
$S'$ to narrow the search interval. Karney's method~\cite[Section~10]{karney2026}
adjusts the initial azimuth. Here we know both endpoints of each path
in advance, so there is no need to invert the integrals.

We compute $S''$ together with $S'$ (Section~\ref{sec:algorithm}),
so we also obtain the reduced length directly at the root.
By~\eqref{braun} and~\eqref{chi}, for $\psi(x)\psi(y)\ne0$ we have
\[
 |m|=2\sqrt{(c-\lambda_1(y))(\lambda^*-c)}
       \left|\frac{\dif S'}{\dif\chi}\right|.
\]
If $S''$ is bounded near the root, then, since $S'(c)=0$ there, an error
$\Delta c$ produces an error of order $(\Delta c)^2$ in the length.
We find the angles at both ends of the arc from~\eqref{angle}, taking
into account whether each coordinate is increasing or decreasing.
Finding the intermediate points now reduces to the direct problem.

We treat points in the coordinate planes as limiting cases.
If both points lie in the same coordinate plane, the shortest geodesic
may be an arc of the plane section itself, which is also a geodesic
by symmetry. For an arc starting at an umbilic, we know in advance that
$c=D_2$, and the length of the arc is $S(D_2)$.

\section{Numerical results}\label{sec:experiments}

\subsection{Implementation}\label{sec:algorithm}

Let $a_i=\sqrt{D_i}$.
For each geodesic we compute the constant $c$, the period matrix, the frequencies, the initial phase, and the series coefficients once.
For each arc length $s$ we then need only solve~\eqref{root} and evaluate the position and velocity.
The inverse problem requires no theta functions.

Suppose that the starting point lies close to the plane $X_1=0$.
By~\eqref{cart}, the difference $\lambda_1-D_1$ is of order $x_1^2$.
If we first compute $\lambda_1$ from~\eqref{roots} and then subtract $D_1$, the result may be zero.
Yet this difference determines one of the integration limits in the calculation of the initial phase.

We therefore compute the differences directly. Equations~\eqref{roots} and~\eqref{cart} give
\[
\begin{aligned}
 (\lambda_1-D_2)+(\lambda_2-D_2)
 &= (D_3-D_2)\Big(\frac{x_1^2}{D_1}+\frac{x_2^2}{D_2}\Big)
  -(D_2-D_1)\Big(\frac{x_2^2}{D_2}+\frac{x_3^2}{D_3}\Big),\\
 (\lambda_1-D_2)(\lambda_2-D_2)
 &=-(D_2-D_1)(D_3-D_2)\frac{x_2^2}{D_2}.
\end{aligned}
\]
We compute the root of larger absolute value without subtracting nearly equal numbers and recover the other root from their product.
We obtain the remaining differences $\lambda_j-D_i$ from~\eqref{cart}.
Away from the coordinate planes, $|c-\lambda_j|=w_j^2/(\lambda_j\prod_i|\lambda_j-D_i|)$.
We find the distance between any two nonadjacent roots of $R$ by summing the intervening gaps.

To evaluate the integrals, we use the substitution
\begin{equation}\label{quad}
 \lambda=\frac{l_1+l_2t^2}{1+t^2},\qquad
 \frac{|\dd\lambda|}{\sqrt{|R(\lambda)|}}
 =2\sqrt{\frac{1+t^2}{\prod_{i=1}^3(q_{1i}+q_{2i}t^2)}}\,\dd t .
\end{equation}
Here $l_1$ and $l_2$ are adjacent roots of $R$, and $q_{1i}$ and $q_{2i}$ are their respective distances to the other three roots.
We integrate from each endpoint to the midpoint and add the two results, so that $0\le t\le1$ in each half.
When two roots approach each other, one of the $q_{1i}$ becomes small and the integrand varies rapidly near zero.
We repeatedly bisect the subinterval adjacent to zero until its length is less than $\min_i\sqrt{q_{1i}/q_{2i}}$.
We use 16-point Gaussian quadrature on each subinterval and compensated summation to reduce roundoff error.

We use the same quadrature nodes for the integrals in $S$, $S'$, and $S''$.
If $l_1=c$, the substitution~\eqref{quad} removes the singularity in the derivative of the integrand with respect to $c$.
We account separately for the variation of the integration limits.
When the values of $\lambda_j$ at $x$ and $y$ are close, we express the length of the integration interval in $t$ in terms of the previously computed difference between these values.

On the middle branch, if $x_2$ and $y_2$ have opposite signs, both integrals in~\eqref{daction} grow without bound as $c\to D_2$.
To compute their difference, we use~\eqref{split2} with the last expression for $\Phi$ in~\eqref{full}.
All terms in this expression have the same sign and remain finite at $c=D_2$.
We switch to~\eqref{split2} when the sum of the absolute values of its terms is several times smaller than the corresponding sum in~\eqref{daction}.
We always compute the length $S$ along the original paths.
We measure the angle $\chi$ in~\eqref{chi} from the nearest of the four values $-\chi_0$, $0$, $\pi/2$, and $\pi-\chi_0$.
This preserves the small differences $c-\lambda_1(x)$, $\lambda_*-c$, and $c-D_2$.

To obtain the reduced length from~\eqref{braun}, we recompute $S''$ at the root.
If neither path reaches $\lambda_j=c$, we differentiate~\eqref{daction}.
Otherwise, we differentiate~\eqref{split2} and use the last expression in~\eqref{fullder} for $\Phi'$.
The proof of Theorem~\ref{th:inverse} shows that in either case all terms in the chosen expression have the same sign.

In the direct problem, we switch to the dual series~\eqref{poisson} if the smallest eigenvalue of $Y^{-1}$ exceeds five times the smallest eigenvalue of $Y$.
We choose the summation limits to include terms down to $2^{-79}$ times the magnitude of the largest term.
We reduce the product $\omega s$ modulo two with a single rounding operation.
We store each component of the phase as an integer multiple of one half plus a small remainder.

We solve~\eqref{root} by Newton's method, starting at $\gamma=0$.
At each step we use the sign of $G_s(\gamma)$ to update the interval containing the root.
If the next iterate falls outside this interval or the step sizes decrease too slowly, we take the midpoint instead.
Once $|\rho|\le24\cdot2^{-52}a_3$, where $\rho=G_s(\gamma)$, we apply the shifts~\eqref{shift}.
We subtract $\rho X''$ from the velocity using~\eqref{ode}, project the result onto the tangent plane, and normalize it.

\subsection{The direct problem}\label{sec:direct}

We measure the errors in position, velocity, and reduced length by
\[
 E_x=\frac{\Norm{\widehat X-X}}{a_3},\qquad
 E_v=\Norm{\widehat v-X'},\qquad
 E_m=\frac{|\widehat m-m|}{a_3}.
\]
Here $\widehat X$, $\widehat v$, and $\widehat m$ are the values computed in double precision (a 53-bit significand).
We retain the signs of both quantities in $\widehat m-m$.
Scaling this difference by $|m|$ would be problematic because $m=0$ at a conjugate point.

For comparison, let us use Karney's method~\cite{karney2026} (\href{https://sourceforge.net/p/geographiclib/news/2026/12/geographiclib-28-released-2026-12-22/}{GeographicLib~2.8}) and integrate~\eqref{ode} by the Bulirsch--Stoer method, adapting both order and step size to a tolerance of $10^{-15}$.
For closed geodesics we also test a variant of the latter method with projection.
After each accepted step we move the point back onto the ellipsoid, project the velocity onto the tangent plane, and normalize it.

We specify the initial position and velocity in Cartesian coordinates.
Karney's program takes angular coordinates and an azimuth.
Karney orders the axes in reverse, so $(X_1,X_2,X_3)=(Z,Y,X)$.
We permute the velocity components in the same way.
For each program in Table~\ref{tab:direct}, we computed the reference solution from the rounded inputs supplied to that program.
For Cartesian inputs we projected the point radially from the center onto the ellipsoid, projected the velocity onto the tangent plane, and normalized it.
For angular inputs we normalized each sine--cosine pair.

For $s/a_3\le10^3$ we computed reference solutions by integrating~\eqref{ode} with Taylor series, representing each number as the sum of two double-precision numbers.
For closed geodesics and long arcs, we independently evaluated Jacobi's quadratures by separating out whole periods and applying Gaussian quadrature to the remainder.
We repeated these calculations at 128 and 256 bits of precision.
We used both approaches on 200 arcs with $10^2\le s/a_3<10^3$.
The positions differed by at most $\e{4.53}{-24}a_3$.

\emph{Closed geodesics.}
Let $D_1<c<D_2$ and $r=N_1/N_2$, where $N_1$ and $N_2$ are coprime.
Set $L=2(N_2I_{22}-N_1I_{12})$.
By~\eqref{freq}, $\omega L=-2(N_2,N_1)\tp$.
The series~\eqref{series} return to their initial values, and the arc length increases by $L$ according to~\eqref{arc}.
On the ellipsoid with semiaxes $1,2,3$ we chose the ratios $2:1$, $7:4$, $5:3$, and $3:2$.
On the ellipsoid with semiaxes $1$, $1.5$, and $2$ we chose $8:5$, $3:2$, $7:5$, and $4:3$.
For each of the eight geodesics we set $s=kL$ with $k=1,2,5,10,20,50,100$.

Rounding the initial data can destroy the closure condition.
For example, with the theta-function method the median distance from the endpoint to the starting point in units of $a_3$ was $\e{1.55}{-14}$, whereas the median $E_x$ over the same 56 arcs was $\e{1.14}{-14}$.

Without projection, the Bulirsch--Stoer method gave $E_x\le10^{-8}$ for only 43 of the 56 arcs.
Restricting the comparison to these 43 arcs would also lower the median $E_x$ for the theta-function method to $\e{5.63}{-15}$.
Table~\ref{tab:direct} includes every result returned by each method.

\begin{table}[htbp]
\centering
\caption{The direct problem. Of the $n$ test arcs, $k$ yielded a result with $E_x\le10^{-8}$. Medians and maxima include all results returned, even those above the threshold.}
\label{tab:direct}
\small\renewcommand{\arraystretch}{1.13}
\setlength{\tabcolsep}{4.5pt}
\begin{tabular}{@{}llrrrr@{}}
\toprule
Arcs & Method & $k/n$ & Median $E_x$ & Max.\ $E_x$ & Median $E_v$\\
\midrule
Returns & Theta functions & 56/56 & $\e{1.14}{-14}$ & $\e{3.73}{-13}$ & $\e{1.52}{-14}$\\
 & Karney & 56/56 & $\e{1.97}{-14}$ & $\e{5.35}{-13}$ & $\e{1.80}{-14}$\\
 & Bulirsch--Stoer & 43/56 & $\e{6.43}{-11}$ & $\e{6.06}{-7}$ & $\e{1.02}{-10}$\\
 & with projection & 56/56 & $\e{2.68}{-13}$ & $\e{1.02}{-10}$ & $\e{3.42}{-13}$\\
\midrule
Main set & Theta functions & 1600/1600 & $\e{2.21}{-16}$ & $\e{3.09}{-14}$ & $\e{3.09}{-16}$\\
 & Karney & 1600/1600 & $\e{3.66}{-16}$ & $\e{4.55}{-14}$ & $\e{4.81}{-16}$\\
 & Bulirsch--Stoer & 1600/1600 & $\e{6.14}{-16}$ & $\e{3.09}{-10}$ & $\e{1.05}{-15}$\\
\midrule
Long arcs & Theta functions & 800/800 & $\e{7.72}{-13}$ & $\e{2.13}{-10}$ & $\e{1.10}{-12}$\\
 & Karney & 691/800 & $\e{7.99}{-13}$ & $\e{9.33}{-10}$ & $\e{9.25}{-13}$\\
\midrule
$c$ near $D_2$ & Theta functions & 4200/4200 & $\e{1.17}{-15}$ & $\e{4.25}{-10}$ & $\e{1.35}{-15}$\\
 & Karney & 4200/4200 & $\e{1.56}{-15}$ & $\e{3.26}{-10}$ & $\e{1.78}{-15}$\\
 & Bulirsch--Stoer & 4196/4200 & $\e{5.32}{-16}$ & $\e{2.21}{-8}$ & $\e{8.72}{-16}$\\
\bottomrule
\end{tabular}
\end{table}

\emph{Nonclosed geodesics.}
For the main test set, let us choose ten ellipsoids. Set $a_1=1$ and take $(a_2,a_3)$ to be one of the pairs
\[
\begin{gathered}
 (1.001,\,1.003),\quad (1.05,\,1.1),\quad (1.2,\,1.5),
 \quad (1.5,\,2),\quad (1.01,\,2),\\
 (1.99,\,2),\quad (2,\,3),\quad (1.4,\,4),\quad (3.8,\,4),
 \quad (2.5,\,6).
\end{gathered}
\]
On each ellipsoid we selected ten geodesics from each family.
For each geodesic we chose one arc length in each of eight intervals of equal logarithmic width from $10^{-2}a_3$ to $10^2a_3$.
The main test set thus comprised 200 geodesics and 1600 arcs.

The theta-function method gave a smaller position error than Karney's method on 1022 of the 1600 arcs.
For both methods, the median $E_x$ was of the order of roundoff error.
Using a common reference solution based on the unrounded inputs gave respective medians of $\e{2.27}{-16}$ and $\e{3.85}{-16}$.

For each of the same 200 geodesics we chose four additional arc lengths, one in each interval $10^j\le s/a_3<10^{j+1}$, $j=2,3,4,5$.
In the first interval Karney's program returned a result for every arc.
In the other three intervals it reached the limit of 300 iterations and stopped on 1, 36, and 72 arcs, respectively.
On the 691 arcs for which both methods returned a result, the median $E_x$ was $\e{4.61}{-13}$ for the theta-function method and $\e{7.99}{-13}$ for Karney's method.
On the remaining 109 arcs, the median $E_x$ for the theta-function method was $\e{1.51}{-11}$.
Excluding these arcs has a substantial effect on the comparison.

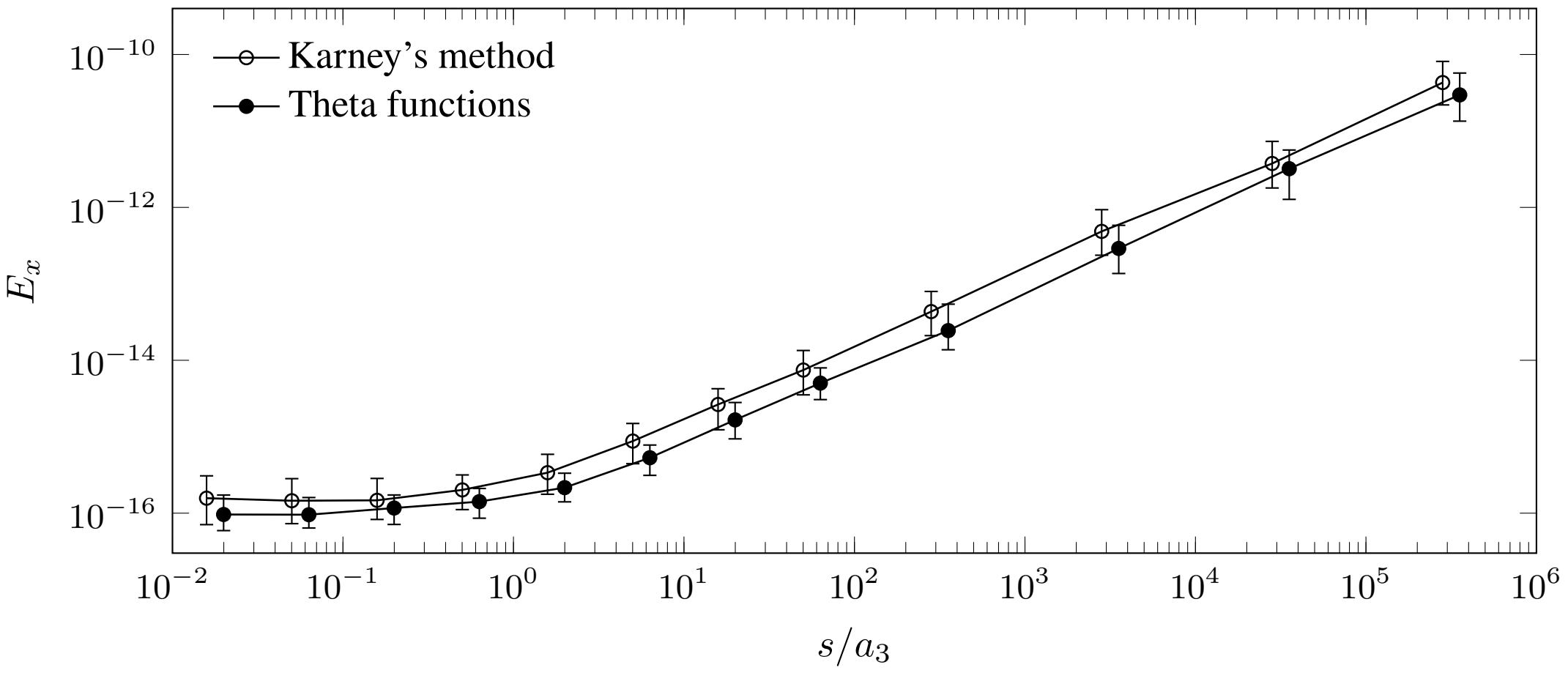
\begin{figure}[htbp]
\centering
\ifdefined\JacobiReplot
\begin{tikzpicture}
\begin{axis}[width=139mm,height=65mm,xmode=log,ymode=log,
 xmin=1e-2,xmax=1e6,ymin=3e-17,ymax=4e-10,
 xtick={1e-2,1e-1,1,1e1,1e2,1e3,1e4,1e5,1e6},
 ytick={1e-16,1e-14,1e-12,1e-10},
 xlabel={$s/a_3$},ylabel={$E_x$},legend pos=north west,
 legend style={at={(.02,.97)},anchor=north west},minor tick num=0]
\addplot[mark=o,error bars/.cd,y dir=both,y explicit] coordinates {
(0.0158489,1.57017e-16) += (0,1.50681e-16) -= (0,8.62488e-17)
(0.0501187,1.45409e-16) += (0,1.37326e-16) -= (0,7.25255e-17)
(0.158489,1.4721e-16) += (0,1.3735e-16) -= (0,6.45141e-17)
(0.501187,2.0146e-16) += (0,1.14785e-16) -= (0,9.01597e-17)
(1.58489,3.38504e-16) += (0,2.49865e-16) -= (0,1.61808e-16)
(5.01187,8.76666e-16) += (0,6.13441e-16) -= (0,4.33193e-16)
(15.8489,2.64092e-15) += (0,1.60229e-15) -= (0,1.40859e-15)
(50.1187,7.45059e-15) += (0,5.97116e-15) -= (0,3.92395e-15)
(281.838,4.33467e-14) += (0,3.612e-14) -= (0,2.23434e-14)
(2818.38,4.85313e-13) += (0,4.48092e-13) -= (0,2.48636e-13)
(28183.8,3.75262e-12) += (0,3.54547e-12) -= (0,1.95866e-12)
(281838,4.29616e-11) += (0,3.8242e-11) -= (0,2.10655e-11)
};
\addplot[mark=*,error bars/.cd,y dir=both,y explicit] coordinates {
(0.0199526,9.60644e-17) += (0,7.65432e-17) -= (0,3.6958e-17)
(0.0630957,9.54598e-17) += (0,6.45905e-17) -= (0,3.15554e-17)
(0.199526,1.16725e-16) += (0,5.61707e-17) -= (0,4.55833e-17)
(0.630957,1.41586e-16) += (0,6.87247e-17) -= (0,5.57164e-17)
(1.99526,2.15716e-16) += (0,1.17301e-16) -= (0,7.51931e-17)
(6.30957,5.31114e-16) += (0,2.46954e-16) -= (0,2.18955e-16)
(19.9526,1.65992e-15) += (0,1.1422e-15) -= (0,7.23221e-16)
(63.0957,5.02767e-15) += (0,2.91868e-15) -= (0,1.96878e-15)
(354.813,2.44494e-14) += (0,2.97187e-14) -= (0,1.07272e-14)
(3548.13,2.90386e-13) += (0,2.92166e-13) -= (0,1.5384e-13)
(35481.3,3.2096e-12) += (0,2.42108e-12) -= (0,1.93671e-12)
(354813,2.96196e-11) += (0,2.75851e-11) -= (0,1.61844e-11)
};
\legend{Karney's method,Theta functions}
\end{axis}
\end{tikzpicture}%
\else
\begingroup
\setlength{\unitlength}{1pt}%
\begin{picture}(401,171)
\footnotesize\linethickness{.45pt}%
\def\JChollow{\put(0,0){\color{white}\circle*{3.4}}\put(0,0){\circle{3.4}}}%
\def\JCpoint{\circle*{3.6}}%
\def\JCbar#1#2#3{\Line(#1,#2)(#1,#3)%
  \put(#1,#2){\Line(-1.9,0)(1.9,0)}\put(#1,#3){\Line(-1.9,0)(1.9,0)}}%
\put(44,28){\framebox(347,140){}}
\Line(44,28)(44,31)\Line(44,168)(44,165)
\put(44,24.9){\makebox(0,0)[t]{$10^{-2}$}}
\Line(87.375,28)(87.375,31)\Line(87.375,168)(87.375,165)
\put(87.375,24.9){\makebox(0,0)[t]{$10^{-1}$}}
\Line(130.75,28)(130.75,31)\Line(130.75,168)(130.75,165)
\put(130.75,24.9){\makebox(0,0)[t]{$10^{0}$}}
\Line(174.125,28)(174.125,31)\Line(174.125,168)(174.125,165)
\put(174.125,24.9){\makebox(0,0)[t]{$10^{1}$}}
\Line(217.5,28)(217.5,31)\Line(217.5,168)(217.5,165)
\put(217.5,24.9){\makebox(0,0)[t]{$10^{2}$}}
\Line(260.875,28)(260.875,31)\Line(260.875,168)(260.875,165)
\put(260.875,24.9){\makebox(0,0)[t]{$10^{3}$}}
\Line(304.25,28)(304.25,31)\Line(304.25,168)(304.25,165)
\put(304.25,24.9){\makebox(0,0)[t]{$10^{4}$}}
\Line(347.625,28)(347.625,31)\Line(347.625,168)(347.625,165)
\put(347.625,24.9){\makebox(0,0)[t]{$10^{5}$}}
\Line(391,28)(391,31)\Line(391,168)(391,165)
\put(391,24.9){\makebox(0,0)[t]{$10^{6}$}}
\Line(44,38.274)(47,38.274)\Line(391,38.274)(388,38.274)
\put(40,38.274){\makebox(0,0)[r]{$10^{-16}$}}
\Line(44,77.573)(47,77.573)\Line(391,77.573)(388,77.573)
\put(40,77.573){\makebox(0,0)[r]{$10^{-14}$}}
\Line(44,116.871)(47,116.871)\Line(391,116.871)(388,116.871)
\put(40,116.871){\makebox(0,0)[r]{$10^{-12}$}}
\Line(44,156.17)(47,156.17)\Line(391,156.17)(388,156.17)
\put(40,156.17){\makebox(0,0)[r]{$10^{-10}$}}
\put(217.5,5){\makebox(0,0){\small $s/a_3$}}
\put(6,98){\makebox(0,0){\rotatebox{90}{\small $E_x$}}}
\Line(54,156)(70,156)\put(62,156){\JChollow}
\put(73,156){\makebox(0,0)[l]{\small Karney's method}}
\Line(54,143.5)(70,143.5)\put(62,143.5){\JCpoint}
\put(73,143.5){\makebox(0,0)[l]{\small Theta functions}}
\JCbar{52.675}{35.324}{47.866}
\JCbar{74.362}{35.575}{47.143}
\JCbar{96.05}{36.653}{47.198}
\JCbar{117.737}{39.188}{48.099}
\JCbar{139.425}{43.132}{53.397}
\JCbar{161.112}{50.985}{61.327}
\JCbar{182.8}{59.706}{70.257}
\JCbar{204.487}{68.679}{80.084}
\JCbar{237.019}{83.906}{95.261}
\JCbar{280.394}{104.574}{116.283}
\JCbar{323.769}{121.859}{133.833}
\JCbar{367.144}{143.209}{154.393}
\polyline(52.675,42.124)(74.362,41.469)(96.05,41.574)(117.737,44.251)(139.425,48.68)(161.112,56.8)(182.8,66.211)(204.487,75.061)(237.019,90.089)(280.394,110.702)(323.769,128.157)(367.144,148.96)
\put(52.675,42.124){\JChollow}
\put(74.362,41.469){\JChollow}
\put(96.05,41.574){\JChollow}
\put(117.737,44.251){\JChollow}
\put(139.425,48.68){\JChollow}
\put(161.112,56.8){\JChollow}
\put(182.8,66.211){\JChollow}
\put(204.487,75.061){\JChollow}
\put(237.019,90.089){\JChollow}
\put(280.394,110.702){\JChollow}
\put(323.769,128.157){\JChollow}
\put(367.144,148.96){\JChollow}
\JCbar{57.012}{33.787}{42.932}
\JCbar{78.7}{34.453}{42.288}
\JCbar{100.387}{35.369}{42.946}
\JCbar{122.075}{36.974}{44.618}
\JCbar{143.762}{41.177}{48.54}
\JCbar{165.45}{47.988}{55.782}
\JCbar{187.137}{57.365}{66.716}
\JCbar{208.825}{67.464}{75.611}
\JCbar{241.356}{80.273}{91.99}
\JCbar{284.731}{99.88}{112.26}
\JCbar{328.106}{118.93}{131.619}
\JCbar{371.481}{139.041}{151.404}
\polyline(57.012,37.932)(78.7,37.878)(100.387,39.594)(122.075,41.242)(143.762,44.835)(165.45,52.524)(187.137,62.248)(208.825,71.705)(241.356,85.202)(284.731,106.319)(328.106,126.823)(371.481,145.787)
\put(57.012,37.932){\JCpoint}
\put(78.7,37.878){\JCpoint}
\put(100.387,39.594){\JCpoint}
\put(122.075,41.242){\JCpoint}
\put(143.762,44.835){\JCpoint}
\put(165.45,52.524){\JCpoint}
\put(187.137,62.248){\JCpoint}
\put(208.825,71.705){\JCpoint}
\put(241.356,85.202){\JCpoint}
\put(284.731,106.319){\JCpoint}
\put(328.106,126.823){\JCpoint}
\put(371.481,145.787){\JCpoint}
\end{picture}%
\endgroup%
\fi
\caption{Position errors for the two methods on the same arcs. The first nine intervals contain 200 arcs each, and the last three contain 199, 164, and 128, respectively. Symbols mark the medians and bars span the first to third quartiles. The symbols are offset horizontally for clarity.}
\label{fig:open}
\end{figure}

In 91 of the 109 cases, replacing $s$ by at least one of the two adjacent floating-point numbers gave $E_x\le10^{-8}$ in Karney's program.
Table~\ref{tab:direct} and Figure~\ref{fig:open} include only the original calls.
For identical inputs, versions 2.7~\cite{geo} and 2.8 raised exceptions on exactly the same arcs.
Both raised 127 exceptions when we computed the angles from rounded Cartesian coordinates and rounded $s$ directly.
When we computed the angles at higher precision and obtained the length by multiplying the rounded values of $s/a_3$ and $a_3$, both raised 109 exceptions.

\emph{As $c$ approaches $D_2$.}
Take the ellipsoids with semiaxes $(1,2,3)$, $(1,\,1.001,\,1.003)$, $(1,\,1.01,\,2)$, and $(1,2,8)$. Define
\[
 \delta_c=
 \begin{cases}
 (D_2-c)/(D_2-D_1),& c<D_2,\\
 (c-D_2)/(D_3-D_2),& c>D_2.
 \end{cases}
\]
For each $\delta_c=10^{-2},10^{-4},\ldots,10^{-14}$ and each ellipsoid, choose 25 geodesics on each side of $D_2$ and set $s/a_3=0.1$, $1$, and $10$.
This gives 600 arcs for each $\delta_c$.
We specify $\delta_c$ before rounding the initial data.

The Bulirsch--Stoer method gave the lowest median $E_x$ in this test.
However, $E_x$ exceeded $10^{-8}$ in four cases with this method.
Both the theta-function method and Karney's method stayed within this threshold on all arcs.

\begin{figure}[htbp]
\centering
\ifdefined\JacobiReplot
\begin{tikzpicture}
\begin{axis}[width=74mm,height=59mm,xmode=log,ymode=log,x dir=reverse,
 xmin=1e-15,xmax=1e-1,ymin=1e-16,ymax=5e-13,xtick={1e-2,1e-5,1e-8,1e-11,1e-14},
 ytick={1e-16,1e-15,1e-14,1e-13},xlabel={$\delta_c$},ylabel={$E_x$},legend pos=north west]
\addplot[mark=o] coordinates {(1e-2,3.3393e-16) (1e-4,6.99055e-16) (1e-6,1.49416e-15) (1e-8,4.24151e-15) (1e-10,1.23507e-14) (1e-12,3.82592e-14) (1e-14,1.4032e-13)};
\addplot[mark=*] coordinates {(1e-2,5.44744e-16) (1e-4,8.51087e-16) (1e-6,1.03806e-15) (1e-8,1.18294e-15) (1e-10,1.54049e-15) (1e-12,2.00409e-15) (1e-14,2.35945e-15)};
\legend{Original series,Dual series}
\end{axis}
\begin{axis}[at={(78mm,0)},width=74mm,height=59mm,xmode=log,ymode=log,x dir=reverse,
 xmin=1e-15,xmax=1e-1,ymin=1e-16,ymax=1e-2,xtick={1e-2,1e-5,1e-8,1e-11,1e-14},
 ytick={1e-15,1e-12,1e-9,1e-6,1e-3},xlabel={$\delta_c$},legend pos=north west]
\addplot[mark=triangle*] coordinates {(1e-2,2.86426e-15) (1e-4,1.47131e-13) (1e-6,5.51328e-12) (1e-8,6.74794e-10) (1e-10,5.20596e-08) (1e-12,3.72736e-06) (1e-14,0.000316863)};
\addplot[mark=*] coordinates {(1e-2,3.38097e-16) (1e-4,6.72403e-16) (1e-6,9.52939e-16) (1e-8,1.35153e-15) (1e-10,1.97699e-15) (1e-12,2.32337e-15) (1e-14,2.63576e-15)};
\legend{$E_m$,$E_x$}
\end{axis}
\end{tikzpicture}%
\else
\begingroup
\setlength{\unitlength}{1pt}%
\begin{picture}(434,153)
\footnotesize\linethickness{.45pt}%
\def\JChollow{\put(0,0){\color{white}\circle*{3.4}}\put(0,0){\circle{3.4}}}%
\def\JCpoint{\circle*{3.6}}%
\def\JCtriangle{\polygon*(-2.15,-1.24)(2.15,-1.24)(0,2.48)}%
\put(44,28){\framebox(165,122){}}
\Line(55.786,28)(55.786,31)\Line(55.786,150)(55.786,147)
\put(55.786,24.9){\makebox(0,0)[t]{$10^{-2}$}}
\Line(91.143,28)(91.143,31)\Line(91.143,150)(91.143,147)
\put(91.143,24.9){\makebox(0,0)[t]{$10^{-5}$}}
\Line(126.5,28)(126.5,31)\Line(126.5,150)(126.5,147)
\put(126.5,24.9){\makebox(0,0)[t]{$10^{-8}$}}
\Line(161.857,28)(161.857,31)\Line(161.857,150)(161.857,147)
\put(161.857,24.9){\makebox(0,0)[t]{$10^{-11}$}}
\Line(197.214,28)(197.214,31)\Line(197.214,150)(197.214,147)
\put(197.214,24.9){\makebox(0,0)[t]{$10^{-14}$}}
\Line(44,28)(47,28)\Line(209,28)(206,28)
\put(40,28){\makebox(0,0)[r]{$10^{-16}$}}
\Line(44,60.982)(47,60.982)\Line(209,60.982)(206,60.982)
\put(40,60.982){\makebox(0,0)[r]{$10^{-15}$}}
\Line(44,93.964)(47,93.964)\Line(209,93.964)(206,93.964)
\put(40,93.964){\makebox(0,0)[r]{$10^{-14}$}}
\Line(44,126.946)(47,126.946)\Line(209,126.946)(206,126.946)
\put(40,126.946){\makebox(0,0)[r]{$10^{-13}$}}
\put(126.5,5){\makebox(0,0){\small $\delta_c$}}
\put(6,89){\makebox(0,0){\rotatebox{90}{\small $E_x$}}}
\Line(52,139)(68,139)\put(60,139){\JChollow}
\put(71,139){\makebox(0,0)[l]{\small Original series}}
\Line(52,126.5)(68,126.5)\put(60,126.5){\JCpoint}
\put(71,126.5){\makebox(0,0)[l]{\small Dual series}}
\polyline(55.786,45.271)(79.357,55.854)(102.929,66.734)(126.5,81.679)(150.071,96.988)(173.643,113.184)(197.214,131.799)
\put(55.786,45.271){\JChollow}
\put(79.357,55.854){\JChollow}
\put(102.929,66.734){\JChollow}
\put(126.5,81.679){\JChollow}
\put(150.071,96.988){\JChollow}
\put(173.643,113.184){\JChollow}
\put(197.214,131.799){\JChollow}
\polyline(55.786,52.281)(79.357,58.673)(102.929,61.517)(126.5,63.389)(150.071,67.172)(173.643,70.94)(197.214,73.278)
\put(55.786,52.281){\JCpoint}
\put(79.357,58.673){\JCpoint}
\put(102.929,61.517){\JCpoint}
\put(126.5,63.389){\JCpoint}
\put(150.071,67.172){\JCpoint}
\put(173.643,70.94){\JCpoint}
\put(197.214,73.278){\JCpoint}
\put(263,28){\framebox(165,122){}}
\Line(274.786,28)(274.786,31)\Line(274.786,150)(274.786,147)
\put(274.786,24.9){\makebox(0,0)[t]{$10^{-2}$}}
\Line(310.143,28)(310.143,31)\Line(310.143,150)(310.143,147)
\put(310.143,24.9){\makebox(0,0)[t]{$10^{-5}$}}
\Line(345.5,28)(345.5,31)\Line(345.5,150)(345.5,147)
\put(345.5,24.9){\makebox(0,0)[t]{$10^{-8}$}}
\Line(380.857,28)(380.857,31)\Line(380.857,150)(380.857,147)
\put(380.857,24.9){\makebox(0,0)[t]{$10^{-11}$}}
\Line(416.214,28)(416.214,31)\Line(416.214,150)(416.214,147)
\put(416.214,24.9){\makebox(0,0)[t]{$10^{-14}$}}
\Line(263,36.714)(266,36.714)\Line(428,36.714)(425,36.714)
\put(259,36.714){\makebox(0,0)[r]{$10^{-15}$}}
\Line(263,62.857)(266,62.857)\Line(428,62.857)(425,62.857)
\put(259,62.857){\makebox(0,0)[r]{$10^{-12}$}}
\Line(263,89)(266,89)\Line(428,89)(425,89)
\put(259,89){\makebox(0,0)[r]{$10^{-9}$}}
\Line(263,115.143)(266,115.143)\Line(428,115.143)(425,115.143)
\put(259,115.143){\makebox(0,0)[r]{$10^{-6}$}}
\Line(263,141.286)(266,141.286)\Line(428,141.286)(425,141.286)
\put(259,141.286){\makebox(0,0)[r]{$10^{-3}$}}
\put(345.5,5){\makebox(0,0){\small $\delta_c$}}
\Line(271,139)(287,139)\put(279,139){\JCtriangle}
\put(290,139){\makebox(0,0)[l]{\small $E_m$}}
\Line(271,126.5)(287,126.5)\put(279,126.5){\JCpoint}
\put(290,126.5){\makebox(0,0)[l]{\small $E_x$}}
\polyline(274.786,40.697)(298.357,55.604)(321.929,69.318)(345.5,87.511)(369.071,103.958)(392.643,120.122)(416.214,136.936)
\put(274.786,40.697){\JCtriangle}
\put(298.357,55.604){\JCtriangle}
\put(321.929,69.318){\JCtriangle}
\put(345.5,87.511){\JCtriangle}
\put(369.071,103.958){\JCtriangle}
\put(392.643,120.122){\JCtriangle}
\put(416.214,136.936){\JCtriangle}
\polyline(274.786,32.61)(298.357,35.212)(321.929,36.532)(345.5,37.854)(369.071,39.294)(392.643,39.905)(416.214,40.382)
\put(274.786,32.61){\JCpoint}
\put(298.357,35.212){\JCpoint}
\put(321.929,36.532){\JCpoint}
\put(345.5,37.854){\JCpoint}
\put(369.071,39.294){\JCpoint}
\put(392.643,39.905){\JCpoint}
\put(416.214,40.382){\JCpoint}
\end{picture}%
\endgroup%
\fi
\caption{Errors as $c$ approaches $D_2$. The left panel shows the median $E_x$ for arcs on which both series met the residual tolerance (600 arcs for each of the first five values of $\delta_c$, then 589 and 536). The right panel shows the median errors in position and reduced length with automatic series selection, using all 600 arcs for each $\delta_c$.}
\label{fig:boundary}
\end{figure}
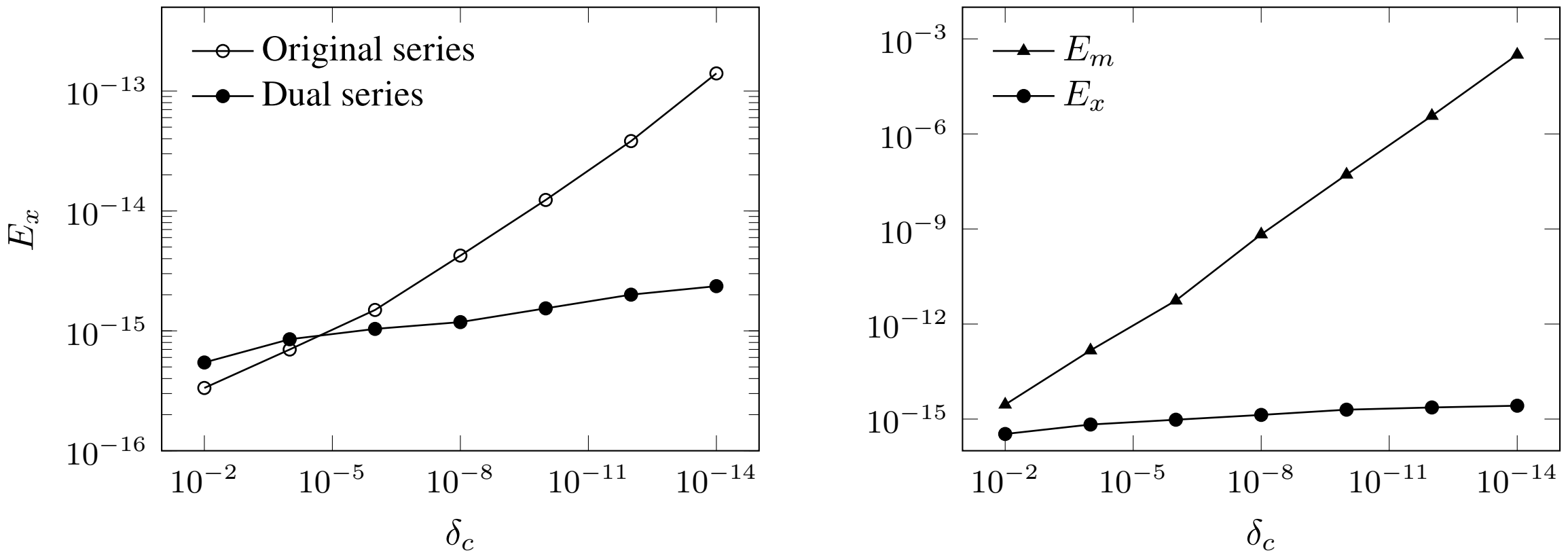

Let us compare the two series on these arcs.
The original series failed to meet the tolerance on the residual $\rho$ in 11 cases at $\delta_c=10^{-12}$ and in 64 cases at $\delta_c=10^{-14}$.
The dual series met the tolerance in all 4200 cases.
At $\delta_c=10^{-14}$, both series met the tolerance on 536 arcs.
On these arcs, switching to the dual series reduced the median $E_x$ from $\e{1.40}{-13}$ to $\e{2.36}{-15}$ (Figure~\ref{fig:boundary}).

\emph{Reduced length.}
We integrated the Jacobi equation~\eqref{jeq} together with~\eqref{ode}.
For long arcs we used a central difference to approximate the derivative of position with respect to the angle through which the initial velocity is rotated, holding $s$ fixed.
Projecting this derivative onto the transverse tangent gives $m$.
When we reduced the angular step from $2^{-72}$ to $2^{-95}$ and increased the precision from 200 to 256 bits, the largest change in $m/a_3$ over 800 arcs was $\e{4.25}{-24}$.
For 46 returns to the starting point, the discrepancy with the solution of~\eqref{jeq} did not exceed $\e{1.41}{-22}a_3$.

In the main test set the median $E_m$ for~\eqref{reduced} was $\e{4.21}{-16}$ and the maximum was $\e{1.90}{-12}$.
For long arcs the corresponding values were $\e{2.82}{-10}$ and $\e{8.81}{-5}$.
In these calculations the other two programs returned only position and velocity.

The errors in position and reduced length differ most strikingly as $c\to D_2$.
The denominator in~\eqref{reduced} contains the product $Q=\prod_i(D_i-c)$ with the small factor $D_2-c$.
When we selected the series by the rule in Section~\ref{sec:algorithm} and decreased $\delta_c$ from $10^{-2}$ to $10^{-14}$, the median $E_x$ rose from $\e{3.38}{-16}$ to $\e{2.64}{-15}$ and the median $E_m$ from $\e{2.86}{-15}$ to $\e{3.17}{-4}$.
In four of the 4200 cases, even the sign of $m$ was incorrect.
The largest error $E_m$ was $1.41$.
It occurred on the ellipsoid with semiaxes $1$, $1.01$, and $2$ for $c<D_2$, $\delta_c=10^{-14}$, and $s=20$.
Although $E_x=\e{9.52}{-15}$, we obtained $\widehat m=9.29084$ instead of $12.12053$.
For the same initial data, increasing the precision from 128 to 256 bits left all the digits shown in the reference value of $m$ unchanged.

\emph{Starting at an umbilic point.}
For 160 arcs starting at umbilic points, we compared the computed position with that given by~\eqref{umb:solution} and~\eqref{umb:arc}.
The discrepancy did not exceed $\e{1.27}{-13}a_3$.
Once the coordinates had been rounded, however, the program distinguished between $\lambda_1$ and $\lambda_2$ in all 160 cases and used the usual formulas.
Comparison with the solution of~\eqref{jeq} for the rounded data gave a median $E_m$ of $0.0421$.

Let us give an example in which the program recognizes the umbilic point. On the ellipsoid with semiaxes $1,5,7$, set
\[
 x=\frac{1}{\sqrt2}(1,0,7)\tp,\qquad
 v=\frac{\cos\varphi}{\sqrt{50}}(1,0,-7)\tp+\sin\varphi\,(0,1,0)\tp .
\]
For $\varphi=0.7$ and $2.1$ radians and $s/a_3=0.1$, $1$, $5$, and $10$, we obtained $E_x<\e{4.9}{-14}$ in all eight cases.
For all four lengths at $\varphi=0.7$ we have $E_m>10^{35}$.
For example, at $s=35$ the program returned $\widehat m=-\e{6.28}{38}$, whereas~\eqref{jeq} gives $m=0.484336$.
The position error in this case was $\e{8.89}{-15}$.
Thus, meeting the tolerance on $\rho$ is insufficient to judge the accuracy of $m$.
We derived~\eqref{reduced} for regular geodesics.
When the geodesic starts at an umbilic point or $c$ is close to $D_2$, it is preferable to compute $m$ by integrating~\eqref{jeq}.

\emph{Nearly equal semiaxes.}
Finally, consider the case of three nearby roots, which Proposition~\ref{pr:close} does not cover.
Take the semiaxes to be $1$, $1+\eps$, and $2$ or $1$, $2-\eps$, and $2$, where $\eps$ takes the values $10^{-2},10^{-5},\ldots,10^{-14}$.
We chose 20 geodesics in each family and set $s/a_3=0.1$, $1$, and $10$ on each geodesic.
Here we obtained the reference values by evaluating the same theta-function formulas at 240 bits of precision before rounding the initial position and velocity.
On the 600 arcs for which $c$ lies in the shrinking interval, the maximum $E_x$ was $\e{4.32}{-15}$.
Over all 1200 arcs it was $\e{4.88}{-15}$.
The maximum $E_m$ reached $\e{2.67}{-7}$.
The same test on 1188 arcs on flattened ellipsoids with semiaxes $(10^{-j},1,2)$, $j=1,\ldots,6$, gave a maximum $E_x$ of $\e{8.50}{-15}$.

On ellipsoids of revolution with semiaxes $(1,1,2)$, $(1,2,2)$, $(1,1,1.01)$, and $(3,3.1,3.1)$, we compared the position with the solution of~\eqref{ode}.
The largest $E_x$ was $\e{4.70}{-15}$ on 240 arcs and $\e{1.52}{-15}$ on 320 meridian arcs, half of which started at a pole.
In the latter case three roots of $R$ coincide.
On a further 320 arcs starting in coordinate planes or at turning points, the maximum $E_x$ was $\e{2.09}{-15}$.

Finally, to check convergence of the iteration for~\eqref{root}, we traced $4.5$~million random arcs in both directions, varying $s/a_3$ from $0.1$ to $100$.
All $9$~million calls met the tolerance on the residual $\rho$ in at most 11 iterations.

\subsection{The inverse problem}\label{sec:expinverse}

Let $s$ be the length of a shortest geodesic and $v_x$ and $v_y$ its unit tangent vectors at $x$ and $y$.
Both tangents point in the direction of travel from $x$ to $y$.
Set
\[
 E_s=\frac{|\widehat s-s|}{a_3},\qquad
 E_{\rm dir}=\min_{\Gamma}\max\bigl\{
 \Norm{\widehat v_x-v_x^{\Gamma}},\,\Norm{\widehat v_y-v_y^{\Gamma}}\bigr\},
\]
where $\Gamma$ ranges over the shortest geodesics joining $x$ and $y$.
We take both endpoint tangents from the same arc.
For each of $E_s$, $E_{\rm dir}$, and $E_m$ we count separately how often the error exceeds $10^{-12}$.
We use this threshold for comparison only.
It gives no bound on the error of the method.

\emph{Cayley's ellipsoid.}
\href{https://doi.org/10.5281/zenodo.12510796}{Karney's Geod3Test-v1 tables} give the angular coordinates, azimuths, length of the shortest geodesic, and reduced length for $500\,000$ pairs of points on the ellipsoid with semiaxes $1/\sqrt2$, $1$, and $\sqrt2$. We supplied Karney's program with the original angular coordinates in integer degrees. For our program we computed Cartesian coordinates at higher precision and rounded them to double precision. Table~\ref{tab:cayley} compares both sets of results directly with the published values.

\begin{table}[htbp]
\centering
\caption{The inverse problem on Cayley's ellipsoid. We number the pairs starting at one. The last two columns give the index of the pair with the largest error and the number of errors exceeding $10^{-12}$.}
\label{tab:cayley}
\small\renewcommand{\arraystretch}{1.13}
\setlength{\tabcolsep}{6pt}
\begin{tabular}{@{}llrrrrr@{}}
\toprule
Error & Method & Pairs & Median & Maximum & Pair no. & $>10^{-12}$\\
\midrule
$E_s$ & Our method & 500\,000 & $\e{1.22}{-16}$ & $\e{1.00}{-15}$ & 112434 & 0\\
 & Karney & 500\,000 & $\e{1.81}{-16}$ & $\e{8.10}{-15}$ & 53923 & 0\\
\midrule
$E_{\rm dir}$ & Our method & 499\,999 & $\e{2.15}{-16}$ & $\e{7.39}{-12}$ & 6363 & 6\\
 & Karney & 499\,999 & $\e{2.15}{-16}$ & $\e{6.87}{-13}$ & 497449 & 0\\
\midrule
$E_m$ & Our method & 500\,000 & $\e{1.20}{-16}$ & $\e{3.83}{-10}$ & 4153 & 2\\
\bottomrule
\end{tabular}
\end{table}

For 1798 pairs there are two shortest geodesics.
In 1622 cases, $\beta_1=-\beta_2$ in Karney's notation~\cite[Section~10]{karney2026}, and the cosines of the azimuths have opposite signs.
We then obtain the second pair of azimuths by replacing $\alpha_i$ with $\pi-\alpha_i$ at both ends.
In another 176 cases reflection in the plane $X_2=0$ fixes both endpoints and maps one shortest geodesic to the other.
The two opposite umbilic points (pair no.~3) are joined by infinitely many shortest geodesics.
For this pair we checked the relation between the azimuths separately and excluded it only from the calculation of $E_{\rm dir}$.

For 854 pairs our program found the other shortest geodesic. If we consider only the tabulated azimuths, the direction error reaches two.

When we account for both shortest geodesics, we obtain $\max E_{\rm dir}=\e{3.06}{-13}$ for these same pairs.
Integrating~\eqref{ode} from either endpoint gave a residual of at most $\e{7.34}{-16}a_3$ at the other end.

Let us now round the Cartesian coordinates and semiaxes and refine both arcs for each of the 1798 pairs by adjusting the initial direction and length until we reach the prescribed endpoint.
In 797 cases symmetry preserves the equality of the lengths.
For 1001 pairs the lengths differ.
The smallest nonzero difference was $\e{1.36}{-20}$.
Reducing the integration step changed the difference by at most $\e{2.38}{-29}$.
In 232 cases the direction found corresponds to the longer arc.
The largest excess in length was $\e{1.60}{-16}$ in the length units of Cayley's ellipsoid.
These cases include 140 of the 854 pairs mentioned above and 92 pairs for which the program initially chose the tabulated direction.

We now compare the computed tangents with those of the arc obtained by refining the solution on the same branch for the rounded data.
Of the six cases in which our program gave a direction error $E_{\rm dir}$ above $10^{-12}$, four remain.
For $m$ computed from~\eqref{braun}, the error exceeded this threshold for pairs no.~4153 and no.~172361.
In the first case $E_s=\e{2.56}{-16}$, whereas $E_m=\e{3.83}{-10}$.
Integrating~\eqref{jeq} along the refined shortest geodesic gives the same value of $E_m$ to three significant figures.

Next, let us supply GeographicLib with the same rounded Cartesian coordinates $x$ and $y$ that we used in our program and convert them to angles with \textup{cart2toellip} before solving the inverse problem.
We obtain $E_s>10^{-12}$ in 1280 of the $500\,000$ cases.
In 1278 of these, one endpoint of the original arc was an umbilic point.
For pair no.~451146 neither endpoint is an umbilic point, yet the computed length $0.835899$ is less than the chord length $1.001067$.
The shortest geodesic has length $1.194358$.
These discrepancies occur in the calculation that includes coordinate conversion.
When we supplied the angles directly from Karney's tables, no length error exceeded the threshold.

\emph{Pairs of points on different ellipsoids.}
Let us add Cayley's ellipsoid to the ten ellipsoids in the main test set.
On each ellipsoid we chose 100 pairs of points of each of the seven types listed in Table~\ref{tab:inverse}.
To select a random point, we drew a direction $u$ uniformly on the unit sphere and set $x_i=a_i u_i$.
For nearby and nearly antipodal points, we added a vector with components $ha_i\xi_i$ to $x$ or $-x$, respectively, where the $\xi_i$ are independent standard normal variables.
We then projected the resulting point radially from the center back onto the surface.
In the first case $\lg h$ is uniform on $[-8,-1]$, and in the second on $[-6,-1]$.
We chose a point near an umbilic point by the same procedure as in the first case.

To obtain points near the coordinate planes, we reduced one coordinate of each point by a factor ranging from $10$ to $10^{12}$.
In a separate test set we specified $|x_2|$ and $|y_2|$ between $10^{-16}$ and $10^{-1}$ before projecting the points back onto the surface.
Finally, we chose $y$ on a geodesic starting at $x$ for which the ratio of $|c-D_2|$ to the smaller of $D_2-\lambda_1(x)$ and $\lambda_2(x)-D_2$ lies between $10^{-16}$ and $10^{-1}$.

If $|x_i|<10^{-25}a_i$, our program replaces $x_i$ with $10^{-25}a_i$.
The same applies to $y_i$.
We used the original endpoints for the reference solutions in Table~\ref{tab:inverse}.
We also used them to compute the angles for Karney's program, rounding the sines and cosines to double precision.

\begin{table}[htbp]
\centering
\caption{Length error $E_s$ relative to a common reference solution for the original Cartesian coordinates. Each test set contains 1100 pairs. The last two columns give the number of cases with $E_s>10^{-12}$. Medians and maxima include all results.}
\label{tab:inverse}
\small\renewcommand{\arraystretch}{1.13}
\setlength{\tabcolsep}{3.9pt}
\begin{tabular}{@{}lrrrrrr@{}}
\toprule
&\multicolumn{2}{c}{Median $E_s$}&\multicolumn{2}{c}{Maximum $E_s$}&\multicolumn{2}{c}{Above threshold}\\
\cmidrule(lr){2-3}\cmidrule(lr){4-5}\cmidrule(lr){6-7}
Point pairs&Our method&Karney&Our method&Karney&Our method&Karney\\
\midrule
Random & $\e{6.77}{-17}$ & $\e{1.56}{-16}$ & $\e{5.29}{-16}$ & $\e{1.50}{-15}$ & 0 & 0\\
Nearby & $\e{1.83}{-17}$ & $\e{9.46}{-17}$ & $\e{1.80}{-16}$ & $\e{5.45}{-14}$ & 0 & 0\\
Nearly antipodal & $\e{1.26}{-16}$ & $\e{2.66}{-16}$ & $\e{7.97}{-16}$ & $\e{1.86}{-15}$ & 0 & 0\\
Near coordinate planes & $\e{6.73}{-17}$ & $\e{1.62}{-16}$ & $\e{5.29}{-16}$ & $\e{9.52}{-7}$ & 0 & 19\\
Near an umbilic point & $\e{7.86}{-17}$ & $\e{5.75}{-16}$ & $\e{7.11}{-16}$ & $\e{2.48}{-12}$ & 0 & 1\\
Both near $X_2=0$ & $\e{6.39}{-17}$ & $\e{4.25}{-16}$ & $\e{4.79}{-16}$ & $\e{4.48}{-3}$ & 0 & 74\\
$c$ near $D_2$ & $\e{2.18}{-17}$ & $\e{1.52}{-16}$ & $\e{2.23}{-16}$ & $\e{4.16}{-14}$ & 0 & 0\\
\midrule
All 7700 pairs & $\e{5.28}{-17}$ & $\e{2.00}{-16}$ & $\e{7.97}{-16}$ & $\e{4.48}{-3}$ & 0 & 94\\
\bottomrule
\end{tabular}
\end{table}

For reference, we solved $S'=0$ at 170 bits of precision and checked each of the 7700 arcs by integrating~\eqref{ode} and~\eqref{jeq}.
For the rounded angular inputs to Karney's program, we refined the solution by shooting.

We determined the corrections to the length and angle from the two components of the residual in the tangent plane.
The derivatives of the endpoint position with respect to these parameters are $X'$ and $m(N\times X')$, where $N$ is the outward unit normal.
Once the iteration ended, we checked all three components of the residual.
Accounting for the rounding of the angles in this way gave a median $E_s$ of $\e{1.98}{-16}$ for Karney's program, and the number of errors above the threshold remained 94.

Reaching the endpoint does not by itself prove that the arc is minimizing.
For 172 pairs, including all 94 cases above the threshold for Karney's program and the cases with the largest errors for our method, we repeated the shooting procedure at 128 and 256 bits of precision.
We used six initial guesses for each of the two ways of specifying the endpoints.
Of 2064 attempts, 88 failed to yield a solution.
Shooting always converged when we took the result of either program as the initial guess.
We compared the lengths of the arcs we found and checked whether they crossed the cut locus~\cite[Section~10]{karney2026}.
This check cannot guarantee that we found every solution.

In three cases the length returned by Karney's program fell short of the chord length by more than $10^{-14}a_3$.
In one of these cases $E_s=\e{5.45}{-14}$, so it was outside the group of 94.
For pair no.~456 in the set with both endpoints near the plane $X_2=0$, the chord length was $0.31143426$ and the computed length was $\widehat s=0.30254927$.
Replacing only the length with its refined value ($s\approx0.31151376$) reduced the endpoint error in units of $a_3$ from $\e{4.48}{-3}$ to $\e{7.97}{-17}$.

The largest direction errors occurred for nearby points.
Rotating the initial velocity through a small angle $\Delta\varphi$ displaces the endpoint transversely by $m\,\Delta\varphi$ to first order.
For a short arc $m\sim s$, so the closer the points, the greater the effect of a given coordinate error on the direction.
For these 1100 pairs, the largest $E_{\rm dir}$ was $\e{1.84}{-8}$ for our method and $\e{1.27}{-7}$ for Karney's.
Of the 1100 direction errors, 500 exceeded $10^{-12}$ for our method and 563 for Karney's.
Over all 7700 pairs the median $E_m$ for~\eqref{braun} was $\e{7.50}{-17}$ and the maximum was $\e{4.65}{-14}$.

Consider separately the case $\lambda_1(x)+\lambda_*=2D_2$, in which the initial guess $\chi=\pi/4$ in~\eqref{chi} already gives $c=D_2$.
On the ellipsoid with semiaxes $1,2,3$ we took 4096 points $x$ satisfying $\lambda_1+\lambda_2=2D_2$.
To obtain $y$, we reversed the sign of $x_2$ and used all four combinations of signs for $x_1$ and $x_3$.
We solved the problem in both directions for each of the $16\,384$ pairs.
When we substituted the computed length and initial velocity into the direct problem, the discrepancy at the prescribed endpoint did not exceed $\e{4.5}{-15}a_3$.

We also enumerated pairs of points for which either the coordinates $x_i$ or the ratios $x_i/a_i$ are proportional to integers of absolute value at most two.
The largest endpoint residual was $\e{3.20}{-12}a_3$ on seven triaxial ellipsoids ($133\,084$ ordered pairs) and $\e{1.07}{-14}a_3$ on two ellipsoids of revolution ($38\,024$ pairs).
For a million pairs of the first five types in Table~\ref{tab:inverse} on ellipsoids with randomly chosen semiaxes, it was $\e{3.7}{-12}a_3$.

\subsection{Computation time}\label{sec:exptime}

We measured computation times on a single thread of an Intel Core~7~240H processor (Windows~11, C++17, MSVC~19.50, /O2 /fp:precise /arch:AVX2).
We excluded the time spent reading the data, setting up the ellipsoid, and computing the reference solution.
We did not request the reduced length.

\begin{table}[htbp]
\centering
\caption{Median computation times in microseconds. The upper part of the table refers to the direct problem and the lower part to the inverse problem. For the inverse problem we included only pairs for which both methods gave $E_s\le10^{-12}$.}
\label{tab:cost}
\small\renewcommand{\arraystretch}{1.13}
\setlength{\tabcolsep}{6pt}
\begin{tabular}{@{}lrrrr@{}}
\toprule
Computation & Cases & Our method & Karney & Bulirsch--Stoer\\
\midrule
Geodesic setup & 200 & $10.27$ & $24.90$ & ---\\
First point, $s=a_3$ & 200 & $11.95$ & $29.37$ & $8.02$\\
First point, $s=100a_3$ & 200 & $12.17$ & $29.10$ & $907.2$\\
Next point & 200 & $1.42$ & $3.51$ & ---\\
\midrule
Cayley, given angles & 500\,000 & $9.1$ & $184.3$ & ---\\
Cayley, Cartesian coordinates & 498\,720 & $8.9$ & $178.9$ & ---\\
Seven sets, given angles & 7606 & $8.1$ & $258.8$ & ---\\
Seven sets, Cartesian coordinates & 7606 & $9.9$ & $351.6$ & ---\\
\bottomrule
\end{tabular}
\end{table}

For each of the 200 geodesics in the main test set we timed the calculation of the first point, including the computation of the constants.
For subsequent points we took the mean time per call over a sequence of 1000 calls.
We repeated each measurement seven times and took the median.
Our program returned Cartesian coordinates and velocity, and Karney's returned angular coordinates and azimuth.
At $s=a_3$ direct integration was fastest.
As $s$ increases, the number of integration steps grows, whereas the computation times for the other two methods change little (Table~\ref{tab:cost}).

In the inverse problem we computed the length and both tangent vectors in Cartesian coordinates.
Our program took the Cartesian coordinates of the endpoints as input.
For Karney's program we supplied precomputed angles in one test and included the time to convert the coordinates to angles in the other.
After a warm-up, we solved the problems in batches of 64 pairs, alternating the order of the programs between batches.

For the $500\,000$ pairs on Cayley's ellipsoid with precomputed angles, the ratio of the median time for Karney's program to that for ours was $20.3$.
In 95\,\% of cases a single call took at most $24.6$~microseconds for our program and $882$~microseconds for Karney's.
The full computation took $6.41$~s for our program and $153.39$~s for Karney's, giving a ratio of $23.9$.

We timed the full run only once.
For 2556 pairs on Cayley's ellipsoid selected in advance, we made five further measurements per pair and took the median for each pair.
The ratio of the medians for this sample was $18.5$.
When we resampled the pairs with replacement 1000 times, the central 95\,\% of the resulting ratios lay between $17.7$ and $19.5$.
This interval applies only to the 2556 pairs.
We did not control for background CPU load.

Even on the same ellipsoids, the result depends on the choice of points.
For example, in the test sets in Table~\ref{tab:inverse} with precomputed angles, the ratio of the medians was $6.0$ for nearly antipodal points and $16.1$ for random pairs.

\section{Conclusion}
In this paper we have used explicit formulas in terms of Riemann theta functions to construct geodesics on a triaxial ellipsoid.
For regular geodesics, we have determined all the constants in the solution, making it applicable to arbitrary initial data.
We have estimated the error in the position of the particle on an arc of any length.
For motion starting at an umbilic point, we were able to determine why direct substitution of the constants given by Yu.\,N.~Fedorov led to a curve that left the surface of the ellipsoid.

The greatest computational difficulties arose for geodesics close to those passing through umbilic points.
We have shown that in this case, as for highly flattened ellipsoids, one should switch to the dual series, whereas for nearly biaxial ellipsoids one should use the original series.
With this choice, the number of terms remains bounded even as the roots approach one another.

We have expressed the reduced length in terms of the same theta functions as the coordinates of the particle.
We found it more convenient to solve the inverse problem independently of the direct problem. We used the fact that the geodesic sought corresponds to a stationary point of $S(c)$ and that the value of $S$ at this point is the arc length.
For two distinct points outside the coordinate planes, the problem reduces to finding the unique root of a strictly monotone function of one variable.
Near $c=D_2$ the integrals entering this function grow without bound, so we had to extend the paths of the coordinates to complete oscillations.
In all 7700 cases tested in double precision, the error in the length of the shortest geodesic did not exceed $\e{8.0}{-16}$ times the length of the longest semiaxis.

Since each point is computed independently of the preceding ones, errors do not propagate along the trajectory.
To maintain the prescribed accuracy on arbitrarily long arcs, however, one must control the accuracy with which the frequencies are determined.

Several questions remain for further study.
Proposition~\ref{pr:close} does not cover the case of three roots approaching one another simultaneously, although in our computations we found the position of the particle without loss of accuracy in this case as well.
As $c\to D_2$, the factor $Q$ in the denominator of~\eqref{reduced} becomes small and the formula loses accuracy.
It is therefore preferable to compute the reduced length by another method in this case.
It would also be of interest to extend Theorem~\ref{th:inverse} to higher-dimensional ellipsoids.

Algebro-geometric methods continue to yield new results in classical
mechanics. One example is our formula~\eqref{reduced} for the reduced
length, which remains valid after the geodesic touches the caustic.
These methods are also used to model complex systems, particularly
in the study of nonlinear waves~\cite{alber}. In models of rogue
waves based on the focusing nonlinear Schr\"odinger equation,
as in Section~\ref{sec:close} of this paper, it is important to
understand how theta functions behave as branch points
coalesce~\cite[Sections~3.1 and~3.2]{grinevich2024}.

In preparing this paper, we used the ChatGPT Astra 6.3 LMM models to search the literature, write code, and carry out numerical comparisons of the methods presented here with existing methods.
The results were then checked using Claude Opus 5.6 and by the authors themselves.

\par
\begingroup
\small\raggedright
\interlinepenalty=10000

\endgroup


\begin{thebibliography}{99}
\setlength{\itemsep}{2pt plus 1pt}\setlength{\parskip}{0pt}

\bibitem{bf}
A.~V. Bolsinov, A.~T. Fomenko.
  \textit{{Integrable Hamiltonian Systems. Geometry, Topology, Classification}}.
  Vols.~1 and 2. Izhevsk, Udmurt University Press, 1999 (in Russian).

\bibitem{arnold}
V.~I. Arnold. \textit{{Mathematical Methods of Classical Mechanics}}.
  3rd ed. Moscow, Nauka, 1989 (in Russian).

\bibitem{fomenko1986}
A.~T. Fomenko.
  \href{https://www.mathnet.ru/rus/im1573}{{The topology of constant energy surfaces of integrable
  Hamiltonian systems and obstructions to integrability}}.
  \textit{Izv. Akad. Nauk SSSR Ser. Mat.} \textbf{50}(6) (1986), 1276--1307 (in Russian).

\bibitem{fz1990}
A.~T. Fomenko, H.~Zieschang.
  \href{https://www.mathnet.ru/rus/im1086}{{A topological invariant and a criterion for the equivalence
  of integrable Hamiltonian systems with two degrees of freedom}}.
  \textit{Izv. Akad. Nauk SSSR Ser. Mat.} \textbf{54}(3) (1990), 546--575 (in Russian).

\bibitem{vk2018}
V.~V. Vedyushkina, I.~S. Kharcheva.
  \href{https://doi.org/10.4213/sm9039}{{Billiard books model all three-dimensional bifurcations
  of integrable Hamiltonian systems}}.
  \textit{Mat. Sb.} \textbf{209}(12) (2018), 17--56 (in Russian).

\bibitem{vk2021}
V.~V. Vedyushkina, I.~S. Kharcheva.
  \href{https://doi.org/10.4213/sm9468}{{Billiard books realize all bases of Liouville foliations
  of integrable Hamiltonian systems}}.
  \textit{Mat. Sb.} \textbf{212}(8) (2021), 89--150 (in Russian).

\bibitem{vf2017}
V.~V. Vedyushkina~(Fokicheva), A.~T. Fomenko.
  \href{https://doi.org/10.4213/im8602}{{Integrable topological billiards and equivalent dynamical
  systems}}. \textit{Izv. Ross. Akad. Nauk Ser. Mat.} \textbf{81}(4) (2017), 20--67 (in Russian).

\bibitem{lynch2025}
P.~Lynch, O.~Burke. \href{https://doi.org/10.1088/1361-6382/adf02b}{A note on
  the conversion of orbital angles for extreme mass ratio inspirals}.
  \textit{Classical and Quantum Gravity} \textbf{42}(16) (2025), 167001.

\bibitem{poznyak2001}
A.~S. Poznyak, E.~N. Sanchez, W.~Yu.
  \textit{\href{https://doi.org/10.1142/4703}{Differential Neural Networks for
  Robust Nonlinear Control: Identification, State Estimation and Trajectory
  Tracking}}. World Scientific, 2001.

\bibitem{ballesteros2021}
M.~Ballesteros, A.~Polyakov, D.~Efimov, I.~Chairez, A.~S. Poznyak.
  \href{https://doi.org/10.1016/j.automatica.2021.109600}{Non-parametric
  identification of homogeneous dynamical systems}. \textit{Automatica}
  \textbf{129} (2021), 109600.

\bibitem{poznyak2023}
A.~Poznyak, I.~Chairez, A.~Anyutin.
  \href{https://doi.org/10.1007/s11063-023-11216-1}{Differential Neural
  Networks Prediction Using Slow and Fast Hybrid Learning: Application to
  Prognosis of Infections and Deaths of {COVID-19} Dynamics}. \textit{Neural
  Processing Letters} \textbf{55}(7) (2023), 9597--9613.

\bibitem{chertopolokhov2026}
V.~Chertopolokhov, A.~Mukhamedov, G.~Bugriy, V.~Kibkalo, V.~Ionkin,
  V.~Tolchennikova, I.~Chairez.
  \href{https://doi.org/10.1109/ACCESS.2026.3657274}{Stable On-the-Fly Learning
  for Dynamic Neural Networks With Delayed Inputs}. \textit{IEEE Access}
  \textbf{14} (2026), 14369--14392.

\bibitem{bf1995}
A.~V. Bolsinov, A.~T. Fomenko.
  \href{https://www.mathnet.ru/rus/faa590}{{Orbital classification of geodesic flows on two-dimensional
  ellipsoids. The Jacobi problem is orbitally equivalent to the integrable
  Euler case in rigid body dynamics}}.
  \textit{Funkts. Anal. Prilozh.} \textbf{29}(3) (1995), 1--15 (in Russian).

\bibitem{billiards}
A.~T. Fomenko, V.~V. Vedyushkina.
  \href{https://doi.org/10.4213/rm10100}{{Billiards and integrable systems}}.
  \textit{Uspekhi Mat. Nauk} \textbf{78}(5) (2023), 93--176 (in Russian).

\bibitem{jac}
C.~G.~J. Jacobi. \href{https://doi.org/10.1515/crll.1839.19.309}{{Note von der
  geodätischen Linie auf einem Ellipsoid und den verschiedenen Anwendungen
  einer merkwürdigen analytischen Substitution}}. \textit{J. Reine Angew.
  Math.} \textbf{19} (1839), 309--313.

\bibitem{wei}
K.~Weierstrass.
  \href{https://geographiclib.sourceforge.io/geodesic-papers/weierstrass-V1.pdf\#page=275}{{Über
  die geodätischen Linien auf dem dreiaxigen Ellipsoid}}.
  \textit{Mathematische Werke}. I. Berlin, Mayer \& Müller, 1894, 257--266.

\bibitem{braun}
A.~von Braunmühl. \href{https://doi.org/10.1007/BF01540145}{{Geodätische
  Linien und ihre Enveloppen auf dreiaxigen Flächen zweiten Grades}}.
  \textit{Math. Ann.} \textbf{20}(4) (1882), 557--586.

\bibitem{fedorov2005}
Yu.~N. Fedorov.
  \href{https://doi.org/10.1070/RD2005v010n04ABEH000326}{Algebraic closed
  geodesics on a triaxial ellipsoid}.
  \textit{Regular and Chaotic Dynamics} \textbf{10}(4) (2005), 463--485.

\bibitem{dragovic2006}
V. Dragovi\'c, M. Radnovi\'c.
  \href{https://doi.org/10.1016/j.matpur.2005.12.002}{Geometry of integrable
  billiards and pencils of quadrics}.
  \textit{J. Math. Pures Appl.} \textbf{85}(6) (2006), 758--790.

\bibitem{abenda2010}
S. Abenda, P.~G. Grinevich.
  \href{https://doi.org/10.1016/j.geomphys.2010.06.001}{Periodic billiard
  orbits on $n$-dimensional ellipsoids with impacts on confocal quadrics
  and isoperiodic deformations}.
  \textit{J. Geom. Phys.} \textbf{60}(10) (2010), 1617--1633.

\bibitem{fedorov1999}
Yu. Fedorov. \href{https://doi.org/10.1023/A:1006178224117}{Classical
  integrable systems and billiards related to generalized {Jacobians}}.
  \textit{Acta Applicandae Mathematicae} \textbf{55}(3) (1999), 251--301.

\bibitem{karney2026}
C.~F.~F. Karney. \href{https://doi.org/10.1007/s00190-026-02030-3}{{Jacobi's}
  solution for geodesics on a triaxial ellipsoid}. \textit{Journal of Geodesy}
  \textbf{100}(2) (2026), 17.

\bibitem{braun1883}
A.~von Braunmühl. \href{https://publikationen.badw.de/de/003083004}{{Über die
  reducirte Länge eines geodätischen Bogens und die Bildung jener Flächen,
  deren Normalen eine gegebene Fläche berühren}}. \textit{Abh. Math.-Phys.
  Cl. K. Bayer. Akad. Wiss.} \textbf{14}(3) (1883), 93--110.

\bibitem{ik2004}
J.-i. Itoh, K.~Kiyohara. \href{https://doi.org/10.1007/s00229-004-0455-z}{The
  cut loci and the conjugate loci on ellipsoids}. \textit{Manuscripta Math.}
  \textbf{114}(2) (2004), 247--264.

\bibitem{ik}
J.-i. Itoh, K.~Kiyohara. \href{https://doi.org/10.4310/AJM.2010.v14.n2.a6}{The
  cut loci on ellipsoids and certain {Liouville} manifolds}. \textit{Asian J.
  Math.} \textbf{14}(2) (2010), 257--290.

\bibitem{joach}
F.~Joachimsthal. \href{https://doi.org/10.1515/crll.1843.26.155}{Observationes
  de lineis brevissimis et curvis curvaturae in superficiebus secundi gradus}.
  \textit{J. Reine Angew. Math.} \textbf{26} (1843), 155--171.

\bibitem{alber}
M.~S. Alber, Yu.~N. Fedorov.
  \href{https://doi.org/10.1088/0305-4470/33/47/307}{Wave solutions of
  evolution equations and {Hamiltonian} flows on nonlinear subvarieties of
  generalized {Jacobians}}. \textit{Journal of Physics A: Mathematical and
  General} \textbf{33}(47) (2000), 8409--8425.

\bibitem{dubrovin1981}
B.~A. Dubrovin.
  \href{https://www.mathnet.ru/rus/rm2891}{{Theta functions and nonlinear equations}}.
  \textit{Uspekhi Mat. Nauk} \textbf{36}(2) (1981), 11--80 (in Russian).

\bibitem{mum}
D.~Mumford. \textit{{Tata Lectures on Theta II. Jacobian Theta Functions and
  Differential Equations}}. Boston, Birkhäuser, 1984.

\bibitem{knorrer1980}
H.~Knörrer. \href{https://doi.org/10.1007/BF01390041}{Geodesics on the
  ellipsoid}. \textit{Invent. Math.} \textbf{59}(2) (1980), 119--143.

\bibitem{knorrer}
H.~Knörrer. \href{https://doi.org/10.1515/crll.1982.334.69}{{Geodesics on
  quadrics and a mechanical problem of C. Neumann}}. \textit{J. Reine Angew.
  Math.} \textbf{334} (1982), 69--78.

\bibitem{dec}
B.~Deconinck, M.~Heil, A.~Bobenko, M.~van Hoeij, M.~Schmies.
  \href{https://doi.org/10.1090/S0025-5718-03-01609-0}{Computing {Riemann}
  theta functions}. \textit{Math. Comp.} \textbf{73}(247) (2004), 1417--1442.

\bibitem{fk}
J.~Frauendiener, C.~Klein.
  \href{https://doi.org/10.1007/s11005-006-0068-4}{Hyperelliptic
  theta-functions and spectral methods: {KdV} and {KP} solutions}.
  \textit{Lett. Math. Phys.} \textbf{76} (2006), 249--267.

\bibitem{baker}
H.~F. Baker. \textit{{An Introduction to the Theory of Multiply Periodic
  Functions}}. Cambridge University Press, 1907.

\bibitem{klein}
P.~L. Christiansen, J.~C. Eilbeck, V.~Z. Enolskii, N.~A. Kostov.
  \href{https://doi.org/10.1098/rspa.2000.0612}{Quasi-periodic and periodic
  solutions for coupled nonlinear {Schrödinger} equations of {Manakov} type}.
  \textit{Proc. R. Soc. A} \textbf{456} (2000), 2263--2281.

\bibitem{zaslavsky1988}
G.~M. Zaslavsky, R.~Z. Sagdeev.
  \textit{\href{https://ikfia.ysn.ru/wp-content/uploads/2018/01/ZaslavskijSagdeev1988ru.pdf}{{Introduction to Nonlinear Physics: From the
  Pendulum to Turbulence and Chaos}}}. Moscow, Nauka, 1988 (in Russian).

\bibitem{dullin}
H.~R. Dullin, P.~H. Richter, A.~P. Veselov, H.~Waalkens.
  \href{https://doi.org/10.1016/S0167-2789(01)00257-3}{{Actions of the Neumann
  systems via Picard--Fuchs equations}}. \textit{Physica D} \textbf{155}(3--4)
  (2001), 159--183.

\bibitem{madanlevin}
A.~Madan, D.~I.~W. Levin. \href{https://doi.org/10.1145/3767323}{Local Surface
  Parameterizations via Smoothed Geodesic Splines}. \textit{ACM Trans. Graph.}
  \textbf{45}(1) (2025), 7:1--7:14.

\bibitem{hart}
A.~S. Hart. Geometrical demonstration of some properties of geodesic lines.
  \textit{Cambridge and Dublin Math. J.} \textbf{4} (1849), 80--84.

\bibitem{roberts}
M.~Roberts.
  \href{https://www.numdam.org/item/JMPA_1850_1_15__275_0.pdf}{{Mémoire sur la
  géométrie de courbes tracées sur la surface d'un ellipsoïde}}. \textit{J.
  Math. Pures Appl.} \textbf{15} (1850), 275--295.

\bibitem{geo}
C.~F.~F. Karney.
  \href{https://github.com/geographiclib/geographiclib/releases/tag/r2.7}{{GeographicLib
  2.7}}. C++ library, triaxial geodesics (2025).
  \href{https://doi.org/10.5281/zenodo.18011538}{Zenodo,
  10.5281/zenodo.18011538}.

\bibitem{grinevich2024}
P.~G. Grinevich.
  \href{https://doi.org/10.1134/S0081543824020056}{Riemann surfaces close
  to degenerate ones in the theory of rogue waves}.
  \textit{Proc. Steklov Inst. Math.} \textbf{325} (2024), 86--110.

\end{thebibliography}
\end{document}